\documentclass[11pt,letterpaper]{article}
\usepackage[T1]{fontenc}
\usepackage{lmodern}
\usepackage[margin=1in]{geometry}
\usepackage{amsmath,amssymb,amsthm,mathtools}
\usepackage{graphicx,booktabs,tabularx,multirow,enumitem,microtype}
\usepackage{needspace}
\usepackage[authoryear,round]{natbib}
\usepackage[hidelinks]{hyperref}
\bibpunct{(}{)}{;}{a}{,}{,}
\newtheorem{theorem}{Theorem}[section]
\newtheorem{example}{Example}[section]
\newtheorem{proposition}{Proposition}[section]
\newtheorem{lemma}{Lemma}[section]
\newtheorem{corollary}{Corollary}[section]
\theoremstyle{definition}
\newtheorem{assumption}{Assumption}[section]
\newtheorem{definition}{Definition}[section]
\theoremstyle{remark}
\newtheorem{remark}{Remark}[section]
\setlist[itemize]{leftmargin=1.5em,topsep=4pt,itemsep=4pt,parsep=0pt}
\newcommand{\R}{\mathbb R}
\newcommand{\C}{\mathbb C}
\newcommand{\E}{\mathbb E}
\newcommand{\PP}{\mathbb P}
\newcommand{\N}{\mathbb N}
\newcommand{\Z}{\mathbb Z}
\newcommand{\calE}{\mathcal E}
\newcommand{\calF}{\mathcal F}
\newcommand{\calP}{\mathcal P}
\newcommand{\mstar}{m^*}
\newcommand{\sigmamin}{\underline{\sigma}}
\newcommand{\sigmamax}{\overline{\sigma}}

\newcommand{\TV}{\operatorname{TV}}
\newcommand{\KL}{\operatorname{KL}}
\newcommand{\Law}{\operatorname{Law}}
\newcommand{\Lip}{\operatorname{Lip}}
\newcommand{\clip}{\operatorname{clip}}

\newcommand{\relu}{\operatorname{ReLU}}
\newcommand{\one}{\mathbf 1}
\title{Local Analyticity and Optimal Statistical Rates\\for Diffusion Models}
\author{Yuan Gao\\[3pt]
  \small LPMC \& KLMDASR\\
  \small School of Statistics and Data Science\\
  \small Nankai University, Tianjin, China\\
  \small\href{mailto:yuangao@nankai.edu.cn}{\texttt{yuangao@nankai.edu.cn}}
  \and
  Yuling Jiao\\[3pt]
  \small School of Artificial Intelligence\\
  \small Wuhan University\\
  \small Wuhan, China\\
  \small\href{mailto:yulingjiaomath@whu.edu.cn}{\texttt{yulingjiaomath@whu.edu.cn}}}
\date{}
\hypersetup{pdfauthor={Yuan Gao, Yuling Jiao},
  pdftitle={Local Analyticity and Optimal Statistical Rates for Diffusion Models}}
\begin{document}
\maketitle
\thispagestyle{plain}

\begin{abstract}
We study local analyticity of the Gaussian denoising function to derive rates
for distribution estimation with diffusion models. For any target distribution,
the conditional noise mean is jointly analytic in the noisy observation and
the positive noise scale. At each scale, we give sharp lower bounds on the
radii of analyticity that hold with high probability under the noisy law,
with constants independent of the target. Under sub-Gaussian tails, we use
these bounds to approximate the denoising function across scales by a deep
ReLU network of controlled size. We analyze empirical denoising risk
minimization with one randomly sampled noise scale per observation.
For sub-Gaussian densities on $\R^d$ with Gaussian smoothing bias
$O(\sigma^\beta)$ in $L^1$, $\beta\in(0,2]$, the Euler--Maruyama
diffusion sampler attains expected total variation error
$\widetilde O(n^{-\beta/(2\beta+d)})$ from $n$ observations. For densities
bounded away from zero on the support $[0,1]^d$ and H\"older smooth of
order $s>2$ up to the boundary, a coarser spatial grid for density approximation
at small noise scales yields $\widetilde O(n^{-s/(2s+d)})$. These exponents are minimax
optimal when the tail and bias bounds are sufficiently large in the first
class and the second class contains a H\"older neighborhood of the uniform density.
\end{abstract}

{\small\noindent\textbf{Keywords.}
Diffusion models, Gaussian channels, local analyticity, minimax estimation,
neural network approximation
\par}

\section{Introduction}\label{sec:intro}

Diffusion models generate samples by reversing a process that adds Gaussian noise
to the target distribution \citep{ho2020,song2021}. If $Y$ has the target
law and $Z$ is an independent standard Gaussian, then $Y+\sigma Z$ has a
strictly positive, infinitely differentiable density $q_\sigma$ for every
$\sigma>0$, even when $Y$ has no density. The score function that determines the
reverse drift can be learned by denoising, since
$\E[Z\mid Y+\sigma Z=x]=-\sigma\nabla\log q_\sigma(x)$
\citep{vincent2011}. As the sampler approaches the target, the noise
scale decreases and this smoothing effect weakens.
The statistical challenge is to learn the score across noise scales
from a finite sample and to quantify how estimation errors affect
the distribution generated by the reverse process.

\citet{chen2023} relate the sampling error of diffusion models to the
mean squared error of score estimates under the noisy laws.
From a nonparametric statistical perspective, \citet{zhang2024} establish
nearly minimax optimal rates for Sobolev densities using a kernel-based
score estimator, without requiring a positive lower bound on the density.
\citet{fu2025} study the approximation and generalization properties of
deep ReLU networks for score estimation under sub-Gaussian tails and
derive statistical guarantees for distribution estimation.
We study how the regularity induced by Gaussian smoothing influences
the approximation complexity of the denoising function and the statistical
convergence of diffusion models.

A natural way to exploit the smoothness induced by Gaussian noise is to
approximate the denoising function locally by Taylor polynomials.
The radii of analyticity play a central role in determining the size of
the regions on which these approximations are accurate.
At fixed noise covariance, \citet{herrmann2020} use analyticity in the
observation to approximate posterior expectations by deep ReLU networks
on compact observation domains. \citet{dytso2021} establish spatial
analyticity of the scalar conditional signal mean. In their symmetric
two-point example, fix the noise scale $\sigma$ and expand the conditional
signal mean in $x$ about the midpoint. The radius of convergence of this
Taylor series is proportional to $\sigma^2$, although observations near
the midpoint become rare as $\sigma$ decreases.
Using the midpoint radius as a uniform mesh width would impose a spacing
of order $\sigma^2$ throughout the observation domain.

Since we measure approximation error in mean square under the noisy law,
we derive high-probability lower bounds on the radii of analyticity in space
and noise scale and control the error on the exceptional set separately.
The radii and the associated Cauchy estimates determine the grid spacing
and Taylor degrees needed for a given local accuracy. Under sub-Gaussian
tails, we can also choose a spatial cutoff that controls the error outside
the grid. Lowering the stopping scale refines the grid and increases
the network size bound.

For sub-Gaussian densities on $\R^d$ with controlled smoothing bias in $L^1$,
we therefore choose the stopping scale to balance this bias against
the estimation error for the resulting network class.
On the cube $[0,1]^d$, Gaussian smoothing carries mass across the boundary,
so even the uniform density incurs a first-order bias in $L^1$.
Despite this bias, \citet{tanglinyang2025} recover the classical
H\"older exponent in the unconditional case. We use a small stopping scale
to limit the boundary bias and a coarser spatial grid to approximate the
density.

\subsection{Main Contributions}\label{sec:contributions}

Our contributions are summarized as follows:
\begin{enumerate}[topsep=4pt,itemsep=3pt,parsep=0pt,listparindent=1em]
\item \emph{Quantitative joint analyticity.}
For any target law on $\R^d$, the conditional noise mean is jointly
analytic in the observation and the positive noise scale. At each scale
$\sigma>0$ and for each $L\geq1$, the radii of analyticity are
simultaneously at least $c_d\sigma/\sqrt L$ in each spatial coordinate
and $c_d\sigma/L$ in scale, outside a set of probability at most
$C_de^{-L}$ under the law of the noisy observation
(Theorem~\ref{thm:analytic} and~\eqref{eq:psi-tail}).
On the corresponding complex polydisc, the holomorphic extension has
norm at most $C_d\sqrt L$. A posterior exponential moment controls
both radii. Up to a dimensional factor, it is the ratio of the smoothed
densities at two noise scales~\eqref{eq:psi-ratio}. Its expectation
under the noisy law depends only on $d$. For a family of two-point
distributions, both radii and the norm bound
are simultaneously sharp in their dependence on $L$, even if the
exceptional set can be chosen separately for each target
(Proposition~\ref{prop:sharp-radii}).

\item \emph{Constructive ReLU network approximation.}
\looseness=-1
For sub-Gaussian targets, local Taylor polynomials on a deterministic grid
in space and noise scale yield a deep ReLU network with
$\widetilde O(\sigmamin^{-d})$ nonzero parameters and integrated squared
denoising error at most $\delta^2$ (Theorem~\ref{thm:sieve}).
For a fixed interval of positive noise scales, the network size grows
only polylogarithmically in $\delta^{-1}$.
For densities on $[0,1]^d$ bounded away from zero and H\"older smooth
of order $s>2$ up to the boundary, we approximate the density on a
coarser spatial grid of width $r$. With the stopping scale set to
$\sigmamin=r^s$, we use the stability bound in Proposition~\ref{prop:cube-stability}
to obtain an integrated squared denoising error of $O(r^{2s}+\delta^2)$
while reducing the network size bound from
$\widetilde O(r^{-sd})$ to $\widetilde O(r^{-d})$
(Theorem~\ref{thm:cube-approx}).

\item \emph{Nearly minimax optimal rates in total variation.}
\clubpenalty=10000
With $n$ independent observations, we obtain the following bounds on the
expected total variation (TV) error of both continuous and
Euler samplers. For sub-Gaussian densities on
$\R^d$ with Gaussian smoothing bias $O(\sigma^\beta)$ in $L^1$,
\mbox{$\beta\in(0,2]$}, the error is
$\widetilde O(n^{-\beta/(2\beta+d)})$ (Theorem~\ref{thm:main}).
When the tail and bias bounds are sufficiently large,
Theorem~\ref{thm:lower} gives a minimax lower bound with the same exponent.
For densities supported on $[0,1]^d$, bounded away from zero there and
H\"older smooth of order $s>2$ up to the boundary, the error is
$\widetilde O(n^{-s/(2s+d)})$ (Theorem~\ref{thm:cube-tv}).
Appendix~\ref{app:lower} proves that this exponent is minimax optimal when
the cube class contains a H\"older neighborhood of the uniform density.
\end{enumerate}

\subsection{Related Work}\label{sec:related}

\paragraph{Analyticity and approximation.}
In the scalar Gaussian channel, \citet[Propositions~6 and~8]{guo2011mmse}
bound posterior moments and give sufficient conditions for analyticity
of the minimum mean-square error (MMSE) in the signal-to-noise ratio.
For a scalar signal with $|Y|\leq A$ and $A>0$,
\citet[Lemma~2 and Theorem~4]{dytso2021} show that at every real center
the Taylor series of the conditional signal mean in $x$ has radius of
convergence at least $\sigma^2/(2Ae)$. For posterior expectations of prior-integrable quantities,
the approximation bounds of
\citet[Corollary~4.7 and Theorem~5.5]{herrmann2020} depend on the
chosen compact observation domain, the fixed nondegenerate Gaussian
noise covariance, and the numerator and normalizing factor of the
posterior expectation.

For flow matching with linear interpolation from a Gaussian source,
\citet[Lemma~4.3]{gao2026flow} use the posterior at a real center to
keep the denominator away from zero under complex time perturbations.
Under Gaussian-channel regularity, the population velocity has a radius
of analyticity in time of at least $c(1-t)/A$ for $x\in[-A,A]^d$,
$A\geq1$, and $t\in[0,1)$. Theorem~\ref{thm:analytic} uses the
same normalization for the denoising function. A tail bound on the
posterior moment controls simultaneous perturbations in space and
noise scale on a set of high probability for each target law.

\citet[Theorem~3.6]{opschoor2022} give exponential ReLU approximation
bounds, including first-derivative bounds, for holomorphic functions
on prescribed complex neighborhoods. Given a finite cover,
\citet[Lemma~5.6]{gatmiry2025} construct piecewise polynomial
approximations to posterior means, and hence scores, for arbitrary
bounded mixing laws. At a fixed ratio of covering radius to noise
scale, the degree grows polylogarithmically with inverse accuracy.
If the mixing law assigns uniformly positive mass to balls of the covering
radius centered on its support, their Theorem~1.2 also gives a high-probability
TV bound for sampling from the convolution of the mixing law with a fixed Gaussian.
For compact supports satisfying a covering bound,
\citet[Theorem~1]{mu2026} construct a single deep ReLU network for data
prediction and bound the mean squared error of its induced score at each
time in the approximation interval. For sub-Gaussian targets,
Theorem~\ref{thm:sieve} bounds the integrated squared error in approximating
the conditional noise mean across the training scales.

For densities in the Besov space $B^s_{p,q}$ with $s>d(1/p-1/2)_+$,
\citet{oko2023} construct an $L^2$ B-spline approximation and use the
diffused basis functions to approximate the score by a ReLU network.
For conditional diffusion models, \citet{fuconditional} use local
Taylor polynomials in Gaussian convolution integrals to approximate the
smoothed conditional density and its gradient, and hence the score.
Our cube construction uses one piecewise polynomial approximation $g$
of the density $p$ throughout the small-noise interval.
Proposition~\ref{prop:cube-stability} bounds the integrated squared
difference between their denoisers by $\KL(p\|g)$.

\begin{samepage}
\paragraph{Statistical guarantees for diffusion models.}
Table~\ref{tab:closest-work} compares the assumptions, estimation methods, and TV error bounds.\par
\end{samepage}

\begin{table}[!t]
\centering
\small
\setlength{\tabcolsep}{3pt}
\setlength{\defaultaddspace}{0.76em}
\renewcommand{\arraystretch}{1}
\begin{tabularx}{\textwidth}{@{}>{\raggedright\arraybackslash}p{0.15\textwidth}
 >{\raggedright\arraybackslash}X
 >{\raggedright\arraybackslash}p{0.235\textwidth}
 >{\raggedright\arraybackslash}p{0.215\textwidth}@{}}
\toprule
Work & Assumptions & Estimation method & TV bound \\
\midrule
\citet{oko2023}
& Besov density $p$ of order $s$ on a cube, $0<c\le p\le C$, $C^\infty$ on a boundary strip
& One ReLU score network trained across time
& $\widetilde O(r_n(s))$ \\
\addlinespace
\citet{zhang2024}
& Sub-Gaussian density on $\R^d$ with Sobolev regularity of order $\beta\in(0,2]$
& Thresholded kernel score estimator
& $\widetilde O(r_n(\beta))$ \\
\addlinespace
\citet{tanglinyang2025}
& $s$-H\"older density bounded away from zero on a cube
& One ReLU score network per time interval
& $\widetilde O(r_n(s))$ with probability at least $1-1/n$ \\
\addlinespace
\citet*{fangu2025}
& $s$-H\"older density on a cube, $0<c\le p\le C$
& One ReLU score network trained across time
& $\widetilde O(r_n(s))$ \\
\addlinespace
\multirow[t]{2}{=}{\raggedright\citet{fu2025}}
& Sub-Gaussian law on $\R^d$, fixed~$d\geq3$, admissible stopping time $t_0$
& \multirow[t]{3}{=}{\raggedright One ReLU score network trained across time}
& $\widetilde O(n^{-1/2}t_0^{-d/4})$ for the smoothed target \\
\addlinespace[0.4em]
& Same tail and dimension conditions, with Sobolev regularity of order $s\in(0,2]$
&
& $\widetilde O(r_n(s))$ \\
\addlinespace
\citet{dou2024}
& $s$-H\"older density on a cube, $0<c\le p\le C$
& Explicit score estimators for different noise regimes
& $O(r_n(s))$ \\
\addlinespace
\multirow[t]{2}{=}{\raggedright Our work}
& Sub-Gaussian density on $\R^d$ with $L^1$ smoothing bias $O(\sigma^\beta)$, $\beta\in(0,2]$
& \multirow[t]{5}{=}{\raggedright Noise prediction by ERM over deep ReLU networks, with one fixed scale--noise pair per observation}
& $\widetilde O(r_n(\beta))$ \\
\addlinespace[0.4em]
& Density supported on $[0,1]^d$, bounded away from zero and $s$-H\"older up to the boundary, $s>2$
&
& $\widetilde O(r_n(s))$ \\
\bottomrule
\end{tabularx}
\caption{Statistical guarantees for diffusion models in fixed dimension.
Here \mbox{$r_n(a)=n^{-a/(2a+d)}$}. Unless otherwise indicated, the bounds
are on the expected TV distance to the original target.}
\label{tab:closest-work}
\end{table}

The Sobolev result of \citet[Theorem~3.8]{zhang2024} allows the density
to approach zero. For general sub-Gaussian targets, their Remark~3.10 bounds
the expected TV error by the TV distance between the original and smoothed
laws at $t=\sigma^2$ plus $\widetilde O((n\sigma^d)^{-1/2})$.
Under our $O(\sigma^\beta)$ bound on the $L^1$ smoothing bias, taking
$\sigma=n^{-1/(2\beta+d)}$ gives the Sobolev exponent $\beta/(2\beta+d)$
on our full-space class.

The statistical term above controls the sampling error relative to the smoothed
target. In dimensions $3\le d\lesssim\sqrt{\log n}$, \citet[Theorems~2 and~3]{fu2025}
bound this error for $\alpha$-sub-Gaussian targets. The stopping time $t_0$
must satisfy $\tfrac12\alpha^2 n^{-2/d}\log n<t_0\leq1$ and allow a choice
of the network parameter $k$ satisfying the bounds in their Theorem~2.
Combining this estimate with an $L^1$ smoothing bias bound for Sobolev
densities gives their Corollary~1 for the original target.

For each fixed $d\geq3$, integrating
the tail bound in their Theorem~2 gives a time-integrated squared score error
of order $\widetilde O(n^{-1}t_0^{-d/2})$ in expectation over the training
sample. Their Appendix~E.2 bounds the continuous sampler's expected TV error
relative to the smoothed target by a constant times the square root of this
expectation plus an exponentially
small initialization term. Rescaling their Ornstein--Uhlenbeck observation by
$e^{t_0}$ gives $\sigmamin=\sqrt{e^{2t_0}-1}\asymp\sqrt{t_0}$ for small
$t_0$. Hence $n^{-1/2}t_0^{-d/4}\asymp(n\sigmamin^d)^{-1/2}$ in the
common small-noise range. Up to logarithmic factors,
Theorem~\ref{thm:smoothed} gives the same TV rate for both continuous
and Euler samplers in every fixed dimension.

{\clubpenalty=10000
On bounded domains, \citet{holk2026} use spectral approximation to analyze
a diffusion reflected at the boundary. With additive Gaussian
noise, mass can cross the support boundary, which affects the choice of
stopping scale. For Besov densities on $[0,1]^d$,
\citet[Corollary~2 and Lemma~27]{fu2025} use an $L^1$ bound of order
$\sigma^s$ on the Gaussian smoothing bias for $0<s\leq2$. For the uniform
density extended by zero, the $L^1$ bias is of order $\sigma$
(Proposition~\ref{prop:boundary-bias}), so smoothness on the cube alone
does not imply an $O(\sigma^s)$ bias for $s>1$.
\citet[Theorem~5.1]{oko2023} impose $C^\infty$ regularity on an inner
boundary strip for their upper bound on expected TV error and give a lower bound over a
Besov ball \citep[Assumptions~2.4 and~2.6 and Proposition~5.2]{oko2023}.
\citet{yakovlev2025} identify a gap in the variance estimate used in
the proof of that upper bound \citep[Theorem~C.4, Eq.~(69)]{oko2023}.\par}

For conditional densities on a cube,
\citet*[Eq.~(8), Theorem~1 and Remark~2]{tanglinyang2025} bound the conditional
TV error averaged over the covariates. Their empirical score-matching objective
decomposes over dyadic time intervals, each with its own ReLU score network.
With no covariates, these networks use $\widetilde O(n^{d/(2s+d)})$ nonzero
parameters in total and yield the high-probability rate in
Table~\ref{tab:closest-work}.
\citet[Theorem~12]{dou2024} construct explicit score estimators for different
noise regimes. Integrating their squared score error bounds over these regimes
gives the minimax rate in expected TV without logarithmic loss for
$s$-H\"older densities bounded above and away from zero on a cube in fixed dimension.

For densities bounded above and away from zero on a cube,
\citet*[Theorem~3.2]{fangu2025} obtain an expected TV rate of
$\widetilde O(n^{-s/(2s+d^*)})$ when the density factors into $s$-H\"older
functions, each depending on at most $d^*$ coordinates. For $d^*=d$ and
$s>2$, their exponent agrees with ours. Both results allow the same
H\"older order $s$ in the interior of the cube and up to its boundary.

Tang et al., Fan et al., and \citet{fu2025} average each observation's
contribution to the empirical risk over time and Gaussian noise.
\citet[Proposition~29]{kwon2026} establish an oracle inequality for this
integrated risk when the density is
bounded above and away from zero on a cube. \citet[Section~4.1]{oko2023}
resample a data index for each of their $n$ importance-sampling draws, whereas
each original observation contributes exactly one term to~\eqref{eq:erm}
with its own fixed noise scale and Gaussian vector.

The path comparisons used to pass from prediction to
sampling draw on classical time reversal and relative entropy formulas
\citep{foellmer1985,haussmann1986}. Related diffusion analyses use
Girsanov's theorem \citep{chen2023} and change of measure on sets of
high probability \citep{lee2023}.

The rest of the paper is organized as follows.
Section~\ref{sec:model} introduces the Gaussian channel, the target classes,
and the training procedure. Sections~\ref{sec:analytic} and~\ref{sec:main}
present the main analytic and statistical results.
Sections~\ref{sec:approximation} and~\ref{sec:estimation} use the network
approximations to bound the integrated squared denoising error
(Appendices~\ref{app:sieve-proof}, \ref{app:cube-small}, and~\ref{app:networks}).
Section~\ref{sec:sampling} uses path-space relative entropy to control the
sampling error for the smoothed target and incorporates the Gaussian
smoothing bias to derive the two TV bounds
(Appendices~\ref{app:entropy-proof} and~\ref{app:bias}).
Appendix~\ref{app:lower} proves the minimax lower bounds for both target
classes. Section~\ref{sec:discussion} outlines directions for future work.

\section{Gaussian Observations and Target Classes}\label{sec:model}

We use empirical risk minimization to predict the standard Gaussian noise
$Z$ from the noisy observation $X_\sigma=Y+\sigma Z$ and the noise scale $\sigma$.
The relation between
the conditional noise mean and the score function converts the learned predictor into
a drift estimate for reverse diffusion sampling.

\subsection{Notation}

We write $*$ for convolution on $\R^d$.
For a kernel $k$ and a finite signed measure $\mu$,
\[
 (k*\mu)(x)=\int_{\R^d}k(x-y)\,\mu(dy).
\]
When $\mu$ has density $g$, we also write $k*g$.
We use the Euclidean norm for vectors unless
otherwise indicated. For a probability measure $\mu$ and a vector-valued
function $g$, let
$\|g\|_{L^2(\mu)}^2=\int\|g(x)\|_2^2\,\mu(dx)$.
When $\mu$ has density $q$, we also write $L^2(q)$.
For $c\geq0$, let $\clip_c(z)=\max\{-c,\min\{c,z\}\}$ for scalars
and apply this map coordinatewise to vectors.
For probability measures $P,Q$, write
\[
 \TV(P,Q)=\sup_A|P(A)-Q(A)|,\qquad
 \KL(P\|Q)=\int\log(dP/dQ)\,dP \quad\text{if }P\ll Q.
\]
We set $\KL(P\|Q)=+\infty$ when $P$ is not absolutely continuous with respect to $Q$.
The Sobolev space $W^{2,1}(\R^d)$ consists of
$L^1(\R^d)$ functions whose weak derivatives up to order two also belong
to $L^1(\R^d)$. Constants $C,c$
may change between displays. 
The notation $\widetilde O$ suppresses logarithmic
factors in the asymptotic parameters. We use $\N_0=\{0,1,\ldots\}$
and the multi-index conventions $|\alpha|=\sum_i\alpha_i$ and
$\alpha!=\prod_i\alpha_i!$.

\subsection{The Gaussian Channel}

Let $\varphi_{\sigma^2}$ be the density of $N(0,\sigma^2I_d)$, where $\sigma>0$
is a standard deviation. For independent random variables $Y\sim P$ and $Z\sim N(0,I_d)$, define
\begin{equation}
 X_\sigma=Y+\sigma Z,\qquad q_\sigma(x)=\int\varphi_{\sigma^2}(x-y)P(dy).
 \label{eq:channel}
\end{equation}
We write $Y^{(j)}$ and $Z^{(j)}$ for the $j$th coordinates of $Y$ and $Z$.
For any probability law $P$, $q_\sigma$ is smooth and strictly positive
at every positive scale. We also use $q_\sigma$ to denote the corresponding
probability measure.
Differentiating the Gaussian kernel with respect to $x$ and applying Bayes' formula gives
\begin{equation}
 \mstar(\sigma,x):=\E[Z\mid X_\sigma=x]
 =\frac{\int (x-y)\sigma^{-1}\varphi_{\sigma^2}(x-y)P(dy)}{q_\sigma(x)}
 =-\sigma\nabla\log q_\sigma(x).
 \label{eq:noise-score}
\end{equation}
The ratio therefore defines the conditional noise mean $\mstar(\sigma,x)$
for every $(\sigma,x)\in(0,\infty)\times\R^d$.

\subsection{Tail and Density Regularity Conditions}\label{sec:cube-model}
Let $\calP_\beta(K,L_0)$ be the set of targets satisfying
Assumptions~\ref{ass:tail} and~\ref{ass:bias}.

\begin{assumption}[Sub-Gaussianity]\label{ass:tail}
For a fixed $K>0$, the target belongs to
\begin{equation}
 \calP(K)=\{P:\E_P\exp(\|Y\|_2^2/K^2)\leq2\}.
 \label{eq:tail-class}
\end{equation}
\end{assumption}

\begin{assumption}[Gaussian smoothing bias in $L^1$]\label{ass:bias}
For fixed $\beta\in(0,2]$ and $L_0>0$, the target has a density $p$
satisfying
\begin{equation}
 \|p*\varphi_{\sigma^2}-p\|_1\leq L_0\sigma^\beta,\qquad \sigma\in(0,1].
 \label{eq:bias}
\end{equation}
\end{assumption}

\begin{remark}[Classical density smoothness]\label{rem:besov}
For $\beta\in(0,2)$, the bias bound~\eqref{eq:bias} holds for some finite
$L_0$ if and only if $p$ belongs to the Besov space $B^\beta_{1,\infty}(\R^d)$.
This space consists of functions $f\in L^1(\R^d)$ whose centered second
differences satisfy $\int_{\R^d}|f(x+v)-2f(x)+f(x-v)|\,dx\leq C\|v\|_2^\beta$
for some $C<\infty$ and every $v\in\R^d$ with $\|v\|_2\leq1$.
At $\beta=2$, the exact condition is
that the distributional Laplacian $\Delta p$ be a finite signed Radon
measure. Membership in $W^{2,1}(\R^d)$ is sufficient but not necessary.
Appendix~\ref{app:bias} gives the norm equivalences and the endpoint
identity~\eqref{eq:endpoint}.
\end{remark}

\begin{assumption}[H\"older density on the unit cube]\label{ass:cube-density}
Fix $s>2$, $\kappa>0$, and $M>0$. Let $\mathcal D=[0,1]^d$,
$k=\lceil s\rceil-1$, and $\alpha=s-k\in(0,1]$.
The target law $P$ admits a density $p$ supported on $\mathcal D$ such that
\begin{equation}
 \inf_{y\in\mathcal D}p(y)\geq\kappa,\qquad
 \|p\|_{C^{k,\alpha}(\mathcal D)}\leq M .
 \label{eq:cube-class}
\end{equation}
\end{assumption}

Write $\mathcal P_s(\mathcal D,\kappa,M)$ for the class of laws
satisfying Assumption~\ref{ass:cube-density}.
Derivatives extend continuously from the interior to the boundary.
We use the norm
\[
 \|p\|_{C^{k,\alpha}(\mathcal D)}
 =\max_{|\gamma|\leq k}\sup_{x\in\mathcal D}|\partial^\gamma p(x)|
 +\max_{|\gamma|=k}\sup_{\substack{x,y\in\mathcal D\\x\ne y}}
 \frac{|\partial^\gamma p(x)-\partial^\gamma p(y)|}{\|x-y\|_2^\alpha},
\]
under which the uniform density has norm one.
Here $s$ measures
smoothness on the cube, while $\beta$ in~\eqref{eq:bias} measures the
$L^1$ smoothing bias of a density on $\R^d$.

\subsection{The Empirical Denoising Risk}\label{sec:criterion}

The identity~\eqref{eq:noise-score} relates Gaussian noise prediction to
score estimation. We use denoising score matching \citep{vincent2011}
in its noise-prediction form by minimizing the empirical risk in~\eqref{eq:erm}.
Fix a minimum noise scale $\sigmamin\in(0,1/2]$ and a maximum noise scale
$\sigmamax\geq1$, and set $\ell=\log(\sigmamax/\sigmamin)$.
For each target observation, draw one Gaussian vector and one log-uniform
noise scale, and keep both draws fixed throughout training.
\begin{equation}
 Y_i\sim P,\quad Z_i\sim N(0,I_d),\quad
 \log \sigma_i\sim\operatorname{Unif}([\log \sigmamin,\log \sigmamax]),\quad
 X_i=Y_i+\sigma_iZ_i,\ i=1,\ldots,n.
 \label{eq:training}
\end{equation}
The triples $(Y_i,Z_i,\sigma_i)$, $i=1,\ldots,n$, are independent and
identically distributed (i.i.d.). Within each triple, $Y_i$, $Z_i$,
and $\sigma_i$ are mutually independent.

For a nonempty neural network class $\calF$ of measurable functions
from $[\sigmamin,\sigmamax]\times\R^d$ to $\R^d$, define
\begin{equation}
 \hat f\in\arg\min_{f\in\calF}
 \frac1n\sum_{i=1}^n\|Z_i-f(\sigma_i,X_i)\|_2^2.
 \label{eq:erm}
\end{equation}
Lemma~\ref{lem:erm-selection} gives a measurable global minimizer for
the network classes used below.

Define the integrated squared denoising error
\begin{equation}
 \calE_{\sigmamin,\sigmamax}(f;P)=
 \int_{\sigmamin}^{\sigmamax}\|f(\sigma,\cdot)-\mstar(\sigma,\cdot)\|_{L^2(q_\sigma)}^2\,\frac{d\sigma}{\sigma}.
 \label{eq:energy}
\end{equation}
The same notation is used for integration over any interval of positive noise scales.
Define the population risk $\mathcal L(f)=\E\|Z-f(\sigma,X)\|_2^2$ using
an independent observation $(\sigma,X,Z)$ drawn as in~\eqref{eq:training}. For a learned predictor, 
this expectation is conditional on the training sample.
Conditioning on $(\sigma,X)$ and averaging over the log-uniform scale gives
the excess denoising risk
\begin{equation}
 \mathcal L(f)-\mathcal L(\mstar)=\ell^{-1}\calE_{\sigmamin,\sigmamax}(f;P).
 \label{eq:regression}
\end{equation}
At noise scale $\sigma$, the true score is
$s^*(\sigma,x)=\nabla\log q_\sigma(x)=-\mstar(\sigma,x)/\sigma$ and its
estimate is $\hat s(\sigma,x)=-\hat f(\sigma,x)/\sigma$. Setting $t=\sigma^2$ gives
\[
 \calE_{\sigmamin,\sigmamax}(\hat f;P)
 =\tfrac12\int_{\sigmamin^2}^{\sigmamax^2}
 \|\hat s(\sqrt t,\cdot)-s^*(\sqrt t,\cdot)\|_{L^2(q_{\sqrt t})}^2\,dt.
\]

\subsection{The Learned Reverse Diffusion}\label{sec:definition-sampler}

With the noise variance $t=\sigma^2$ as the time parameter, the
variance-exploding stochastic differential equation (SDE)
\citep{song2021} takes the form $dV_t=dB_t$, with $V_0=Y$.
Thus $V_t=Y+B_t$, where $B_t$ is a standard
$d$-dimensional Brownian motion independent of $Y$. For each $\sigma>0$,
$V_{\sigma^2}$ has the same distribution as $X_\sigma$, namely $q_\sigma$.
Set $u=\sigmamax^2-t$, with terminal reverse time
$\overline u=\sigmamax^2-\sigmamin^2$. At reverse time $u\in[0,\overline u]$,
the noise scale is $\sigma(u)=\sqrt{\sigmamax^2-u}$ (see Table~\ref{tab:noise-time}).

\begin{table}[htbp]
\centering
\normalsize
\renewcommand{\arraystretch}{1.2}
\begin{tabular}{@{}lccc@{}}
\toprule
Sampling stage & Noise scale $\sigma$ & Forward time $t$ & Reverse time $u$ \\
\midrule
Initial & $\sigmamax$ & $\sigmamax^2$ & $0$ \\
Intermediate & $\sqrt{\sigmamax^2-u}$ & $\sigmamax^2-u$ & $u$ \\
Terminal & $\sigmamin$ & $\sigmamin^2$ & $\overline u$ \\
\bottomrule
\end{tabular}
\caption{Noise scale and time parameters during reverse sampling.}
\label{tab:noise-time}
\end{table}

For a bounded, globally Lipschitz noise predictor $f$, define the reverse
drift $b_f$ and the associated sampling process by
\begin{equation}
 b_f(u,x)=-\frac{f(\sigma(u),x)}{\sigma(u)},\qquad
 d\overline V_u^{\,f}=b_f(u,\overline V_u^{\,f})\,du+d\overline B_u,\quad
 \overline V_0^{\,f}\sim N(0,\sigmamax^2I_d).
 \label{eq:learned-sde}
\end{equation}
Under the sampler's path law, $\overline B$ is a standard $d$-dimensional
Brownian motion independent of $\overline V_0^{\,f}$. 
For a deterministic grid $\mathcal U=\{u_0,\ldots,u_N\}$ in reverse time
with $0=u_0<\cdots<u_N=\overline u$, the Euler--Maruyama approximation, initialized from
$N(0,\sigmamax^2I_d)$, is
\begin{equation}
 \widetilde V_{u_{k+1}}^{\,f}=\widetilde V_{u_k}^{\,f}
 +(u_{k+1}-u_k)b_f(u_k,\widetilde V_{u_k}^{\,f})
 +\sqrt{u_{k+1}-u_k}\,G_k,
 \label{eq:euler}
\end{equation}
where $G_k$ are i.i.d.\ standard Gaussian vectors.
We write $Q_f$ and $\widetilde Q_f$ for the laws of $\overline V_{\overline u}^{\,f}$ and
$\widetilde V_{\overline u}^{\,f}$, respectively.

\section{Local Analyticity of the Conditional Noise Mean}\label{sec:analytic}

In this section, we analyze the regularity of the conditional noise mean $\mstar$ defined in~\eqref{eq:noise-score}. 
Since $\mstar$ is a ratio,
direct derivative estimates can introduce inverse powers of $q_\sigma(x)$.
To compute the conditional noise mean at a nearby point, we reweight
the posterior distribution at the center using the ratio of the Gaussian
likelihood at the nearby point to that at the center. At each positive
noise scale, a posterior moment bound holds on a set of high
$q_\sigma$-probability. At centers in this set, the bound keeps the
denominator of the reweighted formula close to one under small complex
perturbations. The allowable perturbations give explicit lower bounds on
the radii of analyticity in space and noise scale, which guide the choice
of cell widths for local polynomial approximation.

\subsection{A Universal Conditional Moment Identity}

For each $\sigma>0$ and $x\in\R^d$, the posterior law of $Y$ given
$X_\sigma=x$ in~\eqref{eq:channel} is
$\mu_{\sigma,x}(dy)=\varphi_{\sigma^2}(x-y)\,P(dy)/q_\sigma(x)$.
For $Y\sim\mu_{\sigma,x}$, define $U=(x-Y)/\sigma$.
Since $U$ has the conditional distribution of $Z$ given $X_\sigma=x$,
the conditional noise mean satisfies $\mstar(\sigma,x)=\E_{\mu_{\sigma,x}}[U]$.
Fix $c_0=1/16$ and define the posterior exponential moment
\begin{equation}
 \Psi(\sigma,x)
 =\E_{\mu_{\sigma,x}}\bigl[\exp(c_0\|U\|_2^2)\bigr].
 \label{eq:psi}
\end{equation}

\begin{lemma}[Posterior moments]\label{lem:moments}
For any probability law $P$, any $\sigma>0$, and any $L\geq1$,
\begin{align}
 \int\Psi(\sigma,x)q_\sigma(x)\,dx&=M_d:=(1-2c_0)^{-d/2},\label{eq:psi-mean}\\
 q_\sigma\{x:\Psi(\sigma,x)>e^L\}&\leq M_de^{-L},\label{eq:psi-tail}\\
 \int\|\mstar(\sigma,x)\|_2^p q_\sigma(x)\,dx&\leq\E\|Z\|_2^p,\qquad p\geq1.
 \label{eq:noise-moments}
\end{align}
Moreover $\Psi(\sigma,x)$ is finite at any $x$ and
\begin{equation}
 \Psi(\sigma,x)=(1-2c_0)^{-d/2}
 \frac{q_{\sigma/\sqrt{1-2c_0}}(x)}{q_\sigma(x)}.
 \label{eq:psi-ratio}
\end{equation}
\end{lemma}
\begin{proof}
The tower property gives
$\int\Psi(\sigma,x)q_\sigma(x)\,dx=\E\exp(c_0\|Z\|_2^2)$. The Gaussian exponential
moment equals $M_d$. Markov's inequality gives~\eqref{eq:psi-tail}.
Conditional Jensen's inequality gives~\eqref{eq:noise-moments}.
Multiplying the Gaussian likelihood in the posterior by
$\exp(c_0\|x-y\|_2^2/\sigma^2)$ and combining the exponents proves
\eqref{eq:psi-ratio}. Its numerator is finite and its denominator
is positive, so $\Psi(\sigma,x)<\infty$ for every $x$.
\end{proof}

For a bounded predictor, the tail bound in~\eqref{eq:psi-tail} and
Lemma~\ref{lem:exceptional-mass} together bound the contribution of
observations with $\Psi(\sigma,x)>e^L$ to the mean squared approximation
error at scale $\sigma$.

\subsection{Holomorphic Extension and Derivative Bounds}

The conditional noise mean $\mstar$ is real analytic at $(\sigma,x)$ if
and only if it admits a jointly holomorphic extension to a complex
neighborhood of that point. The posterior moment bound
$\Psi(\sigma,x)\leq e^L$ gives explicit radii for a polydisc centered at
$(\sigma,x)$ and a uniform bound on the extension there. Cauchy's estimates
then control the Taylor coefficients. On a real cell whose half-widths are at most a
fixed fraction of the corresponding radii, the Taylor truncation error
decays geometrically with the polynomial degree. Our use of holomorphic
extensions for polynomial approximation is motivated by \citet{herrmann2020},
who study posterior expectations at fixed noise covariance.

\begin{theorem}[Local joint analyticity]\label{thm:analytic}
There are constants $c,C>0$ depending only on $d$ with the following
property. For an arbitrary probability law $P$, suppose that
$\Psi(\sigma,x)\leq e^L$, where $\sigma>0$ and $L\geq1$.
Then $\mstar$ has a jointly holomorphic extension in the complex scale
$\zeta\in\C$ and observation $z\in\C^d$ to the polydisc
\begin{equation}
 |\zeta-\sigma|<c\sigma/L,\qquad
 \max_{1\leq i\leq d}|z_i-x_i|<c\sigma/\sqrt L,
 \label{eq:polydisc}
\end{equation}
and the extension has complex Euclidean norm at most $C\sqrt L$.
For $k\in\N_0$ and $\alpha\in\N_0^d$, its real derivatives satisfy
\begin{equation}
 \|\partial_\sigma^k\partial_x^\alpha\mstar(\sigma,x)\|_2
 \leq C\sqrt L\,k!\alpha!
 \left(\frac{CL}{\sigma}\right)^k
 \left(\frac{C\sqrt L}{\sigma}\right)^{|\alpha|}.
 \label{eq:cauchy}
\end{equation}
\end{theorem}

\begin{figure}[!htb]
\centering
\includegraphics[width=7.5cm]{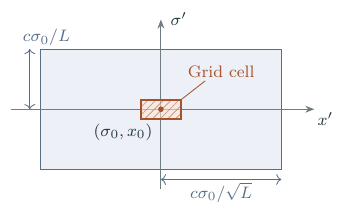}
\caption{For $d=1$, the outer rectangle shows the real slice of the polydisc
in~\eqref{eq:polydisc} at a center $(\sigma_0,x_0)$ satisfying
$\Psi(\sigma_0,x_0)\le e^L$. On the hatched cell, we approximate $\mstar$
by a Taylor polynomial.}
\label{fig:analytic-neighborhood}
\end{figure}

At any real center with $\sigma>0$, taking $L=\max\{1,\log\Psi(\sigma,x)\}$
gives local analyticity. For fixed $\sigma$ and $L\geq1$, the two radii
in~\eqref{eq:polydisc}, illustrated in Figure~\ref{fig:analytic-neighborhood}
for $d=1$, apply to all centers outside a set of $q_\sigma$-probability
at most $M_de^{-L}$ by~\eqref{eq:psi-tail}.

\Needspace{13\baselineskip}

\begin{proof}
We first express the conditional noise mean at nearby real parameters
as a ratio of posterior expectations at the center. We then use the
posterior moment bound to show that the denominator remains nonzero
under small complex perturbations.

\textit{Step 1: A posterior representation at the fixed center.}
Fix $(\sigma,x)$ as in the theorem. All expectations below are taken with
respect to $\mu_{\sigma,x}$.
Write $\zeta=\sigma(1+w)$ and $z=x+\sigma v$, where $w\in\C$ and $v\in\C^d$.
We use the complex bilinear extension of the Euclidean inner product,
so $v^\top v$ involves no complex conjugation. The change in the Gaussian
exponent from $(\sigma,x)$ to $(\zeta,z)$ is
\begin{equation}
 A(w,v,U)=
 \frac{1-(1+w)^{-2}}2\|U\|_2^2
 -\frac{v^\top U}{(1+w)^2}
 -\frac{v^\top v}{2(1+w)^2}.
 \label{eq:complex-exponent}
\end{equation}
The Gaussian normalizing factor cancels in the ratio of posterior expectations.
Since $(z-Y)/\zeta=(U+v)/(1+w)$, the candidate extension is
\begin{equation}
 \mstar(\zeta,z)=\frac1{1+w}
 \frac{\E_{\mu_{\sigma,x}}[(U+v)e^{A(w,v,U)}]}
      {\E_{\mu_{\sigma,x}}e^{A(w,v,U)}}.
 \label{eq:complex-mean}
\end{equation}
For real $\zeta,z$ in the neighborhood, Bayes' formula shows that this
expression agrees with the original conditional noise mean.

\textit{Step 2: Nonvanishing of the denominator and a bound on the ratio.}
We control the change in the denominator by bounding $\E|e^A-1|$.
Let $T=\|U\|_2/\sqrt L$. By the concavity of $r\mapsto r^{1/L}$,
\begin{equation}
 \E e^{c_0T^2}
 \leq\left(\E e^{c_0\|U\|_2^2}\right)^{1/L}\leq e.
 \label{eq:scaled-exponential}
\end{equation}
For $|w|\leq1/4$, the scale perturbation in~\eqref{eq:complex-exponent}
contributes at most $C|w|\|U\|_2^2$ to $|A|$, while the spatial
perturbation contributes at most
$C_d(\|v\|_\infty\|U\|_2+\|v\|_\infty^2)$.
Since $\|U\|_2=\sqrt L\,T$, choosing $|w|\leq c/L$ and
$\|v\|_\infty\leq c/\sqrt L$ gives $|A|\leq C_dc(1+T^2)$ for $c<1/4$.
First restrict $c$ so that $C_dc\leq c_0/4$.
For $t\geq0$,
\[
 (1+t^2)e^{c_0t^2/4}
 \leq\left(1+\frac{4}{3ec_0}\right)e^{c_0t^2}.
\]
Using $|e^A-1|\leq|A|e^{|A|}$ and~\eqref{eq:scaled-exponential}, we obtain
\[
 \E|e^A-1|
 \leq C_dc e^{C_dc}\E[(1+T^2)e^{c_0T^2/4}]
 \leq C'_dc.
\]
Here $C'_d$ is independent of $c,L$ and the center posterior.
Decreasing $c$ once more makes the right-hand side at most $1/4$.
Hence $|\E e^A-1|\leq1/4$, so $|\E e^A|\geq3/4$ throughout the polydisc.
Since $\|U+v\|_2\leq C_d\sqrt L(1+T)$, the bound on $|A|$ and
the exponential moment estimate~\eqref{eq:scaled-exponential} give
\[
 \E[\|U+v\|_2 e^{|A|}]
 \leq C_d\sqrt L\,\E[(1+T)e^{c_0T^2/4}]
 \leq C_d\sqrt L.
\]
Combining these bounds with $|1+w|\geq3/4$ gives the bound $C\sqrt L$
for the extension in~\eqref{eq:complex-mean}.

\textit{Step 3: Holomorphy and derivative bounds.}
For fixed $U$, both integrands in~\eqref{eq:complex-mean} are
holomorphic in $(w,v)$ wherever $1+w\ne0$. Throughout the polydisc,
their norms are bounded by $C_d\sqrt L(1+T)e^{c_0T^2/4}$, which is
integrable by~\eqref{eq:scaled-exponential}. On the product of boundary
circles of any smaller closed polydisc, this same envelope allows us to
interchange posterior expectation and the iterated Cauchy integral.
Thus each expected integrand has a Cauchy integral representation in the
interior and is jointly holomorphic there. The denominator bound in
Step~2 gives holomorphy of the ratio on the entire open polydisc.

Cauchy's estimates \citep[Ch.~I, Eq.~(3.11)]{demailly2012} with radii
$R_\sigma=c\sigma/(2L)$ and $R_x=c\sigma/(2\sqrt L)$ bound the norm of
the $(k,\alpha)$ derivative at the center by
$C_d\sqrt L\,k!\alpha!R_\sigma^{-k}R_x^{-|\alpha|}$.
At this point, the complex derivatives agree with the real derivatives of $\mstar$,
giving~\eqref{eq:cauchy} with constants depending only on $d$.
\end{proof}

\begin{example}[Exact radius of convergence for a symmetric two-point distribution]
\label{ex:two-point-radius}
Following the symmetric example of \citet{dytso2021}, give $-a$ and $a$
equal mass in dimension one, with $a>0$. The posterior
odds in favor of $a$ are $\exp(2ax/\sigma^2)$, so
\[
 \mstar(\sigma,x)=\frac{x-a\tanh(ax/\sigma^2)}{\sigma}.
\]
At $x=0$, the nearest complex poles in the observation variable are
$\pm i\pi\sigma^2/(2a)$. Here $\log\Psi(\sigma,0)=c_0a^2/\sigma^2$.
For $a/\sigma\geq c_0^{-1/2}$, taking $L=\log\Psi(\sigma,0)$ in
Theorem~\ref{thm:analytic} gives a spatial radius of order
$\sigma^2/a$, the same order as the exact radius. Thus a spatial radius
of order $\sigma$ at every center would fail even for a bounded target.
\end{example}

At the midpoint in Example~\ref{ex:two-point-radius}, $\mstar(\sigma,0)=0$
for every $\sigma>0$, so the radius of convergence in the scale
variable is infinite there. With unequal masses, the prior odds can offset
the Gaussian likelihood ratio near the less likely atom. The posterior
weights then vary rapidly with both the observation and the scale.

At a real center $(\sigma,x)$, let $R_x$ be the supremum of the radii
$r$ for which $z\mapsto\mstar(\sigma,z)$ extends holomorphically to
$\|z-x\|_\infty<r$. Define $R_\sigma$ analogously for
$\zeta\mapsto\mstar(\zeta,x)$ on $|\zeta-\sigma|<r$.
Any joint extension restricts to both slices, so its spatial and scale
radii are at most $R_x$ and $R_\sigma$, respectively.

\begin{proposition}[Sharpness of the radii of analyticity]
\label{prop:sharp-radii}
For every $d\geq1$, every sufficiently large $L$ and every $\sigma>0$,
there exist a two-point law $P$ on $\R^d$ and a set $E$ with
$q_\sigma(E)\geq c_d L^{-1/2}e^{-L/2}$ such that, at every $x\in E$,
$\Psi(\sigma,x)\leq e^L$ and
\[
 R_x\asymp\frac{\sigma}{\sqrt L},\qquad
 R_\sigma\asymp\frac{\sigma}{L},\qquad
 \|\mstar(\sigma,x)\|_2\asymp\sqrt L .
\]
The constants depend only on $d$. For any fixed $A>0$, even after
excluding a set of $q_\sigma$-probability at most $Ae^{-L}$, no bound
uniform over target laws can improve the order in $L$ of either radius
or of the norm bound in Theorem~\ref{thm:analytic}.
\end{proposition}

\begin{proof}
Let $e_1$ be the first coordinate vector, set $a=\sigma\sqrt L$, and take
\[
 P=\frac{\delta_0+e^{L/2}\delta_{ae_1}}{1+e^{L/2}},\qquad
 E=\left\{x: |x_1|\leq\frac{\sigma}{\sqrt L},\
                  \|x-x_1e_1\|_2\leq\sigma\right\}.
\]
Conditional on $Y=0$, the two restrictions defining $E$ are independent.
The second holds with a positive probability depending only on $d$,
equal to one for $d=1$. Hence
\[
 q_\sigma(E)\geq \frac{c_d}{1+e^{L/2}}\,
 \PP\bigl(|Z^{(1)}|\leq L^{-1/2}\bigr)
 \geq c'_d L^{-1/2}e^{-L/2}.
\]
For $x\in E$, either value of $Y$ gives
$\|U\|_2^2\leq(\sqrt L+1/\sqrt L)^2+1\leq5L$.
Thus $\Psi(\sigma,x)\leq e^{5L/16}$, and Theorem~\ref{thm:analytic}
gives both lower bounds on the radii and the upper bound on the norm.

Keep the atoms and their masses fixed as the scale varies. The posterior
odds in favor of $ae_1$ and the conditional noise mean extend
meromorphically for $\zeta\ne0$ via
\[
 \omega(\zeta,z)=\exp\left(\frac L2+\frac{az_1-a^2/2}{\zeta^2}\right),
 \qquad
 \mstar(\zeta,z)=\frac1\zeta
 \left(z-ae_1\frac{\omega(\zeta,z)}{1+\omega(\zeta,z)}\right).
\]
For $x\in E$, put $v=x_1\sqrt L/\sigma\in[-1,1]$. At the real center, we have
$\omega(\sigma,x)=e^v$, so the first coordinate of the mean is
\[
 \frac{v}{\sqrt L}-\sqrt L\,\frac{e^v}{1+e^v}.
\]
Its absolute value is at least $c\sqrt L$ for all sufficiently large $L$.

At $\omega=-1$, the numerator $z_1(1+\omega)-a\omega$ of the first
coordinate equals $a\ne0$. Thus the zeros of $1+\omega$ give genuine
poles on both slices. At fixed $\zeta=\sigma$, the
poles occur at $z_1=(2j+1)i\pi\sigma/\sqrt L$, $j\in\Z$. The other
coordinates enter the mean linearly, so
\[
 R_x=\frac{\sigma}{\sqrt L}\sqrt{v^2+\pi^2}.
\]
At fixed $z=x$, the exponent in $\omega$ is
$L/2+\sigma^2(v-L/2)/\zeta^2$. Setting it equal to $i\pi$ gives a pole at
\[
 \zeta_*=\sigma\sqrt{\frac{1-2v/L}{1-2i\pi/L}},
\]
where we choose the square root with positive real part. Writing
$w=\zeta_*/\sigma$ and using $|w+1|\geq1$ gives
\[
 R_\sigma\leq|\zeta_*-\sigma|
 =\sigma\frac{|w^2-1|}{|w+1|}
 \leq\frac{2\sigma|i\pi-v|}{L|1-2i\pi/L|}
 \leq\frac{2\sigma\sqrt{\pi^2+1}}{L}.
\]
Finally, $q_\sigma(E)/(Ae^{-L})\to\infty$ as $L\to\infty$.
Every set of probability at least $1-Ae^{-L}$ therefore meets $E$
in a set of positive probability for all sufficiently large $L$.
The two poles limit the radii of any joint extension there, and its
norm is already at least $c\sqrt L$ at the real center.
Taking $\sigma=L^{-1/2}$ fixes the support at $\{0,e_1\}$ as the masses
vary with $L$.
\end{proof}

For densities with controlled smoothing bias in $L^1$, we can
take both radii proportional to $\sigma$ outside a set of probability
$O(\sigma^\beta)$ as $\sigma\downarrow0$.

\begin{corollary}[Radii of analyticity at the noise scale]\label{cor:noise-scale-radii}
Suppose $p$ satisfies Assumption~\ref{ass:bias}. For each $\sigma\in(0,1]$
there is a set $\Omega_\sigma\subset\R^d$ with $q_\sigma(\Omega_\sigma^c)\leq L_0 \sigma^\beta/2$.
At every $x\in \Omega_\sigma$, $\mstar$ has a jointly holomorphic extension to
\[
 |\zeta-\sigma|<c_d \sigma,\qquad \max_i|z_i-x_i|<c_d \sigma ,
\]
with norm at most $C_d$, where $c_d,C_d>0$ depend only on $d$.
\end{corollary}
\begin{proof}
Put $\lambda=(1-2c_0)^{-1/2}$ and $\Omega_\sigma=\{x:q_{\lambda \sigma}(x)\leq2q_\sigma(x)\}$.
By~\eqref{eq:psi-ratio}, $\Psi(\sigma,x)\leq2M_d$ for $x\in\Omega_\sigma$, so
Theorem~\ref{thm:analytic} applies with $L=\max\{1,\log(2M_d)\}$.
Markov's inequality for $(q_{\lambda \sigma}/q_\sigma-1)_+$ under $q_\sigma$ gives
\[
 q_\sigma(\Omega_\sigma^c)\leq\int(q_{\lambda \sigma}-q_\sigma)_+\,dx
 =\tfrac12\|q_{\lambda \sigma}-q_\sigma\|_1 .
\]
For $c_0=1/16$, the variances satisfy
$(\lambda\sigma)^2=\sigma^2+(\sigma/\sqrt7)^2$.
The Gaussian convolution identity therefore gives
$q_{\lambda \sigma}-q_\sigma=\varphi_{\sigma^2}*(q_{\sigma/\sqrt7}-p)$.
Thus $\|q_{\lambda \sigma}-q_\sigma\|_1\leq\|q_{\sigma/\sqrt7}-p\|_1
\leq L_0(\sigma/\sqrt7)^\beta$ by $L^1$ contraction and~\eqref{eq:bias},
since $\sigma/\sqrt7\in(0,1]$. The exceptional probability is therefore
at most $L_0\sigma^\beta/(2\,7^{\beta/2})\leq L_0\sigma^\beta/2$.
\end{proof}

For $x\in\Omega_\sigma$, rescaling the displacements from $(\sigma,x)$ by
$c_d\sigma$ gives a holomorphic function bounded by $C_d$ on the unit
polydisc. On the concentric polydisc of radius $1/2$, Cauchy's estimates
bound the Taylor truncation error at degree $k$ in each variable by
$C'_d2^{-k}$, so the degree required for a fixed accuracy is independent
of $\sigma$.

\subsection{Stability under Density Approximation}\label{sec:density-stability}

As $\sigma$ decreases, the cells shrink, so covering a fixed region
requires more Taylor polynomials. For smooth densities on the cube,
we use the same density approximation on a coarser grid at all small
noise scales.
For any density $p$, write $q_\sigma^p=p*\varphi_{\sigma^2}$ and
$m_p(\sigma,x)=-\sigma\nabla\log q_\sigma^p(x)$.
When $p$ is the density of $P$, we have $q_\sigma^p=q_\sigma$ and $m_p=\mstar$.

\begin{proposition}[Stability of the conditional noise mean on a cube]
\label{prop:cube-stability}
Let $p,g$ be probability densities supported on $\mathcal D=[0,1]^d$
and suppose $\kappa\leq p,g\leq M$ almost everywhere on $\mathcal D$,
where $\kappa>0$. Set $\varepsilon=\|p-g\|_{L^\infty(\mathcal D)}$.
For every $x\in\mathcal D$ and $\sigma\in(0,1]$, both $m_p$ and $m_g$
admit jointly holomorphic extensions to the polydisc
\[
 |\zeta-\sigma|<c\sigma,\qquad \max_i|z_i-x_i|<c\sigma .
\]
Their difference has norm at most $C\varepsilon$ throughout this
polydisc, with $c,C>0$ depending only on $d,\kappa,M$. Moreover, for
every $\sigmamax\in(0,\infty)$ and $\sigmamin\in(0,\sigmamax)$,
\begin{equation}
 \int_{\sigmamin}^{\sigmamax}\|m_p-m_g\|_{L^2(q_\sigma^p)}^2\,\frac{d\sigma}{\sigma}
 \leq \KL(p\|g)\leq \frac{\varepsilon^2}{\kappa} .
 \label{eq:cube-stability-risk}
\end{equation}
\end{proposition}

Appendix~\ref{app:cube-stability-proof} proves the proposition.
The local bound also controls derivatives. At $(\sigma,x)$, Cauchy's
estimates give $\|\partial_\sigma^j\partial_x^\alpha(m_p-m_g)\|_2
\leq C\varepsilon\,j!\alpha!(C/\sigma)^{j+|\alpha|}$.

Section~\ref{sec:cube-application} uses the integrated bound~\eqref{eq:cube-stability-risk}
to control the error of replacing $m_p$ by $m_g$ over all noisy observations,
including those outside the cube. By~\eqref{eq:cube-heat}, the integral
equals the decrease in relative entropy along the two Gaussian heat flows.
It is therefore bounded by $\KL(p\|g)$ without an additional factor of
$\log(\sigmamax/\sigmamin)$.

\section{Main Statistical Results}\label{sec:main}

For sub-Gaussian targets, we bound the expected KL divergence from the
smoothed law to the sampler's terminal distribution and, under an
additional $L^1$ smoothing bias assumption, the expected TV error for the
original law. For densities supported on $[0,1]^d$ and bounded away from
zero there, we show how H\"older smoothness of order $s>2$ up to the
boundary improves the TV recovery rate.

\subsection{Sub-Gaussian Targets}

We first consider the smoothed target $q_{\sigmamin}$ at a prescribed
stopping scale $\sigmamin$, assuming only the sub-Gaussian tail
condition~\eqref{eq:tail-class}.

We fit a deep ReLU network with continuous parameters in the class
$\mathcal N_3(\sigmamin,n,n^{-1})$ specified in Definition~\ref{def:density-network-class}.
The deterministic resource bounds for this class depend only on $d,K,n,\sigmamin$.
For the range of stopping scales in Theorem~\ref{thm:smoothed},
the ReLU approximants have size at most
$C\sigmamin^{-d}(\log n)^{2d+5}$, while the covering entropy bound for
$\mathcal N_3$ contributes three additional powers of $\log n$.

\begin{theorem}[Learning a smoothed target]\label{thm:smoothed}
Fix $d,K$ and $a>0$. Let $n\geq3$ and
$\sigmamin\in[n^{-a},1/2]$. Take $\sigmamax=n$, $\delta=n^{-1}$ and let
$\hat f$ be the estimator~\eqref{eq:erm} over
$\mathcal N_3(\sigmamin,\sigmamax,\delta)$ of
Definition~\ref{def:density-network-class}. Then
\begin{equation}
 \sup_{P\in\calP(K)}
 \E\KL(q_{\sigmamin}\|Q_{\hat f})
 \leq C\left\{n^{-2}+
 \frac{\sigmamin^{-d}(\log n)^{2d+10}}{n}\right\}.
 \label{eq:main-smoothed}
\end{equation}
There is a deterministic Euler grid, common to all targets in the
class and all learned networks, for which the same bound holds
with $\widetilde Q_{\hat f}$ in place of $Q_{\hat f}$.
Its number of steps is bounded by $n^C$.
The constants depend only on $d,K,a$.
\end{theorem}

The square root of the KL bound in~\eqref{eq:main-smoothed} controls the
expected TV error in sampling $q_{\sigmamin}$. For the original target $P$,
the additional term $\TV(P,q_{\sigmamin})=\tfrac12\|p-q_{\sigmamin}\|_1$
is at most $L_0\sigmamin^\beta/2$ under~\eqref{eq:bias}.
Balancing this bound with the statistical term
$(n\sigmamin^d)^{-1/2}$, up to logarithmic factors, gives the stopping scale
in Theorem~\ref{thm:main}.

\begin{theorem}[Distribution recovery in total variation]\label{thm:main}
Fix $d,K,L_0$ and $\beta\in(0,2]$. Take
\[
 \sigmamin=\tfrac12n^{-1/(2\beta+d)},\qquad \sigmamax=n,\qquad
 \delta=n^{-1},
\]
and use the estimator and Euler sampler of
Theorem~\ref{thm:smoothed}. The sampler's conditional terminal distribution
$\widehat P_n:=\widetilde Q_{\hat f}$ satisfies
\begin{equation}
 \sup_{P\in\calP_\beta(K,L_0)}
 \E\TV(\widehat P_n,P)
 \leq C n^{-\beta/(2\beta+d)}(\log n)^{d+5},
 \qquad n\geq3.
 \label{eq:main-tv}
\end{equation}
The constant in~\eqref{eq:main-tv} depends only on $d,K,L_0,\beta$.
The same bound holds for the terminal distribution $Q_{\hat f}$ of
the continuous sampler.
Each candidate network has at most
$C n^{d/(2\beta+d)}(\log n)^{2d+5}$ nonzero parameters,
depth at most $C(\log n)^2$, and output norm at most
$C\sqrt{\log n}$. Its Lipschitz constant and the number of Euler
steps have polynomial bounds in $n$. The constants in these resource
bounds depend only on $d,K,\beta$.
\end{theorem}

\begin{theorem}[Minimax lower bound]\label{thm:lower}
For any $d\geq1$ and $\beta\in(0,2]$, there are constants
$K_*,L_*,c>0$ such that, for $K\geq K_*$, $L_0\geq L_*$,
and $n\geq3$,
\begin{equation}
 \inf_{\widetilde P_n}\sup_{P\in\calP_\beta(K,L_0)}
 \E\TV(\widetilde P_n,P)
 \geq c n^{-\beta/(2\beta+d)}.
 \label{eq:lower}
\end{equation}
The infimum includes all measurable distribution estimators based
on $n$ independent target observations and arbitrary independent
auxiliary randomization.
\end{theorem}

Section~\ref{sec:subgaussian-proofs} proves the upper bounds in
Theorems~\ref{thm:smoothed} and~\ref{thm:main}.
Appendix~\ref{app:lower} proves the lower bound in Theorem~\ref{thm:lower}.

\subsection{Distribution Estimation on \texorpdfstring{$[0,1]^d$}{the unit cube}}
\label{sec:cube-application}

For $P\in\mathcal P_s(\mathcal D,\kappa,M)$, the $L^1$ smoothing bias is
of order $\sigma$ for $\sigma\in(0,1]$ (Proposition~\ref{prop:boundary-bias}).
The lower bound follows from the mass that Gaussian smoothing carries
across the boundary of the cube, while the upper bound follows from
uniform bounds on the density and its gradient. Applying Theorem~\ref{thm:main}
with $\beta=1$ therefore yields the TV rate $\widetilde O(n^{-1/(d+2)})$
regardless of $s$.

To exploit the H\"older smoothness of $p$, we separate the stopping scale
$\sigmamin=r^s$ from the spatial grid width $r$. We approximate $p$ on
this grid by a single piecewise polynomial density $g$ with
$\|p-g\|_{L^\infty(\mathcal D)}=O(r^s)$. By Proposition~\ref{prop:cube-stability},
replacing $m_p$ by $m_g$ throughout $[r^s,2r]$ incurs an integrated
squared error of $O(r^{2s})$.

\begin{theorem}[Distribution recovery for H\"older densities on {$[0,1]^d$}]
\label{thm:cube-tv}
Fix $d$, $s>2$, $\kappa>0$ and $M>0$, and suppose
$\mathcal P_s(\mathcal D,\kappa,M)$ is nonempty. There exist constants
$C,c,C'>0$ and an integer $n_0\geq3$, depending only on $d,s,\kappa,M$,
with the following property. For $n\geq n_0$, write $L=\log n$ and take
\[
 r=2^{-2-\lceil (\log_2 n)/(2s+d)\rceil},\qquad
 \sigmamin=r^s,\qquad \sigmamax=n .
\]
Use the class $\mathcal N_2$ of Definition~\ref{def:relu-class} on
$[\sigmamin,n]$ with budgets
\begin{equation}
 \begin{aligned}
 D&=\lceil C L^2\rceil, &
 W&=S=\lceil C r^{-d} L^{2d+5}\rceil,\\
 B&=C\sqrt L, &
 A&=L_{\mathrm{Lip}}=n^{c}.
 \end{aligned}
 \label{eq:cube-budgets}
\end{equation}
Let $\hat f$ be the empirical minimizer~\eqref{eq:erm} over this class
for the sample~\eqref{eq:training}. There is a deterministic Euler grid
$\mathcal U$, common to the class and all targets, with at most $n^{C'}$ steps,
such that the Euler sampler's conditional terminal distribution
$\widehat P_n:=\widetilde Q_{\hat f}$ satisfies
\begin{equation}
 \sup_{P\in\mathcal P_s(\mathcal D,\kappa,M)}
 \E\TV(\widehat P_n,P)
 \leq C' n^{-s/(2s+d)}(\log n)^{d+5}.
 \label{eq:cube-tv}
\end{equation}
The same bound holds for $Q_{\hat f}$.
\end{theorem}

For $\kappa\in(0,1)$ and $M>1$,
the exponent of $n$ in~\eqref{eq:cube-tv} is the classical minimax exponent
for expected TV error \citep[Sec.~32.4]{polyanskiywu2025}.
The \hyperref[app:cube-lower-proof]{final paragraph of Appendix~\ref*{app:lower}}
proves a minimax lower bound of order
$n^{-s/(2s+d)}$ for $\mathcal P_s(\mathcal D,\kappa,M)$.

\begin{figure}[!htb]
\centering
\includegraphics[width=\linewidth]{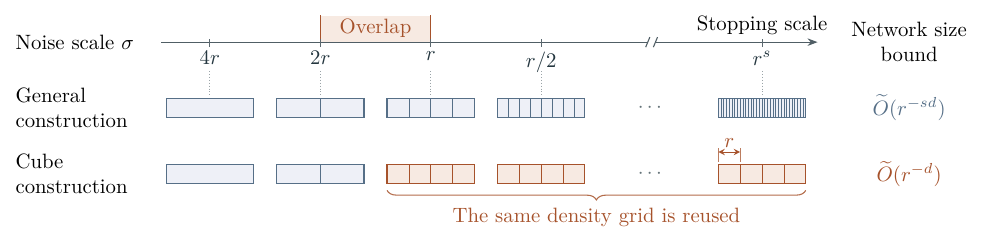}
\caption{Spatial resolution of the general and cube constructions as the
noise scale decreases to $r^s$. Each strip shows the same spatial interval.
The blue-gray and peach grids are used to approximate the denoiser and
the density, respectively. In the cube construction, we linearly interpolate
between the outputs of the small-noise and large-noise network branches
over the overlap $[r,2r]$.}
\label{fig:stopping-scale}
\end{figure}

The key to the improved rate is the smaller network size bound at the
stopping scale $\sigmamin=r^s$. Theorem~\ref{thm:cube-approx} reduces
this bound from $\widetilde O(r^{-sd})$ in Theorem~\ref{thm:sieve} to
$\widetilde O(r^{-d})$ (Figure~\ref{fig:stopping-scale}). With $\delta=n^{-1}$,
the resulting network $f_0$ has integrated squared error
$O(r^{2s}+n^{-2})=O(r^{2s})$ over $[r^s,n]$.
Under the budgets in~\eqref{eq:cube-budgets}, Proposition~\ref{prop:relu-entropy} bounds
the covering entropy of the full training class by $\widetilde O(r^{-d})$
at the accuracy used in Section~\ref{sec:cube-proof}. Applying
Lemma~\ref{lem:oracle} with $f_0$ as the comparator yields the following
bound for the global empirical minimizer.
\[
 \E\calE_{r^s,n}(\hat f;P)
 =\widetilde O\left(
 \underbrace{r^{2s}}_{\text{approximation}}
 +\underbrace{r^{-d}/n}_{\text{estimation}}\right).
\]
This error enters the KL bound for the reverse paths and hence for
the terminal distributions. By Pinsker's and Jensen's inequalities,
the expected TV error for the smoothed target is at most the square root
of half the expected KL divergence. Since the $L^1$ smoothing bias is $O(r^s)$,
$\E\TV(\widehat P_n,P)=\widetilde O(r^s+(nr^d)^{-1/2})$.
Balancing the leading terms up to logarithmic factors gives
$r\asymp n^{-1/(2s+d)}$ and hence~\eqref{eq:cube-tv}.
Section~\ref{sec:cube-proof} proves Theorem~\ref{thm:cube-tv}.

\section{From Local Analyticity to Neural Network Classes}\label{sec:approximation}

We bound the size and integrated squared error of deep ReLU approximations
to the conditional noise mean over the training noise interval.
For sub-Gaussian targets, we combine local Taylor approximations in
space and noise scale. For the
cube model of Section~\ref{sec:cube-application}, we retain this
construction at larger noise scales. At small noise scales, we first
approximate the density on a single spatial grid and then approximate
the conditional noise mean induced by that density. Within each target
family, the approximating networks satisfy common bounds that specify
the training class. Proposition~\ref{prop:relu-entropy} uses the
architecture and coefficient bounds to control the covering entropy of
the full class on compact input sets.

\subsection{Deep ReLU Network Classes and Their Complexity}
\label{sec:relu-classes}

\begin{definition}[Deep ReLU network classes]\label{def:relu-class}
For positive integers $D,W,S$ and $A\geq1$, let $\mathcal N_1(D,W,S,A)$
consist of deep ReLU networks from $\R^{d+1}$ to $\R^d$ with at most
$D$ affine layers, hidden width at most $W$, and at most $S$ nonzero
scalar weights and biases in total. Every coefficient has absolute
value at most $A$. The activation $\relu(u)=\max\{u,0\}$ acts
coordinatewise after each affine layer except the last.
For a compact interval $I\subset(0,\infty)$ and $B,L_{\mathrm{Lip}}>0$, set
\begin{equation}
 \begin{aligned}
 \mathcal N_2(I;D,W,S,A,B,L_{\mathrm{Lip}})
 =\bigl\{&\left.(\clip_B\circ F)\right|_{I\times\R^d}:
 F\in\mathcal N_1(D,W,S,A),\\
 &\Lip_{I\times\R^d}(\clip_B\circ F)\leq L_{\mathrm{Lip}}\bigr\}.
 \end{aligned}
 \label{eq:relu-class}
\end{equation}
Here $\clip_B$ acts coordinatewise and the Lipschitz constant uses the
Euclidean norm on $(\sigma,x)$. Outside $I$, we extend each predictor $f$
by $f(\operatorname{proj}_I(\sigma),x)$, preserving its Lipschitz constant.
\end{definition}


For a compact input set $\mathcal K$, write
$\|g\|_{\infty,\mathcal K}=\sup_{u\in\mathcal K}\|g(u)\|_\infty$.
Let $N(\varepsilon,\mathcal H,\|\cdot\|_{\infty,\mathcal K})$
denote the smallest size of an $\varepsilon$-net with centers in $\mathcal H$.
Its logarithm is the covering entropy.

\begin{proposition}[Covering entropy of deep ReLU network classes]
\label{prop:relu-entropy}
For the class $\mathcal N_2$ in~\eqref{eq:relu-class}, let
$\mathcal K\subset I\times\R^d$ be compact and contained in
$[-Q,Q]^{d+1}$, $Q\geq1$. For $\varepsilon\in(0,1]$,
\begin{equation}
 \begin{split}
 \log N(\varepsilon,\mathcal N_2,\|\cdot\|_{\infty,\mathcal K})
 \leq C_d S\biggl\{&D\log\bigl[(D+1)(W+d+2)(A+1)\bigr]\\
 &+\log\frac{(S+1)(Q+1)}{\varepsilon}\biggr\}.
 \end{split}
 \label{eq:relu-entropy-polynomial}
\end{equation}
\end{proposition}

See Appendix~\ref{sec:relu-class-proofs} for the proof and the explicit
bound~\eqref{eq:relu-entropy-explicit}.

\Needspace{17\baselineskip}
\subsection{Construction of ReLU Approximants from Local Analyticity}

\begin{theorem}[Constructive ReLU approximation]\label{thm:sieve}
Fix $d,K$, $\sigmamin\in(0,1/2]$, $\sigmamax\geq1$, and $\delta\in(0,1/2]$.
Let $\Lambda=1+\log(\sigmamax/(\sigmamin\delta))$.
For every $P\in\calP(K)$ there is a deep ReLU network
$f_{0,P}:\R^{d+1}\to\R^d$ with real weights and biases such that
\begin{align}
 \sup_{\sigma,x}\|f_{0,P}(\sigma,x)\|_2
 &\leq C\sqrt\Lambda,\label{eq:network-bound}\\
 \calE_{\sigmamin,\sigmamax}(f_{0,P};P)
 &\leq\delta^2.\label{eq:network-approx}
\end{align}
The network has size and width at most $C\sigmamin^{-d}\Lambda^{2d+5}$
and depth at most $C\Lambda^2$. Its global Lipschitz constant satisfies
\begin{equation}
 \Lip(f_{0,P})\leq \left(\frac{C\sigmamax}{\sigmamin\delta}\right)^C.
 \label{eq:network-lipschitz}
\end{equation}
The same bound holds for the absolute values of its weights and biases.
The constants depend only on $d,K$.
\end{theorem}

At noise scale $\sigma$, we take $L$ proportional to $\Lambda$ in
Theorem~\ref{thm:analytic}. We choose grid spacings of order
$\sigma/\Lambda$ in the noise scale and $\sigma/\sqrt{\Lambda}$
in each spatial coordinate.
Call a cell favorable if it meets $\{\Psi\leq e^L\}$. For a point in this
intersection, the analytic neighborhood from Theorem~\ref{thm:analytic}
contains the polydisc centered at the grid node with radii four times the
corresponding cell half-widths, provided the grid spacings are chosen small
enough. The Taylor expansion at the grid center then
has geometrically decaying truncation error on the cell, so degree
$O(\Lambda)$ in each variable suffices.

\begin{samepage}
For the two-point law in Example~\ref{ex:two-point-radius} with atoms at
$\pm1$, the Taylor series in $x$ about the origin has radius of convergence
$\pi\sigma^2/2$. Figure~\ref{fig:taylor-error} compares the Taylor approximation
errors at three noise scales on a fixed spatial interval.
At larger noise scales, the half-width is a smaller
fraction of the radius of convergence, and the plotted error decays faster
with polynomial degree.\par
\end{samepage}
\begingroup\setlength{\intextsep}{8pt}
\begin{figure}[!htbp]
\centering
\includegraphics[width=.66\linewidth]{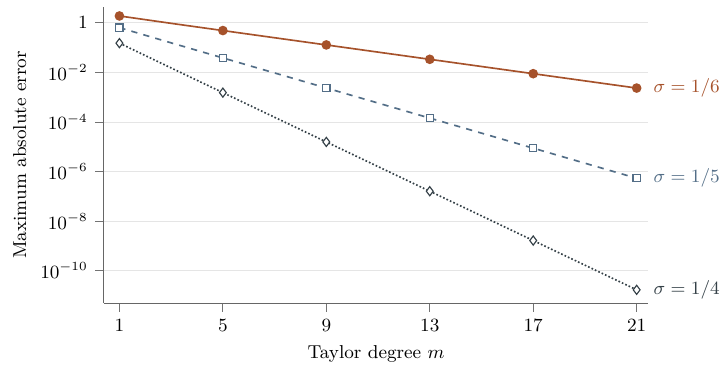}
\caption{Error of the Taylor expansion of $\mstar(\sigma,x)$ about $x=0$
for the symmetric two-point distribution on $\{-1,1\}$. The maximum absolute
error is evaluated on 401 equally spaced points in $[-1/32,1/32]$.
Only odd degrees are shown since $\mstar(\sigma,\cdot)$ is odd.}
\label{fig:taylor-error}
\end{figure}
\endgroup

We take the zero polynomial on
unfavorable cells and blend the local polynomials using overlapping hat
functions centered at the grid nodes. On the high-probability region inside
the spatial cutoff where $\Psi\leq e^L$, only favorable cells have positive
weight. The weights are nonnegative and sum to one there, so the weighted
sum satisfies the same local Taylor error bound. The network approximates
the weighted monomials and sums them using the Taylor coefficients.
Tail and exceptional-set bounds control the remaining integrated error.

At a node $\sigma^{(j)}$ of the deterministic scale grid, the spatial cutoff is of order
$(K+\sigma^{(j)})\sqrt\Lambda$, so the grid uses at most
$C_d\Lambda^d\bigl(1+K/\sigma^{(j)}\bigr)^d$ spatial cells.
The scale nodes are geometrically spaced, with
$O(\Lambda\log(\sigmamax/\sigmamin))$ levels and
\[
 \sum_j (\sigma^{(j)})^{-d}=O(\Lambda \sigmamin^{-d}).
\]
Thus the factor $\sigmamin^{-d}$ comes
from the spatial resolution at the smallest scales. For fixed $\sigmamin,\sigmamax$,
the network size grows only polylogarithmically with $\delta^{-1}$.
Appendices~\ref{sec:approximation-grid}--\ref{sec:approximation-error} give the proof.

For any admissible $\sigmamin,\sigmamax,\delta$, the bounds in Theorem~\ref{thm:sieve}
determine the budgets for the network class used to fit the estimator in
Theorems~\ref{thm:smoothed} and~\ref{thm:main}.

\begin{definition}[Deep ReLU network class for sub-Gaussian targets]
\label{def:density-network-class}
Fix sufficiently large budget constants $C=C(d,K)$ and $c=c(d,K)$ for all uses of
$\mathcal N_3$. For $\sigmamin\in(0,1/2]$, $\sigmamax\geq1$, and
$\delta\in(0,1/2]$, write $\Lambda=1+\log(\sigmamax/(\sigmamin\delta))$ and set
\begin{align*}
 D&=\left\lceil C\Lambda^2\right\rceil,&
 S&=W
 =\left\lceil C\sigmamin^{-d}\Lambda^{2d+5}\right\rceil,\\
 B&=C\sqrt\Lambda,&
 A&=L_{\mathrm{Lip}}=\left(\frac{C\sigmamax}{\sigmamin\delta}\right)^{c}.
\end{align*}
The learning class is
\begin{equation}
 \mathcal N_3(\sigmamin,\sigmamax,\delta)
 =\mathcal N_2([\sigmamin,\sigmamax];D,W,S,
                    A,B,L_{\mathrm{Lip}}).
 \label{eq:density-network-class}
\end{equation}
\end{definition}

\begin{corollary}[Approximation and complexity for sub-Gaussian targets]
\label{cor:density-network-class}
For the choices in Definition~\ref{def:density-network-class},
\begin{equation}
 \sup_{P\in\calP(K)}\inf_{f\in\mathcal N_3(\sigmamin,\sigmamax,\delta)}
       \calE_{\sigmamin,\sigmamax}(f;P)\leq\delta^2.
 \label{eq:density-network-approx}
\end{equation}
For $Q\geq \sigmamax$ and $\varepsilon\in(0,1]$, let
$\mathcal K_Q=[\sigmamin,\sigmamax]\times[-Q,Q]^d$. Then
\begin{equation}
 \begin{split}
 \log N\bigl(\varepsilon,\mathcal N_3(\sigmamin,\sigmamax,\delta),
                   \|\cdot\|_{\infty,\mathcal K_Q}\bigr)
 \leq C \sigmamin^{-d}\Lambda^{2d+5}
       \left[\Lambda^3+\log\frac{Q+1}{\varepsilon}\right],
 \end{split}
 \label{eq:density-network-entropy}
\end{equation}
where $C$ depends only on $d,K$.
\end{corollary}

\begin{proof}
For each $P\in\calP(K)$, the network $f_{0,P}$ in Theorem~\ref{thm:sieve}
satisfies the budgets of Definition~\ref{def:density-network-class}.
Its output coordinates lie in $[-B,B]$, so $\clip_B\circ f_{0,P}=f_{0,P}$
and $f_{0,P}$ belongs to $\mathcal N_3(\sigmamin,\sigmamax,\delta)$.
Using $f_{0,P}$ in the infimum and applying~\eqref{eq:network-approx}
gives~\eqref{eq:density-network-approx}. The logarithms of the size,
width and coefficient budgets are $O_{d,K}(\Lambda)$, while the
depth is $O_{d,K}(\Lambda^2)$. Substitution in
Proposition~\ref{prop:relu-entropy} gives~\eqref{eq:density-network-entropy}.
\end{proof}

\subsection{Approximation on \texorpdfstring{$[0,1]^d$}{the unit cube}}

\begin{theorem}[ReLU approximation for H\"older densities on a cube]
\label{thm:cube-approx}
Fix $d$, $s>2$, $\kappa>0$ and $M>0$. There are constants $C,c>0$
and $r_0\in(0,1/2]$, depending only on $d,s,\kappa,M$, with the
following property. Take $r\in(0,r_0]$ with $1/r$ an integer,
$\sigmamax\geq1$ and $\delta\in(0,1/2]$. Set $\sigmamin=r^s$ and
$\Lambda=1+\log(\sigmamax/(\sigmamin\delta))$.
For every $P\in\mathcal P_s(\mathcal D,\kappa,M)$ there is a deep ReLU
network $f_0$ satisfying
\begin{equation}
 \calE_{\sigmamin,\sigmamax}(f_0;P)\leq C(r^{2s}+\delta^2).
 \label{eq:cube-approx-full}
\end{equation}
Its depth is at most $C\Lambda^2$, and its size and width are at most
$Cr^{-d}\Lambda^{2d+5}$. Each output coordinate is bounded by
$C\sqrt\Lambda$. The absolute values of its weights and biases and
its Lipschitz constant on $[\sigmamin,\sigmamax]\times\R^d$ are at most
$(C\sigmamax/(\sigmamin\delta))^c$.
\end{theorem}

On $[r^s,2r]$, we use a single piecewise polynomial density $g$ on a grid
of width $r$. By~\eqref{eq:cube-stability-risk}, replacing $m_p$ by $m_g$
incurs an integrated squared error of $O(r^{2s})$.

We then approximate $m_g$ by a deep ReLU network, again measuring the
error under $q_\sigma^p$. The mean squared error is $O(r^{2s+1})$
uniformly in $\sigma$, so its integral against $d\sigma/\sigma$ is
also $O(r^{2s})$.

For fixed $d$ and $s$, computing each cell's contribution to the numerator
and denominator of $m_g$ requires only a fixed number of one-dimensional
truncated Gaussian moments. We use the same integration limits for both,
including on boundary cells. The lower bound on $g$ controls division on
a set of high probability. Approximating the moments and reciprocals
requires $O(\log^3(1/r))$ nonzero parameters per cell, even at $\sigma=r^s$.
Evaluating all $r^{-d}$ cells in parallel thus gives a network of size
$O(r^{-d}\log^3(1/r))$ (Lemma~\ref{lem:cube-small}).

On $[r,\sigmamax]$, Theorem~\ref{thm:sieve} gives a network of size
$O(r^{-d}\Lambda^{2d+5})$ with integrated squared error at most $\delta^2$.
Interpolating the two outputs on $[r,2r]$ adds only $O_d(\Lambda^2)$
nonzero parameters, preserving this size bound over the full interval.
Appendix~\ref{app:cube-transition} completes the proof of Theorem~\ref{thm:cube-approx}.

\section{Risk Bounds for the Empirical Denoising Estimator}
\label{sec:estimation}

The approximants constructed in Section~\ref{sec:approximation} depend
on the target distribution. For the global empirical minimizer
in~\eqref{eq:erm}, the oracle inequality below bounds the expected
integrated squared denoising error in terms of the best approximation
error in the training class and the covering entropy of the full class.

\begin{lemma}[Oracle inequality for excess denoising risk]\label{lem:oracle}
Consider~\eqref{eq:training} with $\sigmamin\in(0,1/2]$, $\sigmamax\geq1$, and
$n\geq1$, and put $\ell=\log(\sigmamax/\sigmamin)$.
Let $\calF$ be a nonempty deterministic class of
continuous predictors, separable for uniform convergence on compact
sets, with output coordinates bounded by $B>0$.
For an input cutoff $Q>0$, set
\begin{equation}
 \mathcal K_Q=[\sigmamin,\sigmamax]\times[-Q,Q]^d,\qquad
 p_{\mathrm{out}}(Q)=\PP\bigl((\sigma_1,X_1)\notin \mathcal K_Q\bigr)
 \leq\sup_{\sigma\in[\sigmamin,\sigmamax]}\PP(\|Y+\sigma Z\|_\infty>Q),
 \label{eq:oracle-input-tail}
\end{equation}
for independent $Y\sim P$ and $Z\sim N(0,I_d)$. Write
$\mathcal H_Q(\varepsilon)=\log N(\varepsilon,\calF,
\|\cdot\|_{\infty,\mathcal K_Q})$.
Fix a response truncation level $T\geq1$ and a covering accuracy
$\varepsilon\in(0,1]$ with
$\mathcal H_Q(\varepsilon)<\infty$.

Let $\hat f$ be a measurable global minimizer of~\eqref{eq:erm}
over $\calF$. Then, with expectation over the training triples and a
constant $C_d$ depending only on $d$,
\begin{equation}
 \begin{split}
 \E\calE_{\sigmamin,\sigmamax}(\hat f;P)
 \leq{}& C_d\inf_{g\in\calF}\calE_{\sigmamin,\sigmamax}(g;P)\\
 &+C_d\ell\left\{
 \frac{(B+T)^2\{\mathcal H_Q(\varepsilon)+1\}}n
 +(B+T)\varepsilon\right.\\
 &\hspace{30mm}\left.
 +(B+T)^2p_{\mathrm{out}}(Q)+(B+T+1)e^{-T^2/2}\right\}.
 \end{split}
 \label{eq:oracle}
\end{equation}
\end{lemma}

Appendix~\ref{app:oracle-proof} proves Lemma~\ref{lem:oracle}.
For a measurable predictor in $\calF$ whose empirical risk is within
$\varepsilon_{\rm opt}\geq0$ of the infimum in~\eqref{eq:erm}, the bound
in~\eqref{eq:oracle} increases by at most $\tfrac83\ell\,\E\varepsilon_{\rm opt}$.

For sub-Gaussian targets, we apply Lemma~\ref{lem:oracle} to $\mathcal N_3$, using
Corollary~\ref{cor:density-network-class} to bound the approximation and estimation terms.

\Needspace{8\baselineskip}
\begin{corollary}[Integrated squared error for the conditional noise mean]\label{cor:energy}
Fix $d,K$, $\sigmamin\in(0,1/2]$, $\sigmamax\geq1$, $\delta\in(0,1/2]$, and $n\geq1$.
Let $\hat f$ be the empirical minimizer over
$\mathcal N_3(\sigmamin,\sigmamax,\delta)$ from
Definition~\ref{def:density-network-class}, and put
$\Lambda=1+\log(\sigmamax/(\sigmamin\delta))$ and $\ell=\log(\sigmamax/\sigmamin)$.
For every $T\geq1$ and $\varepsilon\in(0,1]$, set $Q=(K+\sigmamax)T$.
Then, for some constant $C$ depending only on $d$ and $K$,
\begin{equation}
 \begin{split}
 \sup_{P\in\calP(K)}
 \E\calE_{\sigmamin,\sigmamax}(\hat f;P)
 \leq{}& C\delta^2
 +C\ell\left\{
 \frac{(\Lambda+T^2)\sigmamin^{-d}\Lambda^{2d+5}}n
 \left[\Lambda^3+\log\frac{Q+1}{\varepsilon}\right]\right.\\
 &\hspace{19mm}\left.
 +(\sqrt\Lambda+T)\varepsilon
 +(\Lambda+T^2+1)e^{-T^2/2}\right\}.
 \end{split}
 \label{eq:estimated-energy}
\end{equation}
\end{corollary}

\begin{proof}
Fix $P\in\calP(K)$. When $\|Y\|_2\leq KT$ and $\|Z\|_\infty\leq T$,
the noisy input satisfies $\|Y+\sigma Z\|_\infty\leq KT+\sigma T\leq
(K+\sigmamax)T=Q$ throughout the noise interval. Thus~\eqref{eq:oracle-input-tail},
Markov's inequality applied to~\eqref{eq:tail-class}, and the Gaussian
tail bound for each coordinate give
\[
 p_{\mathrm{out}}(Q)\leq\PP(\|Y\|_2>KT)+\PP(\|Z\|_\infty>T)
 \leq2e^{-T^2}+2de^{-T^2/2}.
\]

Apply~\eqref{eq:oracle} to $\mathcal N_3(\sigmamin,\sigmamax,\delta)$.
Lemma~\ref{lem:erm-selection} gives separability and a measurable exact
minimizer. By~\eqref{eq:density-network-approx}, the approximation term
$\inf_{g\in\mathcal N_3}\calE_{\sigmamin,\sigmamax}(g;P)$ is at most $\delta^2$.
Since $T\geq1$ gives $Q\geq\sigmamax$, \eqref{eq:density-network-entropy}
bounds the covering entropy of the full class on $\mathcal K_Q$.
Since $\sigmamin^{-d}\Lambda^{2d+5}\geq1$ and $\Lambda\geq1$, the same
bound holds for $\mathcal H_Q(\varepsilon)+1$ after increasing $C$.
With $B\leq C\sqrt\Lambda$ from Definition~\ref{def:density-network-class}, we obtain
\[
 \frac{(B+T)^2\{\mathcal H_Q(\varepsilon)+1\}}{n}
 \leq \frac{C(\Lambda+T^2)\sigmamin^{-d}\Lambda^{2d+5}}{n}
       \left[\Lambda^3+\log\frac{Q+1}{\varepsilon}\right].
\]
The same output bound gives $(B+T)\varepsilon\leq C(\sqrt\Lambda+T)\varepsilon$.
Finally, $p_{\mathrm{out}}(Q)\leq C_d e^{-T^2/2}$, so the input and
response tail terms in the braces in~\eqref{eq:oracle} sum to at most
$C(\Lambda+T^2+1)e^{-T^2/2}$. Substituting these bounds in~\eqref{eq:oracle}
and taking the supremum over $P\in\calP(K)$ gives~\eqref{eq:estimated-energy}.
\end{proof}

\section{Reverse Diffusion Sampling and Distribution Recovery}
\label{sec:sampling}

Corollary~\ref{cor:energy} gives~\eqref{eq:estimated-energy} for targets in $\calP(K)$.
For H\"older densities on the cube, Section~\ref{sec:cube-proof}
derives~\eqref{eq:cube-erm-full} from Lemma~\ref{lem:oracle} with the budgets
in~\eqref{eq:cube-budgets}. Both bounds control the expectation of
$2\calE_{\sigmamin,\sigmamax}(\hat f;P)$ in the Euler KL bound of
Proposition~\ref{prop:discrete}. As in \citet{chen2023}, a change of measure
compares the true reverse process with the Euler interpolation.

Splitting the TV error at the smoothed target gives
\[
 \TV(P,\widetilde Q_{\hat f})
 \leq \TV(P,q_{\sigmamin})+\TV(q_{\sigmamin},\widetilde Q_{\hat f}).
\]
Conditional on the training triples, $\hat f$ is fixed and Pinsker's inequality
bounds the second term by $\sqrt{\KL(q_{\sigmamin}\|\widetilde Q_{\hat f})/2}$.
We then average over training and apply Jensen's inequality to the square root.
Applying Proposition~\ref{prop:discrete} on the deterministic grid~\eqref{eq:euler-grid}
with tolerance $\rho$ gives
\begin{equation}
 \E\TV(P,\widetilde Q_{\hat f})
 \leq \TV(P,q_{\sigmamin})+
 \left(\frac{\E_P\|Y\|_2^2}{4\sigmamax^2}
       +\E\calE_{\sigmamin,\sigmamax}(\hat f;P)
       +\frac{\rho^2}{2}\right)^{1/2}.
 \label{eq:tv-error-sources}
\end{equation}
The three terms under the square root bound the costs of Gaussian
initialization, noise prediction, and freezing the learned drift along
the true reverse path.

\subsection{Relative Entropy Bounds for Continuous Sampling}

In the entropy identity of Lemma~\ref{lem:path-entropy}, the drift
discrepancy is integrated under the true reverse law, whose marginal
at time $u$ is $q_{\sigma(u)}$.

\begin{proposition}[Continuous sampling]\label{prop:continuous}
For any bounded globally Lipschitz $f$ and $P\in\calP(K)$,
the learned SDE~\eqref{eq:learned-sde} has a unique strong solution,
and
\begin{equation}
 \KL(q_{\sigmamin}\|Q_f)
 \leq \frac{\E_P\|Y\|_2^2}{2\sigmamax^2}+\calE_{\sigmamin,\sigmamax}(f;P).
 \label{eq:continuous-kl}
\end{equation}
\end{proposition}
\begin{proof}
Since $\sigma(u)\geq \sigmamin$, the learned drift is bounded and globally
Lipschitz in space, uniformly on this finite time interval.
The usual strong existence and uniqueness theorem applies.
Write $\gamma_{\sigmamax}=N(0,\sigmamax^2I_d)$ for the sampler's initial law.
Convexity of relative entropy in its first argument gives
\[
 \KL(q_{\sigmamax}\|\gamma_{\sigmamax})
 \leq\E\KL(N(Y,\sigmamax^2I_d)\|N(0,\sigmamax^2I_d))
 =\E\|Y\|_2^2/(2\sigmamax^2).
\]
Apply Lemma~\ref{lem:path-entropy} to the coordinate process $\xi$ with
$b_u=b_f(u,\xi_u)$. In the notation of that lemma,
$\Law_{\mathsf P}(\xi_{\overline u})=q_{\sigmamin}$ and
$\Law_{\mathsf Q_b}(\xi_{\overline u})=Q_f$.
By~\eqref{eq:noise-score} and the change of variables $du=-2\sigma\,d\sigma$,
the quadratic drift term equals $\calE_{\sigmamin,\sigmamax}(f;P)$.
Data processing at the terminal time gives~\eqref{eq:continuous-kl}.
\end{proof}

\subsection{Relative Entropy Bounds for Euler Discretization}

\begin{proposition}[Discrete sampling]\label{prop:discrete}
Let $P\in\calP(K)$ and let $f$ be bounded.
Suppose $b_f$ has spatial and temporal Lipschitz constants at
most $L_{b,x},L_{b,u}$, respectively. Write
$\Delta_{\mathcal U}=\max_{0\leq k<N}(u_{k+1}-u_k)$ for the maximum
step size of the reverse-time grid $\mathcal U$ used in~\eqref{eq:euler}. Then
\begin{equation}
 \KL(q_{\sigmamin}\|\widetilde Q_f)
 \leq \frac{\E_P\|Y\|_2^2}{2\sigmamax^2}
 +2\calE_{\sigmamin,\sigmamax}(f;P)
 +2dL_{b,x}^2\overline u\Delta_{\mathcal U}+2L_{b,u}^2\overline u\Delta_{\mathcal U}^2.
 \label{eq:discrete-kl}
\end{equation}
\end{proposition}
\begin{proof}
Use the continuous Euler interpolation with drift frozen at
$b_f(u_k,\xi_{u_k})$ on $[u_k,u_{k+1})$.
The interpolation has terminal distribution $\widetilde Q_f$, and its
frozen drift is bounded and progressively measurable.
Thus Lemma~\ref{lem:path-entropy} applies to its path law.
Insert $b_f(u,\xi_u)$ in the drift difference and use
$\|v+w\|_2^2\leq2\|v\|_2^2+2\|w\|_2^2$.
The difference between the true and learned drifts at time $u$ contributes
$2\calE_{\sigmamin,\sigmamax}(f;P)$.
For the remaining term, let $\overline V_u=V_{\sigmamax^2-u}$ be the true
reverse process. Under its law,
\begin{align*}
 \E\|b_f(u,\overline V_u)-b_f(u_k,\overline V_{u_k})\|_2^2
 &\leq2L_{b,x}^2\E\|\overline V_u-\overline V_{u_k}\|_2^2
       +2L_{b,u}^2(u-u_k)^2\\
 &=2dL_{b,x}^2(u-u_k)+2L_{b,u}^2(u-u_k)^2.
\end{align*}
The representation $\overline V_u=Y+B_{\sigmamax^2-u}$ gives
$\overline V_u-\overline V_{u_k}=B_{\sigmamax^2-u}-B_{\sigmamax^2-u_k}$,
whose second moment is $d(u-u_k)$.
We integrate the preceding inequality over each grid interval and use
$u-u_k\leq\Delta_{\mathcal U}$ to bound the discretization error.
The bound~\eqref{eq:discrete-kl} follows from the initialization estimate
and the data processing inequality at the terminal time.
\end{proof}

For a network $f$ bounded in Euclidean norm by $B_f$, with Lipschitz
constants $L_{f,\sigma}$ and $L_{f,x}$ with respect to $\sigma$ and $x$,
respectively, we may take
\begin{equation}
 L_{b,x}=L_{f,x}/\sigmamin,\qquad
 L_{b,u}=L_{f,\sigma}/(2\sigmamin^2)+B_f/(2\sigmamin^3).
 \label{eq:drift-lipschitz}
\end{equation}
These bounds follow by taking differences and using $|\sigma'(u)|=1/(2\sigma(u))$.
For a learning class with budgets $B,L_{\mathrm{Lip}}$, we may take
$B_f=\sqrt d\,B$ and $L_{f,\sigma}=L_{f,x}=L_{\mathrm{Lip}}$ uniformly.
Let $\overline L_{b,x}$ and $\overline L_{b,u}$ bound the spatial and temporal
Lipschitz constants of the drift uniformly over the class. For a prescribed discretization
tolerance $\rho\in(0,1]$, define
\begin{equation}
 \Delta_\rho=\min\left\{1,\overline u,\
 \frac{\rho^2}{8(1+\overline u)(1+d\overline L_{b,x}^2+\overline L_{b,u}^2)}
 \right\},
 \qquad N=\left\lceil \overline u/\Delta_\rho\right\rceil .
 \label{eq:euler-grid}
\end{equation}
The uniform grid $\mathcal U$ with $N$ steps satisfies
$\Delta_{\mathcal U}\leq\Delta_\rho$ and makes
the discretization contribution in~\eqref{eq:discrete-kl} at most $\rho^2$.

\subsection{Proofs for Sub-Gaussian Targets}
\label{sec:subgaussian-proofs}

\begin{proof}[Proof of Theorem~\ref{thm:smoothed}]
First keep $\sigmamin,\sigmamax,\delta$ arbitrary within the ranges of
Definition~\ref{def:density-network-class}. Fix $P\in\calP(K)$ and
condition on the training triples $(Y_i,Z_i,\sigma_i)_{i=1}^n$.
The fitted network is then fixed, so Proposition~\ref{prop:discrete}
applies. The tail assumption and Jensen's inequality give
$\E_P\|Y\|_2^2\leq K^2\log2$. Taking expectations over training and
using the common grid~\eqref{eq:euler-grid} yields
\[
 \E\KL(q_{\sigmamin}\|\widetilde Q_{\hat f})
 \leq\frac{K^2\log2}{2\sigmamax^2}
       +2\E\calE_{\sigmamin,\sigmamax}(\hat f;P)+\rho^2.
\]
Proposition~\ref{prop:continuous} gives the continuous version without
the discretization term.

Choose $\rho=n^{-1}$ in the grid construction~\eqref{eq:euler-grid}.
In Corollary~\ref{cor:energy}, take $\sigmamax=n$, $\delta=n^{-1}$,
$T=\sqrt{16\log n}$ and $\varepsilon=n^{-6}$. For $\sigmamin\in[n^{-a},1/2]$,
$\ell\leq(a+1)\log n$, $\Lambda\leq C_a\log n$, and
$Q=(K+n)T$ has a polynomial bound in $n$. Thus
\eqref{eq:estimated-energy} gives
\[
 \sup_{P\in\calP(K)}\E\calE_{\sigmamin,n}(\hat f;P)
 \leq C_{d,K,a}\left\{n^{-2}
       +\frac{\sigmamin^{-d}(\log n)^{2d+10}}n\right\}.
\]
The covering entropy contributes the term proportional to $\sigmamin^{-d}/n$.
The approximation error, the error from extending the bound from the net
to the full class, and the tail terms are all $O(n^{-2})$.
The initialization and discretization errors are also $O(n^{-2})$.
The network budgets give polynomial bounds on the drift Lipschitz
constants, so the common grid has at most $n^C$ steps.
These estimates prove~\eqref{eq:main-smoothed} for both samplers.
\end{proof}

\begin{proof}[Proof of Theorem~\ref{thm:main}]
Fix $P\in\calP_\beta(K,L_0)$ and a stopping scale
$\sigmamin\in[n^{-a},1/2]$. The TV decomposition leading to
\eqref{eq:tv-error-sources}, the $L^1$ bias bound~\eqref{eq:bias} and the
expected KL bound~\eqref{eq:main-smoothed} give
\begin{equation}
 \E\TV(P,\widetilde Q_{\hat f})
 \leq C\left\{\sigmamin^\beta+n^{-1}
       +(n\sigmamin^d)^{-1/2}(\log n)^{d+5}\right\}.
 \label{eq:tradeoff}
\end{equation}
Take $\sigmamin=\tfrac12n^{-1/(2\beta+d)}$, which lies in the required
interval for $a=1+1/(2\beta+d)$ and $n\geq3$. Then
$\sigmamin^\beta$ and $(n\sigmamin^d)^{-1/2}$ are both
of order $n^{-\beta/(2\beta+d)}$. Thus
\eqref{eq:tradeoff} yields~\eqref{eq:main-tv}, uniformly over
$P\in\calP_\beta(K,L_0)$. The same argument applies to $Q_{\hat f}$
by the continuous version of~\eqref{eq:main-smoothed}.
The network bounds follow from Definition~\ref{def:density-network-class}.
The polynomial bound
on the number of Euler steps follows from Theorem~\ref{thm:smoothed}.
\end{proof}

\subsection{Proof of the Recovery Bound on the Cube}
\label{sec:cube-proof}

\begin{proof}[Proof of Theorem~\ref{thm:cube-tv}]
With $r$ as in the theorem, take $\sigmamin=r^s$, $\sigmamax=n$ and
$\delta=n^{-1}$. Then $1/r$ is an integer and $r\asymp n^{-1/(2s+d)}$,
so $r\leq r_0$ for large $n$ and $\ell\asymp\Lambda\asymp L=\log n$.
Fix $\calF=\mathcal N_2$ with the budgets in~\eqref{eq:cube-budgets},
taking $C,c$ sufficiently large in terms of $d,s,\kappa,M$.
For each $P\in\mathcal P_s(\mathcal D,\kappa,M)$,
Theorem~\ref{thm:cube-approx} gives an approximant $f_0$ within
these size, width, depth and output bounds. Its coefficient and Lipschitz
bounds are polynomial in $n$, so $f_0\in\calF$.
Lemma~\ref{lem:erm-selection} gives separability and a measurable global
empirical minimizer $\hat f$ over $\calF$.

For $T\geq1$, take $Q=1+\sigmamax T$. Since $\|Y\|_\infty\leq1$, the
Gaussian tail bound gives $p_{\mathrm{out}}(Q)\leq 2d e^{-T^2/2}$.
For $\varepsilon\in(0,1]$, applying Lemma~\ref{lem:oracle} with
$f_0$ as the comparator gives
\[
\begin{aligned}
 \E\calE_{\sigmamin,\sigmamax}(\hat f;P)
 &\leq C(r^{2s}+\delta^2)\\
 &\quad+C\ell\left\{(B+T)^2
 \left[\frac{\mathcal H_Q(\varepsilon)+1}{n}+e^{-T^2/2}\right]
 +(B+T)\varepsilon\right\}.
\end{aligned}
\]
Take $T=\sqrt{16\log n}$ and $\varepsilon=n^{-6}$.
Since $\log((Q+1)/\varepsilon)=O(L)$, Proposition~\ref{prop:relu-entropy}
and the budgets~\eqref{eq:cube-budgets} give
$\mathcal H_Q(\varepsilon)+1\leq Cr^{-d}L^{2d+5}(L^3+L)\leq Cr^{-d}L^{2d+8}$
for the full class. The entropy term carries a factor $\ell(B+T)^2/n=O(L^2/n)$.
The terms from $\delta^2$, the covering accuracy and the Gaussian tails sum
to $O(n^{-2})$ since $e^{-T^2/2}=n^{-8}$. Thus
\begin{equation}
 \E\calE_{\sigmamin,n}(\hat f;P)
 \leq C\left(r^{2s}+\frac{r^{-d}L^{2d+10}}{n}+n^{-2}\right).
 \label{eq:cube-erm-full}
\end{equation}

Since $\|Y\|_2\leq\sqrt d$, $P$ satisfies~\eqref{eq:tail-class} with
$K$ depending only on $d$, and $\E_P\|Y\|_2^2\leq d$.
By Proposition~\ref{prop:boundary-bias}, $\|p-q_{\sigmamin}\|_1\le C\sigmamin=Cr^s$.
With $\rho=n^{-1}$ on the common grid~\eqref{eq:euler-grid},
substituting~\eqref{eq:cube-erm-full} into~\eqref{eq:tv-error-sources} gives
\[
 \E\TV(\widehat P_n,P)
 \leq C\bigl(r^s+n^{-1}+(nr^d)^{-1/2}L^{d+5}\bigr).
\]
Since $r^s\asymp(nr^d)^{-1/2}\asymp n^{-s/(2s+d)}$ and $n^{-1}$ is
of smaller order, this proves~\eqref{eq:cube-tv} uniformly over the cube
class. Proposition~\ref{prop:continuous} gives the same rate for
$Q_{\hat f}$ after omitting the discretization term.

Finally, $\sigmamin^{-1}=r^{-s}$, $\rho^{-1}=n$ and
$\overline u\leq n^2$. By~\eqref{eq:drift-lipschitz}, the drift Lipschitz
constants are polynomially bounded in $n$ over the class in~\eqref{eq:cube-budgets}.
The common grid~\eqref{eq:euler-grid} therefore has at most polynomially many steps.
\end{proof}

\section{Conclusion and Discussion}\label{sec:discussion}
Small radii of analyticity at rare observations need not dictate the grid spacing.
The same noisy law $q_\sigma$ measures the probability of such observations
and weights the squared denoising error in the relative entropy between
the true and learned reverse path laws. If we allow an exceptional set of
probability $O(\sigma^\beta)$ as $\sigma\downarrow0$, the best lower bounds
valid for all target laws scale as $\sigma/\sqrt{\log(1/\sigma)}$
in space and $\sigma/\log(1/\sigma)$ in scale
(Theorem~\ref{thm:analytic} and Proposition~\ref{prop:sharp-radii}).
Under the $L^1$ bias bound~\eqref{eq:bias}, Corollary~\ref{cor:noise-scale-radii}
removes both logarithmic factors while retaining the $O(\sigma^\beta)$
upper bound on the probability of the exceptional set.

Even if the cell widths in the local polynomial construction were
proportional to $\sigma$, the number of cells needed to cover a fixed
region would still grow as $\sigma$ decreases.
Local analyticity controls the degree needed for a given accuracy on each
cell. On the cube, H\"older smoothness allows us to reuse a single density
approximation $g$ across small noise scales. Proposition~\ref{prop:cube-stability}
bounds the resulting integrated squared error by $\KL(p\|g)$ on any noise
interval. A density grid of width $r$ thus suffices down to noise scale $r^s$.

Since $g$ inherits a positive lower bound from $p$, we have
$\KL(p\|g)\leq C\|p-g\|_{L^\infty(\mathcal D)}^2$.
The uniform lower bound on $g$ also allows us to control $1/q_\sigma^g$
on a set of high probability and approximate it efficiently by a deep
ReLU network.
A natural next step is to study whether a deep ReLU network of size
$\widetilde O(r^{-d})$ can achieve integrated squared denoising error
$\widetilde O(r^{2s})$ on $[r^s,2r]$ for $s$-H\"older densities with $s>2$
that may vanish on $[0,1]^d$. A related question is whether
global empirical risk minimization can achieve expected TV error
$\widetilde O(n^{-s/(2s+d)})$ for sub-Gaussian $s$-H\"older densities
on $\R^d$ when $s>2$.

\clearpage
\appendix

\section{ReLU Approximation, Network Complexity, and Denoising Risk}
\label{app:sieve-proof}

For Theorem~\ref{thm:sieve}, we fix $P\in\calP(K)$ and approximate $\mstar$
first by a clipped sum $F_0$ of local Taylor polynomials and then by a deep
ReLU network. The final two subsections tackle the full network class and
the excess denoising risk of its empirical minimizer.

\subsection{Fixed Grids and Favorable Cells}
\label{sec:approximation-grid}

The grid nodes and hat functions are fixed independently of the target law. Take
$L=C_1\Lambda$ and fix $\nu=\nu_d$ from Lemma~\ref{lem:cells}.
Choose $D_1$ for the tail bound
\eqref{eq:spatial-tail} and $D_0\geq4D_1$. The remaining constants
$C_3,C_*,C_1$ will be fixed below, in that order. These constants
depend only on $d$.
Define
\begin{equation}
 J=\lceil L\ell/\nu\rceil,\qquad \sigma^{(j)}=\sigmamin\exp(j\ell/J),\quad
 0\leq j\leq J,\qquad \ell=\log(\sigmamax/\sigmamin).
 \label{eq:scale-grid}
\end{equation}
Since $\ell\geq\log2$, adjacent relative spacings are comparable to
$\nu/L$. The nonnegative piecewise affine nodal hats $w_j^\sigma$
associated with the scale nodes $\sigma^{(j)}$, including one-sided hat functions
at $\sigmamin$ and $\sigmamax$, sum to one on $[\sigmamin,\sigmamax]$.
Clamp the scale input of the entire construction to this interval.
At node $\sigma^{(j)}$, choose the scale half-width $r_j^\sigma$, spatial mesh width
$r_j^x$, and spatial cutoff $R_j$ as
\begin{equation}
 r_j^\sigma=2\nu \sigma^{(j)}/L,\qquad r_j^x=\nu \sigma^{(j)}/\sqrt L,\qquad
 R_j=D_0(K+\sigma^{(j)})\sqrt L,
 \label{eq:spatial-grid}
\end{equation}
with centers $x_{jk}=r_j^x k$, $k\in\Z^d$, and weights
\[
 w_{jk}^x(x)=\prod_{i=1}^d(1-|x_i/r_j^x-k_i|)_+,
 \qquad \|k\|_\infty\leq\lceil R_j/r_j^x\rceil+1.
\]
The retained spatial weights sum to one on $[-R_j,R_j]^d$ and to at
most one everywhere. The support of $w_{jk}(\sigma,x)=w_j^\sigma(\sigma)w_{jk}^x(x)$ on
$[\sigmamin,\sigmamax]\times\R^d$ lies in
\[
 B_{jk}=\{(\sigma,x):\sigma\in[\sigmamin,\sigmamax],\ |\sigma-\sigma^{(j)}|\leq r_j^\sigma,
                   \ \|x-x_{jk}\|_\infty\leq r_j^x\}.
\]
Call a cell favorable if it meets
$\mathcal R_L=\{(\sigma,x):\sigma\in[\sigmamin,\sigmamax],\ \Psi(\sigma,x)\leq e^L\}$.

\begin{lemma}[Analytic neighborhoods of favorable cells]\label{lem:cells}
There exists $\nu_d\in(0,1/8]$ depending only on $d$ with the following
property. For every $\nu\in(0,\nu_d]$ and every cell with
$B_{jk}\cap\mathcal R_L\ne\varnothing$, $\mstar$ extends
holomorphically to the polydisc centered at $(\sigma^{(j)},x_{jk})$ with
scale radius $4r_j^\sigma$ and spatial radii $4r_j^x$. Its norm on this
polydisc is at most $C\sqrt L$.
\end{lemma}
\begin{proof}
Choose $(\widetilde\sigma,\bar x)$ in the intersection. Since $L\geq1$ and
$\nu\leq1/8$, we have $\widetilde\sigma\geq(1-2\nu/L)\sigma^{(j)}
\geq3\sigma^{(j)}/4$. Every point in the polydisc is within
$5r_j^\sigma$ in scale and $5r_j^x$ in each spatial coordinate of
$(\widetilde\sigma,\bar x)$. With $\nu_d=\min\{1/8,c/20\}$, both
distances are smaller than the corresponding radii in~\eqref{eq:polydisc},
where $c$ is the constant in Theorem~\ref{thm:analytic}. The theorem
then gives the extension and its norm bound.
\end{proof}

\subsection{Local Taylor Polynomials and the Weighted Sum}

In the local normalized coordinates $u=(\sigma-\sigma^{(j)})/r_j^\sigma$
and $v_i=(x_i-x_{jk,i})/r_j^x$,
the cell lies in $[-1,1]^{d+1}$. On a favorable cell,
Lemma~\ref{lem:cells} places the polydisc of radius four about the grid
node inside the analytic neighborhood of a point in
$B_{jk}\cap\mathcal R_L$. We can therefore expand $\mstar$ at the fixed
grid node. With Taylor coefficients $c_{jk,\alpha}\in\R^d$ in these
coordinates, the truncation at degree $m$ in each variable is
\[
 P_{jk}(\sigma,x)=\sum_{\alpha\in\{0,\ldots,m\}^{d+1}}
 c_{jk,\alpha}u^{\alpha_0}\prod_{i=1}^d v_i^{\alpha_i}.
\]
For every $\alpha\in\N_0^{d+1}$, Cauchy's estimates
\citep[Ch.~I, Eqs.~(3.9) and~(3.11)]{demailly2012} give
$\|c_{jk,\alpha}\|_2\leq C\sqrt L\,4^{-|\alpha|}$.
Each omitted monomial has degree greater than $m$ in at least one
variable. Summing first over that variable gives
\[
 \sum_{\max_i\alpha_i>m}4^{-|\alpha|}
 \leq (d+1)\left(\sum_{\ell=m+1}^{\infty}4^{-\ell}\right)
              \left(\sum_{\ell=0}^{\infty}4^{-\ell}\right)^d
 =\frac{d+1}{3}\left(\frac43\right)^d4^{-m}.
\]
Since each normalized monomial has absolute value at most one on the cell,
\begin{equation}
 \sup_{B_{jk}}\|P_{jk}-\mstar\|_2\leq C_d\sqrt L\,4^{-m}.
 \label{eq:taylor}
\end{equation}
For each unfavorable cell $B_{jk}$, take $P_{jk}\equiv0$.

Fix $C_3=1+C$, where $C\sqrt L$ is the bound in
Theorem~\ref{thm:analytic}, and put
\[
 \varepsilon_0=\frac{\delta}{C_*\sqrt{\ell\vee1}},\qquad
 B=C_3\sqrt L.
\]
Take the least integer $m\geq0$ for which the bound in~\eqref{eq:taylor}
is at most $\varepsilon_0$. Clamp the normalized inputs to $[-1,1]$,
which preserves each polynomial on the support of its weight, and define
\begin{equation}
 F_0(\sigma,x)=\clip_B\left(\sum_{j,k}w_{jk}(\sigma,x)
                                      P_{jk}(\sigma,x)\right).
 \label{eq:nominal}
\end{equation}

\subsection{Exceptional Sets and ReLU Approximation of Polynomial Sums}

The first lemma bounds the contribution of exceptional sets to the mean squared error.
The second bounds the network size needed to approximate $F_0$ uniformly.

\begin{lemma}[$L^2$ bounds on exceptional sets]\label{lem:exceptional-mass}
For any target $P$ and $\sigma>0$,
\[
 \int\exp\{c\|\mstar(\sigma,x)\|_2^2\}q_\sigma(x)\,dx
 \leq (1-2c)^{-d/2},\qquad c\in(0,1/2).
\]
If $q_\sigma(A)\leq\eta\leq1/4$, then
\[
 \int_A\|\mstar(\sigma,x)\|_2^2q_\sigma(x)\,dx
 \leq C_d\eta\log(e/\eta),
\]
with value zero when $\eta=0$. If $\sup_x\|f(\sigma,x)\|_2\leq B_f$, then
\[
 \int_A\|f(\sigma,x)-\mstar(\sigma,x)\|_2^2q_\sigma(x)\,dx
 \leq 2B_f^2\eta+C_d\eta\log(e/\eta).
\]
\end{lemma}
\begin{proof}
The first bound follows from conditional Jensen's inequality and the
Gaussian exponential moment of $Z$.
Write $p_A=q_\sigma(A)$. If $p_A=0$, the remaining bounds are immediate.
Otherwise, take $c=1/4$ and apply Jensen's inequality conditional on
$X_\sigma\in A$ to obtain
\[
 \exp\left\{\frac1{4p_A}\int_A\|\mstar\|_2^2q_\sigma\right\}
 \leq 2^{d/2}/p_A.
\]
Taking logarithms and using the monotonicity of
$p\mapsto p\log(2^{d/2}/p)$ on $(0,1/4]$, together with
$p_A\leq\eta\leq1/4$, gives the second bound.
The approximation error bound follows from the squared triangle inequality.
\end{proof}

To approximate the clipped sum $F_0$, we assemble the weighted monomials
in parallel as in the proof of
Theorem~1 of \citet{yarotsky2017}.

\begin{lemma}[ReLU approximation of weighted polynomial sums]\label{lem:polynomial-assembly}
Let $m\geq0$ and $N\geq1$ be integers. Let each of $N$ cell
weights be a product of $d+1$ factors in $[0,1]$, and put
$M=(m+1)^{d+1}$. Suppose their factors and the $d+1$ normalized
coordinates per cell, clamped to $[-1,1]$, have exact ReLU
representations of size and depth $C_d$, Lipschitz constants at most
$L_{\mathrm{enc}}\geq1$, and weights and biases bounded in absolute value by
$A_{\mathrm{enc}}\geq1$.
Let $B\geq1$. On each cell take an $\R^d$-valued polynomial in its
normalized coordinates of degree at most $m$ in each variable, with
real coefficients bounded in absolute value by $B$. Clip the weighted
sum coordinatewise at $B$. For any $\varepsilon\in(0,1/2)$, a deep ReLU
network approximates this clipped sum uniformly in Euclidean norm
to accuracy $\varepsilon$. Its size and width are at most
$C_dNM(m+1)L_\eta$, and its depth is at most $C_d(m+1)L_\eta$, where
\[
 \eta=\min\left\{\frac14,
 \frac{c_d\varepsilon}{NMB(m+1)}\right\},\qquad
 L_\eta=1+\log(1/\eta).
\]
Its global Lipschitz constant is at most
$C_dNMBL_{\mathrm{enc}} C_d^{m+1}$. Its weights and biases are bounded
in absolute value by $C_d\max\{A_{\mathrm{enc}},B\}$, and each output
coordinate is bounded by $B$.
\end{lemma}

\begin{proof}[Proof of Lemma~\ref{lem:polynomial-assembly}]
\textit{Step 1. Uniform realization error.}
Use the prescribed exact representations of the weight factors and
clamped coordinates. Each weighted monomial has at most
$(d+1)(m+1)$ factors. The product construction in Corollary~\ref{cor:bounded-products}
therefore uses at most $(d+1)(m+1)-1$ multiplications and incurs error
at most $[(d+1)(m+1)-1]\eta$.
Use the polynomial coefficients as weights in the affine sum of these
approximate monomials. Each output coordinate uses at most $NM$ terms,
so its error is at most $NMB(d+1)(m+1)\eta$. Taking the Euclidean norm
and clipping gives the uniform bound $\varepsilon$ for sufficiently
small $c_d$.

\textit{Step 2. Network size and Lipschitz bounds.}
Each chain uses only $d+1$ distinct normalized coordinates and $d+1$
weight factors. Compute them once and carry them through the network together
with the current product. Repeated powers reuse a coordinate. Signed values use positive and
negative ReLU channels, while nonnegative values pass unchanged.
Thus each layer of a chain uses only $C_d$ state channels. Including
their relay through each multiplier of Lemma~\ref{lem:multiplication},
a chain has size and depth at most $C_d(m+1)L_\eta$. Padding shorter chains to
the common depth with exact identity channels has the same order
of cost. Combining the $dNM$ parallel chains with the final affine sum and clipping
gives the bounds on size, width and depth.

By Corollary~\ref{cor:bounded-products}, each chain has Lipschitz constant
at most $L_{\mathrm{enc}} C_d^{m+1}$. Summation with the bounded coefficients
and nonexpansive clipping gives the stated global bound. By
Lemma~\ref{lem:multiplication}, the parameter bound follows from the
encoder bound $A_{\mathrm{enc}}$, the bound $B$ on the coefficients
in the affine sum, and the clipping threshold $B$.
\end{proof}

\subsection{Completion of the Proof of Theorem~\ref{thm:sieve}}
\label{sec:approximation-error}

\begin{proof}[Step 1. Integrated squared error of $F_0$]
For $\sigma\in[\sigmamin,\sigmamax]$, set $R(\sigma)=D_1(K+\sigma)\sqrt L$ and
$\Omega_\sigma^{\mathrm{app}}=\{x:\|x\|_\infty\leq R(\sigma),\ \Psi(\sigma,x)\leq e^L\}$.
If $\|Y+\sigma Z\|_\infty>R(\sigma)$, then either
$\|Y\|_\infty>R(\sigma)/2$ or $\sigma\|Z\|_\infty>R(\sigma)/2$.
The union bound and the tail estimates for $Y$ and $Z$ give
\begin{equation}
 \begin{split}
 q_\sigma\{\|x\|_\infty>R(\sigma)\}
 &\leq 2e^{-R(\sigma)^2/(4K^2)}+2d e^{-R(\sigma)^2/(8\sigma^2)}\\
 &\leq C_de^{-L},\qquad \sigma\in[\sigmamin,\sigmamax],
 \end{split}
 \label{eq:spatial-tail}
\end{equation}
for our fixed sufficiently large $D_1$.
At each active scale node, $\sigma/\sigma^{(j)}\leq2$, so $R(\sigma)\leq R_j$.
For $x\in \Omega_\sigma^{\mathrm{app}}$ the nonnegative weights $w_{jk}(\sigma,x)$ thus sum to one,
and $(\sigma,x)\in\mathcal R_L$ makes every cell with positive weight
favorable. By~\eqref{eq:taylor}, the convex combination of the local
polynomials has error at most $\varepsilon_0$ there. Since
$\|\mstar(\sigma,x)\|_2\leq C\sqrt L<B$, clipping preserves this bound.
By~\eqref{eq:psi-tail} and~\eqref{eq:spatial-tail},
$q_\sigma((\Omega_\sigma^{\mathrm{app}})^c)\leq C_de^{-L}$. When this upper bound is at most $1/4$,
Lemma~\ref{lem:exceptional-mass} and $\|F_0\|_2\leq C_d\sqrt L$ give
\begin{equation}
 \int_{(\Omega_\sigma^{\mathrm{app}})^c}\|F_0-\mstar\|_2^2q_\sigma
 \leq C_d(L+1)e^{-L}.
 \label{eq:bad-error}
\end{equation}
Integrating both contributions against $d\sigma/\sigma$ gives
\begin{equation}
 \calE_{\sigmamin,\sigmamax}(F_0;P)\leq C_d\ell\varepsilon_0^2+
 C_d\ell(L+1)e^{-L}.
 \label{eq:nominal-error}
\end{equation}
Choose $C_*\geq2$ large enough that the first term is at most
$C_d\delta^2/C_*^2\leq\delta^2/8$. Since $\ell\leq\Lambda$ and
$\delta^{-2}\leq e^{2\Lambda}$, the second term divided by $\delta^2$ is at most
\[
 C_d(C_1+1)\Lambda^2e^{-(C_1-2)\Lambda}
 \leq C_d(C_1+1)e^{-(C_1-4)},\qquad C_1\geq4,
\]
where $\Lambda\geq1$ and $\Lambda^2\leq e^{2\Lambda}$.
We can now fix $C_1$ so that the second term in~\eqref{eq:nominal-error}
is at most $\delta^2/8$ and $C_de^{-L}\leq1/4$. It follows that
$\calE_{\sigmamin,\sigmamax}(F_0;P)\leq\delta^2/4$. With these constants fixed, the
minimal choice of $m$ gives
$m+1\leq C_d[1+\log((1+\sqrt L)/\varepsilon_0)]\leq C_d\Lambda$.

\textit{Step 2. ReLU approximation of $F_0$ and network complexity.}
The number of retained cells satisfies
\begin{align}
 N_{\mathrm{cell}}&\leq C_dL^d\sum_{j=0}^J(1+K/\sigma^{(j)})^d\notag\\
 &\leq C_{d,K}L^{d+1}(\sigmamin^{-d}+\ell+1)
 \leq C_{d,K}\sigmamin^{-d}\Lambda^{d+2}.
 \label{eq:cell-count}
\end{align}
Indeed $J+1\leq CL(\ell+1)$, and the inverse powers sum to at most
$\sigmamin^{-d}/(1-e^{-d\ell/J})\leq C_dL\sigmamin^{-d}$ because
$\ell/J$ is comparable to $\nu/L$.

Each scale hat is piecewise affine with at most three knots. We clamp the
affine coordinates $u=(\sigma-\sigma^{(j)})/r_j^\sigma$ and $v_i=x_i/r_j^x-k_i$
to $[-1,1]$. The spatial hat factors also use $v_i$, with $|k_i|\leq R_j/r_j^x+2$.
Thus the hat factors and clamped coordinates have exact ReLU representations
of fixed size and depth. The grid spacings bound their slopes by
$L_{\mathrm{enc}}=CL/\sigmamin$. The knots in~\eqref{eq:scale-grid} and the offsets
in~\eqref{eq:spatial-grid} give the parameter bound
$A_{\mathrm{enc}}=C_{d,K}(1+\sigmamax+L/\sigmamin)$.
Each cell polynomial has at most $M=(m+1)^{d+1}\leq C_d\Lambda^{d+1}$
monomials per coordinate, with coefficients bounded by $B=C_3\sqrt L$.

Applying Lemma~\ref{lem:polynomial-assembly} to the clipped sum $F_0$
in~\eqref{eq:nominal} with $N=N_{\rm cell}$ and $\varepsilon=\varepsilon_0$
gives a network $f_{0,P}$ with
$\sup_{\sigma,x}\|f_{0,P}(\sigma,x)-F_0(\sigma,x)\|_2\leq\varepsilon_0$.
The resulting multiplication tolerance satisfies
$\eta^{-1}=\max\{4,N_{\rm cell}MB(m+1)/(c_d\varepsilon_0)\}$.
By~\eqref{eq:cell-count} and the bounds above, the logarithms of
$N_{\rm cell}$, $M$, $B$, $m+1$, and
$\varepsilon_0^{-1}=C_*\sqrt{\ell\vee1}/\delta$ are all $O_{d,K}(\Lambda)$.
Hence $L_\eta=1+\log(1/\eta)\leq C_{d,K}\Lambda$, and
\begin{align*}
 \max\{\operatorname{size}(f_{0,P}),\operatorname{width}(f_{0,P})\}
 &\leq C_dN_{\rm cell}M(m+1)L_\eta\leq C_{d,K}\sigmamin^{-d}\Lambda^{2d+5},\\
 \operatorname{depth}(f_{0,P})&\leq C_d(m+1)L_\eta\leq C_{d,K}\Lambda^2.
\end{align*}
Moreover, $N_{\rm cell},M,\sqrt L,L_{\mathrm{enc}}$ are polynomially bounded in $\sigmamax/(\sigmamin\delta)$,
as is $C_d^{m+1}$ because $m\leq C\Lambda$.
The lemma therefore proves~\eqref{eq:network-lipschitz} and bounds all
weights and biases by $C_d\max\{A_{\mathrm{enc}},B\}$. Final clipping
gives~\eqref{eq:network-bound}.

Integrating the uniform realization
error and using the bound from Step~1 gives
\[
 \calE_{\sigmamin,\sigmamax}(f_{0,P};P)
 \leq 2\calE_{\sigmamin,\sigmamax}(F_0;P)+2\ell\varepsilon_0^2
 \leq\delta^2 ,
\]
where the last inequality uses $C_*\geq 2$. This proves~\eqref{eq:network-approx}.
\end{proof}

\subsection{Measurable Minimizers and Covering Numbers}
\label{sec:relu-class-proofs}

\begin{lemma}[Existence of measurable empirical minimizers]
\label{lem:erm-selection}
The class $\mathcal N_2$ in Definition~\ref{def:relu-class} has a compact parameter
representation, is separable for uniform convergence on compact input
sets, and admits a measurable exact minimizer of the empirical denoising
risk.
\end{lemma}

\begin{proof}
We first construct a compact parameter space and then select an empirical
minimizer using nested compact sets.
For each depth $r\leq D$, pad hidden layers to width $W$ with zeros.
The parameter vectors with $\|\theta\|_\infty\leq A$ and
$\#\{j:\theta_j\ne0\}\leq S$ form a finite union of compact coordinate boxes.
The Lipschitz constraint in~\eqref{eq:relu-class} is closed since it is the
intersection, over pairs $u,v$ in a countable dense subset of
$I\times\R^d$, of the closed conditions
$\|f_\theta(u)-f_\theta(v)\|_2\leq L_{\mathrm{Lip}}\|u-v\|_2$ on the clipped
predictor $f_\theta$. The finite disjoint union over depths thus gives
a compact metric parameter space. Joint continuity in the input and
parameters makes its image compact and separable for uniform convergence
on compact input sets.

The empirical risk is jointly continuous in the sample and parameters
and attains its minimum. To select a minimizer measurably, enumerate a
dense subset of the parameter space. At step $k$, take the first closed
ball of radius $2^{-k}$ centered in this subset whose intersection with
the previously selected compact set contains a minimizer, starting with
the whole space. For each fixed history this test compares the minima
over two fixed compact sets, skipping empty intersections. Both minima
are continuous in the sample. Since there are countably many finite
histories, the selected centers are measurable. The nested intersections
contain minimizers and have diameters tending to zero, so the centers
converge to a measurable minimizer.
\end{proof}

\begin{proof}[Proof of Proposition~\ref{prop:relu-entropy}]
Following \citet[Lemma~5]{schmidthieber2020} and
\citet[Lemma~3]{suzuki2019}, we partition the parameter space for each
sparsity pattern into boxes. A layerwise perturbation bound controls
how much the network output varies within a box. We choose the box
width so that one admissible network from each occupied box suffices
to cover the class.
For $Q\geq1$ and $\varepsilon>0$, put $M=\max\{W,d+1,2\}$,
$P_*=D(M+1)^2$, $V=(M+1)(A+1)$ and $T_*=D(Q+1)V^D$.
In a padded network of depth $r\leq D$, the output of layer $k$ has
maximum norm at most $V^k(Q+1)$ on $[-Q,Q]^{d+1}$, by induction using
$\|A_kv+b_k\|_\infty\leq MA\|v\|_\infty+A$. For two such networks
whose parameter vectors differ by at most $\eta$ in maximum norm,
let $\Delta_k$ be the supremum over inputs in $[-Q,Q]^{d+1}$ of the
maximum norm of the difference between their outputs at layer $k$. Then
\[
 \Delta_0=0,\qquad
 \Delta_k\leq V\Delta_{k-1}+\eta V^k(Q+1).
\]
Hence $\Delta_r\leq r\eta V^r(Q+1)\leq T_*\eta$, and clipping
preserves this bound.

There are at most $P_*$ coefficient positions per depth and at most
$(S+1)P_*^S$ choices of up to $S$ positions. For each choice, partition
the corresponding intervals $[-A,A]$ into at most $1+2A/\eta$ pieces
of length at most $\eta$. In each box containing a parameter vector
whose clipped network satisfies the input Lipschitz bound $L_{\mathrm{Lip}}$,
choose one such network as the covering center.
With $\eta=\varepsilon/T_*$, counting these centers over all
depths gives the internal entropy bound
\begin{equation}
 \log N(\varepsilon,\mathcal N_2,\|\cdot\|_{\infty,\mathcal K})
 \leq \log\bigl(D(S+1)\bigr)
 +S\log\!\left[P_*\left(1+\frac{2AT_*}{\varepsilon}\right)\right].
 \label{eq:relu-entropy-explicit}
\end{equation}
For $\varepsilon\in(0,1]$, use
$\log T_*=\log D+\log(Q+1)+D\log V$ in this bound.
Collecting the depth, width, coefficient and input factors gives
\eqref{eq:relu-entropy-polynomial}.
\end{proof}

\Needspace{8\baselineskip}
\subsection{Oracle Inequality for Excess Denoising Risk}
\label{app:oracle-proof}

\begin{proof}[Proof of Lemma~\ref{lem:oracle}]
Write $W_i=(\sigma_i,X_i)$ and set $W=(\sigma,X)$ for the independent
observation in Section~\ref{sec:criterion}. Let $\mathbb P_n$ denote
empirical averaging over $(W_i,Z_i)$ and $\mathbb P$ integration against
the law of $(W,Z)$. The outer expectation averages over training samples.
By~\eqref{eq:regression}, the excess risk is
\[
 R(f)=\mathcal L(f)-\mathcal L(\mstar)
 =\ell^{-1}\calE_{\sigmamin,\sigmamax}(f;P)
 =\E\|f(W)-\mstar(W)\|_2^2.
\]

\textit{Step 1: Comparing empirical risks after truncation.}
Since $\hat f$ minimizes the empirical risk for the original responses
in~\eqref{eq:erm}, for every $g\in\calF$ we have
\[
 \mathbb P_n\bigl[\|Z-\hat f(W)\|_2^2-\|Z-g(W)\|_2^2\bigr]\leq0.
\]
To compare the truncated empirical risks, we bound the change in the
loss difference for each observation. Let $\widetilde Z_T=\clip_T(Z)$
and $m_T(W)=\E[\widetilde Z_T\mid W]$. The corresponding excess loss
on $\mathcal K_Q$ is
\[
 D_f=\one_{\{W\in\mathcal K_Q\}}
       \bigl(\|\widetilde Z_T-f(W)\|_2^2-\|\widetilde Z_T-m_T(W)\|_2^2\bigr).
\]
The loss at $m_T(W)$ cancels in $D_{\hat f}-D_g$. Clipping $Z$ adds
$2\langle Z-\widetilde Z_T,\hat f(W)-g(W)\rangle$ to the original loss
difference. This change has magnitude at most $4B\sqrt d\,\|Z-\widetilde Z_T\|_2$.
Restricting to $\mathcal K_Q$ then discards the clipped loss difference
when $W\notin\mathcal K_Q$. The discarded term has magnitude at most
$4dB(B+T)$ by the coordinate bounds. Applying both bounds to the empirical comparison gives
\begin{equation}
 \mathbb P_nD_{\hat f}-\mathbb P_nD_g
 \leq\eta_n:=4B\sqrt d\,\mathbb P_n\|Z-\widetilde Z_T\|_2
   +4dB(B+T)\mathbb P_n\one_{\{W\notin\mathcal K_Q\}}.
 \label{eq:oracle-clipped-comparison}
\end{equation}
Conditioning on $W$ gives the truncated population excess risk
\[
 R_{Q,T}(f):=\mathbb P D_f
 =\E\one_{\{W\in\mathcal K_Q\}}\|f(W)-m_T(W)\|_2^2.
\]
Adding the deviations from the empirical averages in~\eqref{eq:oracle-clipped-comparison} gives
\[
 R_{Q,T}(\hat f)\leq R_{Q,T}(g)+\eta_n
 +|(\mathbb P_n-\mathbb P)D_{\hat f}|
 +|(\mathbb P_n-\mathbb P)D_g|.
\]
It remains to control the last two terms uniformly over the class.

\textit{Step 2: From empirical risk to population risk.}
The factorization
\[
 D_f=\one_{\{W\in\mathcal K_Q\}}
       \langle f(W)-m_T(W), f(W)+m_T(W)-2\widetilde Z_T\rangle
\]
and the coordinate bounds imply
\begin{equation}
 |D_f|\leq3d(B+T)^2,\qquad
 \mathbb P D_f^2\leq9d(B+T)^2R_{Q,T}(f).
 \label{eq:oracle-variance}
\end{equation}
Take an internal $\varepsilon$-net of minimum cardinality $N$ on $\mathcal K_Q$.
For a fixed net point $h$, $(\mathbb P_n-\mathbb P)D_h$ is an average of
independent centered loss differences. By~\eqref{eq:oracle-variance}, each
is bounded in absolute value by $6d(B+T)^2$ and has variance at most
$9d(B+T)^2R_{Q,T}(h)$. For $t>0$, the two-sided Bernstein inequality gives, with
probability at least $1-2e^{-t}$,
\[
 \begin{aligned}
 |(\mathbb P_n-\mathbb P)D_h|
 &\leq \sqrt{18d(B+T)^2R_{Q,T}(h)\,t/n}+4d(B+T)^2t/n\\
 &\leq \tfrac14R_{Q,T}(h)+C_d(B+T)^2t/n,
 \end{aligned}
\]
where the second line uses $\sqrt{ab}\leq a/4+b$.
A union bound over the $N$ net points gives a failure probability of at most
$2Ne^{-t}$. For $u\geq0$, taking
$t=\log(2N)+u=\mathcal H_Q(\varepsilon)+\log 2+u$
makes this upper bound equal to $e^{-u}$.

For each $f\in\calF$, choose a net point $h$ with
$\|f-h\|_{\infty,\mathcal K_Q}\leq\varepsilon$. On $\mathcal K_Q$,
the common loss at $m_T$ cancels, giving
$D_f-D_h=\langle f(W)-h(W),f(W)+h(W)-2\widetilde Z_T\rangle$.
Its magnitude is at most $2d(B+T)\varepsilon$, and outside $\mathcal K_Q$
the difference vanishes. The same bound applies to its empirical and
population averages. Thus replacing $h$ by $f$ costs at most
$4d(B+T)\varepsilon$ in the centered average, and
$R_{Q,T}(h)\leq R_{Q,T}(f)+2d(B+T)\varepsilon$.
Applying both estimates on the same event gives
\begin{equation}
 \begin{aligned}
 |(\mathbb P_n-\mathbb P)D_f|
 &\leq\tfrac14R_{Q,T}(f)+\Delta_n(u) \quad\text{for all }f\in\calF,\\
 \Delta_n(u)&=\frac{C_d(B+T)^2\{\mathcal H_Q(\varepsilon)+\log 2+u\}}n
            +C_d(B+T)\varepsilon .
 \end{aligned}
 \label{eq:bernstein}
\end{equation}
On the event in~\eqref{eq:bernstein}, apply the deviation bound to both
$\hat f$ and $g$ in the empirical comparison. Moving
$\tfrac14 R_{Q,T}(\hat f)$ to the left gives
$R_{Q,T}(\hat f)-\tfrac43\eta_n\leq\tfrac53R_{Q,T}(g)+\tfrac83\Delta_n(u)$.
For a fixed comparator $g$, we integrate this tail bound for
$R_{Q,T}(\hat f)-\tfrac43\eta_n$ using
$\Delta_n(u)-\Delta_n(0)=C_d(B+T)^2u/n$.
Since $\mathcal H_Q(\varepsilon)+\log 2+1\leq
2\{\mathcal H_Q(\varepsilon)+1\}$, we obtain
\begin{equation}
 \E R_{Q,T}(\hat f)\leq\tfrac53R_{Q,T}(g)+\tfrac43\E\eta_n
      +\frac{C_d(B+T)^2\{\mathcal H_Q(\varepsilon)+1\}}n
      +C_d(B+T)\varepsilon .
 \label{eq:oracle-truncated-risk}
\end{equation}

\textit{Step 3: Returning to the untruncated excess risk.}
Integration of the marginal Gaussian tails gives
\begin{equation}
 \E\|Z-\widetilde Z_T\|_2\leq C_de^{-T^2/2},\qquad
 \tau_2(T):=\E\|Z-\widetilde Z_T\|_2^2\leq C_d(T+1)e^{-T^2/2}.
 \label{eq:response-tail}
\end{equation}
Since $\mstar(W)-m_T(W)=\E[Z-\widetilde Z_T\mid W]$, conditional
Jensen's inequality gives $\E\|\mstar(W)-m_T(W)\|_2^2\leq\tau_2(T)$.
For $f\in\calF$, write $f-\mstar=(f-m_T)+(m_T-\mstar)$ and use
$\|a+b\|_2^2\leq2\|a\|_2^2+2\|b\|_2^2$. Splitting the first term
according to whether $W\in\mathcal K_Q$ gives
\begin{align}
 R(f)&\leq2R_{Q,T}(f)
    +2\E\!\left[\one_{\{W\notin\mathcal K_Q\}}\|f(W)-m_T(W)\|_2^2\right]
    +2\tau_2(T)\notag\\
 &\leq2R_{Q,T}(f)+4d(B^2+T^2)p_{\mathrm{out}}(Q)
    +2\tau_2(T),\label{eq:oracle-restore-risk}
\end{align}
since $\|f(W)-m_T(W)\|_2^2\leq d(B+T)^2\leq 2d(B^2+T^2)$.
Conversely, in $R_{Q,T}(f)$ write $f-m_T=(f-\mstar)+(\mstar-m_T)$.
Both squared terms are nonnegative, so extending their integrals from
$\mathcal K_Q$ to all inputs gives
\begin{equation}
 R_{Q,T}(f)\leq2R(f)+2\tau_2(T).
 \label{eq:oracle-comparator-risk}
\end{equation}

Conditional on the training sample, apply~\eqref{eq:oracle-restore-risk}
to $\hat f$ and then take expectations. Bound the resulting
$\E R_{Q,T}(\hat f)$ by~\eqref{eq:oracle-truncated-risk}, and use
\eqref{eq:oracle-comparator-risk} to replace the comparator term
$R_{Q,T}(g)$ on the right by $2R(g)+2\tau_2(T)$.
Taking expectations in the definition of $\eta_n$ in~\eqref{eq:oracle-clipped-comparison} gives
\[
 \E\eta_n=4B\sqrt d\,\E\|Z-\widetilde Z_T\|_2
       +4dB(B+T)p_{\mathrm{out}}(Q).
\]
The input tails from $\E\eta_n$ and~\eqref{eq:oracle-restore-risk}
contribute at most $C_d(B+T)^2p_{\mathrm{out}}(Q)$. By~\eqref{eq:response-tail},
the first moment in $\E\eta_n$ and the terms involving $\tau_2(T)$
together contribute at most $C_d(B+T+1)e^{-T^2/2}$.
The covering terms are those in~\eqref{eq:oracle-truncated-risk} up to a constant factor.
Since $\ell R(f)=\calE_{\sigmamin,\sigmamax}(f;P)$, multiplying by
$\ell$ and taking the infimum over $g\in\calF$ gives~\eqref{eq:oracle}.

For an approximate minimizer, the right-hand side of the empirical
comparison~\eqref{eq:oracle-clipped-comparison} gains $\varepsilon_{\rm opt}$.
Moving $\tfrac14 R_{Q,T}(\hat f)$ to the left in Step~2 thus adds
$\tfrac43\E\varepsilon_{\rm opt}$ to~\eqref{eq:oracle-truncated-risk}.
The factor $2$ in~\eqref{eq:oracle-restore-risk} and the factor $\ell$
in converting excess risk to integrated squared error via~\eqref{eq:regression}
give the additional term $\tfrac83\ell\,\E\varepsilon_{\rm opt}$.
\end{proof}

\section{Relative Entropy Identity on Path Space}
\label{app:entropy-proof}

At time $\sigmamin^2$, the forward process $V_t=Y+B_t$ has the smooth
positive density $q_{\sigmamin}$. By independence of Brownian increments,
the segment from $\sigmamin^2$ to $\sigmamax^2$ is a Brownian motion
with this initial law. Its time reversal $\overline V_u=V_{\sigmamax^2-u}$,
$u\in[0,\overline u]$, has terminal distribution $q_{\sigmamin}$.
The time-reversal formula \citep{haussmann1986,foellmer1985} gives
\begin{equation}
 d\overline V_u=s^*(\sigma(u),\overline V_u)\,du+d\overline B_u,
 \qquad \overline V_0\sim q_{\sigmamax}.
 \label{eq:reverse-true}
\end{equation}
Here $\overline B$ is a Brownian motion with respect to the natural
filtration of $\overline V$.
The integrated score energy is finite:
\begin{equation}
 \int_0^{\overline u}\E\|s^*(\sigma(u),\overline V_u)\|_2^2\,du
 \leq2d\log(\sigmamax/\sigmamin),
 \label{eq:fisher-energy}
\end{equation}
by~\eqref{eq:noise-moments} and $du=-2\sigma\,d\sigma$.

On the canonical path space $C([0,\overline u],\R^d)$, write
$\xi_u(\omega)=\omega(u)$ for the coordinate process and use
its natural filtration.

\begin{lemma}[Relative entropy identity on path space]\label{lem:path-entropy}
Suppose $P\in\calP(K)$.
Let $\mathsf P$ denote the law on the canonical path space of the reverse
process $\overline V$ in~\eqref{eq:reverse-true}. Let $b=(b_u)_{u\in[0,\overline u]}$ be a progressively
measurable process on the canonical path space, bounded on this interval by
a deterministic constant that may depend on $\sigmamin$ and $\sigmamax$.
Let $\mathsf Q_b$ be the path law under which $\xi_0\sim\gamma_{\sigmamax}$ and
$\xi_u-\xi_0-\int_0^u b_v\,dv$ is a Brownian motion with respect to
the coordinate filtration.
Then
\begin{equation}
 \KL(\mathsf P\|\mathsf Q_b)
 =\KL(q_{\sigmamax}\|\gamma_{\sigmamax})
 +\frac12\int_0^{\overline u}
 \E_{\mathsf P}\|s^*(\sigma(u),\xi_u)-b_u\|_2^2\,du.
 \label{eq:path-entropy}
\end{equation}
\end{lemma}

We compare both path laws with a Brownian reference law. It\^o's formula
gives the score energy under the true law, and Girsanov's formula
supplies the terms involving $b$.

\begin{proof}
\textit{Step 1: The true path law and the Brownian reference.}
Let $\mathsf R$ be the law of Brownian motion with initial
distribution $\gamma_{\sigmamax}$, whose density is $\varphi_{\sigmamax^2}$.
The likelihood ratio is
\begin{equation}
 \frac{d\mathsf P}{d\mathsf R}(\xi)
 =\frac{q_{\sigmamin}(\xi_{\overline u})}{\varphi_{\sigmamax^2}(\xi_0)}.
 \label{eq:reference-ratio}
\end{equation}
Indeed, for a time grid containing $0$ and $\overline u$,
time reversal of Brownian motion started from $q_{\sigmamin}$ places the
initial density factor at the terminal point, giving $q_{\sigmamin}(\xi_{\overline u})$.
Symmetry leaves the product of Brownian transition densities unchanged.
This proves the identity on cylinder events, and hence on the path
sigma-field. Both densities in~\eqref{eq:reference-ratio} are strictly
positive, so $\mathsf P$ and $\mathsf R$ are equivalent.

For $\sigma\in\{\sigmamin,\sigmamax\}$, the Gaussian kernel bound and
Jensen's inequality give
\[
 -\frac{\E\|x-Y\|_2^2}{2\sigma^2}
 \leq \log q_\sigma(x)+\tfrac d2\log(2\pi\sigma^2)\leq0.
\]
Under $\mathsf P$, the initial law $q_{\sigmamax}$ of $\xi_0$ and the
terminal law $q_{\sigmamin}$ of $\xi_{\overline u}$ both have finite second moments. Thus
$\log q_{\sigmamin}(\xi_{\overline u})$, $\log q_{\sigmamax}(\xi_0)$ and
$\log\varphi_{\sigmamax^2}(\xi_0)$ are integrable under $\mathsf P$.

\textit{Step 2: Entropy dissipation along the heat flow.}
Set $g(u,x)=q_{\sigma(u)}(x)$. Since $\sigma(u)^2=\sigmamax^2-u$
stays positive on $[0,\overline u]$, Gaussian convolution gives a smooth,
strictly positive $g$ satisfying $\partial_u g=-\tfrac12\Delta g$.
Under $\mathsf P$, write $s_u=\nabla_x\log g(u,\xi_u)
=s^*(\sigma(u),\xi_u)$. On the canonical path space,
$\overline B_u:=\xi_u-\xi_0-\int_0^u s_v\,dv$ is the Brownian motion
in~\eqref{eq:reverse-true}. Applying It\^o's formula to $\log g(u,\xi_u)$ gives
\[
 d\log g(u,\xi_u)
 =s_u^\top d\overline B_u+\tfrac12\|s_u\|_2^2\,du.
\]
Indeed, $(\partial_u+\tfrac12\Delta)\log g=-\tfrac12\|\nabla_x\log g\|_2^2$,
and the reverse drift contributes $\|s_u\|_2^2$. By~\eqref{eq:fisher-energy}
the stochastic integral is a square-integrable martingale. In the logarithm
of~\eqref{eq:reference-ratio}, add and subtract $\log q_{\sigmamax}(\xi_0)$.
Taking expectations under $\mathsf P$ gives the initial KL term in the
first equality below. The second equality follows from the integrated
It\^o identity.
\begin{align}
 \KL(\mathsf P\|\mathsf R)
 &=\KL(q_{\sigmamax}\|\gamma_{\sigmamax})
   +\E_{\mathsf P}\bigl[\log g(\overline u,\xi_{\overline u})-\log g(0,\xi_0)\bigr]\notag\\
 &=\KL(q_{\sigmamax}\|\gamma_{\sigmamax})
   +\frac12\int_0^{\overline u}
       \E_{\mathsf P}\|s_u\|_2^2\,du.
 \label{eq:reference-entropy}
\end{align}

\textit{Step 3: Comparison with the bounded drift.}
For a deterministic bound $B_b$ on $\|b_u\|_2$ over $[0,\overline u]$,
\[
 \E_{\mathsf R}\exp\!\left(\frac12\int_0^{\overline u}\|b_u\|_2^2\,du\right)
 \leq e^{\overline u B_b^2/2}<\infty.
\]
By Novikov's condition \citep{karatzas1991}, the Girsanov exponential is a
martingale with conditional mean one given $\xi_0$. Under the resulting
law $\mathsf Q_b$, $\xi_0\sim\gamma_{\sigmamax}$ and $\xi$ has drift
$b$. The log likelihood ratio is
\[
 \log\frac{d\mathsf Q_b}{d\mathsf R}
 =\int_0^{\overline u} b_u^\top d\xi_u-\frac12\int_0^{\overline u}\|b_u\|_2^2\,du.
\]
Under any law with the stated drift and initial distribution, boundedness
of $b$ also permits the inverse change of measure. It recovers $\mathsf R$
and hence determines $\mathsf Q_b$ uniquely by the displayed density.
Since $\mathsf P$ and $\mathsf R$ are equivalent, the integral against
$\xi$ has the same version under both laws. Under $\mathsf P$,
\eqref{eq:reverse-true} gives $d\xi_u=s_u\,du+d\overline B_u$.
The integral of $b$ against $\overline B$ has mean zero because $b$ is
bounded, and $\int_0^{\overline u} b_u^\top s_u\,du$ is integrable by
Cauchy--Schwarz and~\eqref{eq:fisher-energy}.
Subtracting $\E_{\mathsf P}\log(d\mathsf Q_b/d\mathsf R)$
from~\eqref{eq:reference-entropy} and completing the square
proves~\eqref{eq:path-entropy}.
\end{proof}

\section{Denoising Approximation on a Cube}
\label{app:cube-small}

We first bound the change in the conditional noise mean under a perturbation
of the density. We use the integrated bound to replace the density by a
piecewise polynomial on cells of width $r$ at small noise scales. We then
join the resulting network to the one obtained from local analyticity at
larger scales by interpolating their outputs on $[r,2r]$.

\subsection{Stability of the Conditional Noise Mean}
\label{app:cube-stability-proof}

\begin{proof}[Proof of Proposition~\ref{prop:cube-stability}]
Fix $x\in\mathcal D$ and $\sigma\in(0,1]$. Choose a box of side $\sigma/2$
in $\mathcal D$ with one vertex at $x$, directing each side toward
the interior. Throughout this box the Gaussian kernel centered at $x$
is at least $(2\pi)^{-d/2}\sigma^{-d}e^{-d/8}$. Integration therefore gives
$q_\sigma^p(x)\geq c_d\kappa$ and the same bound for $q_\sigma^g(x)$.
Both smoothed densities are bounded above by $M$ at every scale, so
the ratio identity~\eqref{eq:psi-ratio} bounds the posterior
exponential moment at $(\sigma,x)$ by $M_dM/(c_d\kappa)$ for both densities.
Theorem~\ref{thm:analytic} therefore gives a common complex polydisc
with both radii equal to $c\sigma$.

Write $\E_p$ and $\E_g$ for expectations under the posteriors at this center
for the densities $p$ and $g$, respectively. In~\eqref{eq:complex-mean}, put
$D_p=\E_p e^{A}$ and $N_p=\E_p[(U+v)e^{A}]$, and define $D_g,N_g$ analogously.
For both posteriors, use the same perturbations $w=\zeta/\sigma-1$
and $v=(z-x)/\sigma$, and write $U=(x-Y)/\sigma$.
After decreasing $c$ if needed, the denominator and exponential moment
estimates in the proof of Theorem~\ref{thm:analytic} give, throughout this polydisc,
$|D_p|\geq3/4$, $|D_g|\geq3/4$, and
\[
 \E_p[(1+\|U+v\|_2)e^{|A|}]\leq C,\qquad
 \E_g[(1+\|U+v\|_2)e^{|A|}]\leq C.
\]
Define $\rho=p/g$ almost everywhere on $\mathcal D$. Bayes' formula gives
$\E_p F=\E_g[\rho F]/\E_g\rho$ for every integrable posterior
observable $F$. Since $\|\rho-1\|_{L^\infty(\mathcal D)}\leq\varepsilon/\kappa$ and
$\E_g\rho\geq\kappa/M$,
\[
 \left\|\frac{\rho}{\E_g\rho}-1\right\|_{L^\infty(\mathcal D)}
 \leq \frac{2M}{\kappa^2}\,\varepsilon .
\]
Applying this bound to the two integrands gives
$|D_p-D_g|+\|N_p-N_g\|_2\leq C\varepsilon$. Subtracting
$N_g/D_g$ from $N_p/D_p$ and multiplying by $(1+w)^{-1}$ as
in~\eqref{eq:complex-mean} proves the local bound.

For the integrated bound, consider the two Gaussian heat flows
\citep{hirata2012}. At time $t$ write $a=q_{\sqrt t}^p$ and $b=q_{\sqrt t}^g$.
Gaussian convolution preserves the inequalities
$(\kappa/M)g\leq p\leq(M/\kappa)g$, so $a/b\in[\kappa/M,M/\kappa]$.
On $[\sigmamin^2,\sigmamax^2]$ the densities and their first two
spatial derivatives have uniform Gaussian tails, by compact support.
Each log gradient has at most linear growth since it equals
$(\E[Y\mid X_{\sqrt t}=x]-x)/t$ under its own law. These estimates
permit differentiation under the integral and make the boundary terms
in integration by parts vanish. Using the heat equations and $\int\Delta a=0$,
we obtain
\begin{align*}
 2\frac{d}{dt}\KL(a\|b)
 &=\int \bigl[\Delta a\log(a/b)-(a/b)\Delta b\bigr]\,dx\\
 &=-\int \bigl(\nabla a-(a/b)\nabla b\bigr)\cdot\nabla\log(a/b)\,dx
 =-\int a\|\nabla\log(a/b)\|_2^2\,dx .
\end{align*}
Integrate in $t$, set
$t=\sigma^2$, and use $m_p-m_g=-\sigma\nabla\log(q_\sigma^p/q_\sigma^g)$
to obtain the equality below. The inequality follows from contraction of
relative entropy under Gaussian convolution and nonnegativity of the
relative entropy at $\sigmamax$.
\begin{equation}
 \int_{\sigmamin}^{\sigmamax}\|m_p-m_g\|_{L^2(q_{\sigma}^p)}^2\,\frac{d\sigma}{\sigma}
 =\KL(q_{\sigmamin}^p\|q_{\sigmamin}^g)-\KL(q_{\sigmamax}^p\|q_{\sigmamax}^g)\leq \KL(p\|g).
 \label{eq:cube-heat}
\end{equation}
Finally, $\log u\leq u-1$ gives $\KL(p\|g)\leq\int_{\mathcal D}(p-g)^2/g$.
Since $g\geq\kappa$ almost everywhere on $\mathcal D$ and
$\|p-g\|_{L^\infty(\mathcal D)}\leq\varepsilon$,
the unit volume of $\mathcal D$ gives the bound $\varepsilon^2/\kappa$.
\end{proof}

\subsection{Approximation at Small Noise Scales}

For a H\"older density we use a single piecewise polynomial approximation
at every small noise scale. To evaluate its conditional noise mean up
to the boundary, we integrate each polynomial over its cell against the
Gaussian kernel, as in the approximation of the score numerator and
denominator by \citet[Appendix~B]{fuconditional}.

\begin{lemma}[Small-noise approximation on the cube]\label{lem:cube-small}
Let $p$ be a probability density supported on $\mathcal D=[0,1]^d$, with $p\ge\kappa>0$
on $\mathcal D$ and $\|p\|_{C^{k,\alpha}(\mathcal D)}\le M$, where
$s>2$, $k=\lceil s\rceil-1$, and $\alpha=s-k$.
Take $r\in(0,r_0]$ with $1/r$ an integer, where the threshold
$r_0\in(0,1/2]$ depends only on $d,s,\kappa,M$. Set $\sigmamin=r^s$
and $L=\log(1/r)$. There is a deep ReLU network $f^{\circ}$ satisfying
\begin{equation}
  \calE_{\sigmamin,2r}(f^{\circ};P)\le Cr^{2s},\qquad P(dy)=p(y)\,dy .
  \label{eq:cube-small-energy}
\end{equation}
Its size and width are at most $Cr^{-d}L^3$ and its depth is at most
$CL^2$. Each output coordinate is bounded by $C\sqrt L$. The absolute
values of its parameters and its Lipschitz constant in $(\sigma,x)$ are at
most $Cr^{-C}$. All constants depend only on $d,s,\kappa,M$.
\end{lemma}

\begin{proof}
\textit{Step 1. Approximation of the density and its denoising function.}
Partition $\mathcal D$ into cubes of side $r$. On each cell take the Taylor
polynomial of $p$ of degree $k$ at the cell center. Each segment from
the center to a point in that cell lies in $\mathcal D$ and has length
at most $\sqrt d\,r/2$. Taylor's formula along these segments therefore
bounds the remainder by $Cr^s$ uniformly over all cells. Since the cube has unit
volume, the piecewise polynomial has integral $1+O(r^s)$. Its uniform
error is less than $\kappa/4$ for all sufficiently small $r$, so it is
positive on each cell. Normalizing it on $\mathcal D$ and setting it to
zero outside gives a density $g$ with
\[
 \|p-g\|_{L^\infty(\mathcal D)}\le Cr^s,\qquad
 \kappa/2\le g\le 2M\ \text{on }\mathcal D .
\]
For any predictor $f^{\circ}$, the squared triangle inequality gives
\begin{align*}
 \calE_{\sigmamin,2r}(f^{\circ};P)
 &\leq 2\int_{\sigmamin}^{2r}
    \|m_p-m_g\|_{L^2(q_\sigma^p)}^2\,\frac{d\sigma}{\sigma}\\
 &\quad+2\int_{\sigmamin}^{2r}
    \|m_g-f^{\circ}\|_{L^2(q_\sigma^p)}^2\,\frac{d\sigma}{\sigma}.
\end{align*}
Since both densities lie between $\kappa/2$ and $2M$ on $\mathcal D$,
the integrated estimate~\eqref{eq:cube-stability-risk} in
Proposition~\ref{prop:cube-stability} bounds the first term by $Cr^{2s}$
over the full interval. We control the second term by constructing a
network that approximates $m_g$.

\textit{Step 2. Truncated moments and control of the denominator.}
Write $q=q_{\sigma}^g$ and $N=q_{\sigma}^g m_g$. In dimension one,
consider a cell $[u,v]$ and let $\phi$ and $\Phi$ be the standard
normal density and distribution function. With $z=(x-y)/\sigma$,
the constant monomial contributes
\[
 \int_u^v \sigma^{-1}\phi\bigl((x-y)/\sigma\bigr)\,dy
 =\int_{(x-v)/\sigma}^{(x-u)/\sigma}\phi(z)\,dz
 =\Phi\bigl((x-u)/\sigma\bigr)-\Phi\bigl((x-v)/\sigma\bigr)
\]
to $q$. For the cell polynomial, the integrand is $g(x-\sigma z)\phi(z)$
for $q$ and $z\,g(x-\sigma z)\phi(z)$ for $N$, with the same limits.
If $v$ is the right endpoint of the support and $x>v$, both integrals
use the same portion of the positive Gaussian tail.

In dimension $d$, on each cell
$\prod_i[c_i^-,c_i^+]$, expand $g$ in the monomials $y^\gamma$.
Their coefficients are uniformly bounded because the degree is fixed,
the cell centers lie in $\mathcal D$, and the derivatives of $p$ there are bounded.
Set
\[
 F_j(t)=\int_0^t v^j\phi(v)\,dv,\qquad
 z_i^-=(x_i-c_i^+)/\sigma,\qquad z_i^+=(x_i-c_i^-)/\sigma.
\]
The change of variables $y=x-\sigma v$ maps the cell to
$\prod_i[z_i^-,z_i^+]$. Expanding $(x-\sigma v)^\gamma$ and using
the product Gaussian density, we find that a monomial $y^\gamma$ with
coefficient one contributes
\begin{equation}
  \sum_{\nu\le\gamma}\binom{\gamma}{\nu}
     x^{\gamma-\nu}(-\sigma)^{|\nu|}
     \prod_{i=1}^d
     \{F_{\nu_i+b_i}(z_i^+)-F_{\nu_i+b_i}(z_i^-)\}
  \label{eq:cube-cell-moments}
\end{equation}
to $q$ for $b=0$ and to $N_j$ for $b$ equal to the $j$th coordinate
vector. Here $\nu\le\gamma$ is understood componentwise and
$\binom{\gamma}{\nu}=\prod_{i=1}^d\binom{\gamma_i}{\nu_i}$.
Summing with the polynomial coefficients gives $q$ and $N$
separately. Since $g\leq 2M$, we have $q\le 2M$ and
$|N_j|\le 2M\E|Z^{(j)}|$.

To compute $N/q$ also for noisy observations outside the cube, take
$T=C_1\sqrt L$ and consider
$\Omega_\sigma^{\mathrm{cube}}=\{x:\operatorname{dist}_\infty(x,\mathcal D)\le \sigma T\}$.
Under $p$, $\PP(X_{\sigma}\notin \Omega_\sigma^{\mathrm{cube}})\le \PP(\|Z\|_\infty>T)$.
Fix $C_1$ large enough that $L\PP(\|Z\|_\infty>T)\leq r^{2s+1}$
for all sufficiently small $r$.
For $x\in \Omega_\sigma^{\mathrm{cube}}$, project $x$ coordinatewise onto $\mathcal D$ and choose a
box of side $\sigma/2$ in $\mathcal D$ containing the projection. Every point of
this box lies within $\sigma(T+1)$ of $x$ in the maximum norm. Integrating
over the box cancels the factor $\sigma^{-d}$ in the Gaussian kernel and gives
\begin{equation}
 q_{\sigma}^g(x)\ge (\kappa/2)2^{-d}(2\pi)^{-d/2}e^{-d(T+1)^2/2}
       \ge 2\tau,\qquad \tau=c r^{b_0}.
 \label{eq:cube-positive-denominator}
\end{equation}
For $L\geq1$ we may take $b_0=d(C_1+1)^2/2$, since
$(T+1)^2\leq(C_1+1)^2 L$, and take $c>0$ depending only on $d,\kappa$.
Thus $[\tau,2M+1]$ can be covered by $O(\log(1/r))$ dyadic intervals
for evaluating the reciprocal of the denominator.

\textit{Step 3. Network evaluation of the moments.}
To control the second term in Step~1, it suffices to construct $f^\circ$ such that
\[
 \|f^\circ(\sigma,\cdot)-m_g(\sigma,\cdot)\|_{L^2(q_\sigma^p)}^2
 \leq Cr^{2s+1}\qquad\text{for all }\sigma\in[r^s,2r].
\]
The extra factor $r$ compensates for the length of the interval
on the logarithmic scale. We choose the accuracies by working backward
from the ratio $N/q$ on $\Omega_\sigma^{\mathrm{cube}}$.
Fix $J>s+1/2$ so that a pointwise error of $O(r^J)$ contributes
$O(r^{2J})=o(r^{2s+1})$ to the mean squared error.
Division can amplify errors by a factor of $O(\tau^{-2})=O(r^{-2b_0})$.
We choose $J_0>J+2b_0+1$ so that errors of at most $r^{J_0}$ in $q$
and each coordinate of $N$ contribute only $O(r^{J+1})$ to the ratio
error, leaving a tolerance of order $r^J$ for the final reciprocal and
multiplication. To achieve accuracy $r^{J_0}$ after summing over
$r^{-d}$ cells, we compute the moments and products
in~\eqref{eq:cube-cell-moments} to accuracy $r^{J_1}$ with
$J_1>J_0+d+1$. The extra power of $r$ absorbs the factor $(1+T)^k$
from the coordinate powers.

Clamp $\sigma$ to $[\sigmamin,2r]$ and each $x_i$ to
$[-T,1+T]$, which preserves the inputs on $\Omega_\sigma^{\mathrm{cube}}$. We use
Lemma~\ref{lem:multiplication} with normalized operands, choosing the
module accuracy to give the required error after rescaling. For any
fixed power of $r$ this costs $O(L)$ in size and depth, since the
operand bounds used below are polynomial in $1/r$.

To evaluate the primitive $F_j$, $0\le j\le k+1$, to accuracy
$O(r^{J_1})$ on the real line, clamp its argument to $[-T_{\mathrm{mom}},T_{\mathrm{mom}}]$.
With $T_{\mathrm{mom}}=C_3\sqrt L$ and $C_3$ sufficiently large, clamping
changes $F_j$ by at most $\int_{|v|>T_{\mathrm{mom}}}|v|^j\phi(v)\,dv\le r^{J_1}$.
For complex $|z|\le2$,
integration along the segment from $0$ to $T_{\mathrm{mom}}z$ bounds
$|F_j(T_{\mathrm{mom}}z)|$ by $C(1+T_{\mathrm{mom}})^{j+1}e^{2T_{\mathrm{mom}}^2}\le r^{-b_1}$ for a fixed
$b_1$. The Taylor coefficients of $r^{b_1}F_j(T_{\mathrm{mom}}z)$ are therefore
bounded by $2^{-i}$ at degree $i$. After restoring the factor $r^{-b_1}$,
the degree-$m$ Taylor remainder on $[-1,1]$ is at most $r^{-b_1}2^{-m}$.
Taking $m=\lceil(J_1+b_1)\log_2(1/r)\rceil=O(L)$ bounds it by $r^{J_1}$.
Evaluate the normalized polynomial by Horner's rule, clamping the intermediate
values to $[-2,2]$, which contains all exact partial evaluations.
At a normalized input $z\in[-1,1]$, a Horner step with product error
$\eta$ takes a previous error $e$ to at most $|z|e+\eta$.
The accumulated error is at most $m\eta$ before restoring the factor $r^{-b_1}$.
Taking $\eta$ a sufficiently high fixed power of $r$ gives the
required accuracy with size and depth $O(L^2)$.

Both the moment endpoints and the final ratio require reciprocals.
For a fixed $V>0$ and $v_0\in(0,V]$ with $v_0^{-1}\le Cr^{-C}$,
consider an input $t\in[v_0,V]$ and use linear hat
functions at the dyadic nodes
$v_j=2^jv_0$ through the first node above or equal to $V$. The end
hats are one-sided, so the weights sum to one. On the support of the
$j$th hat function, $y=t/v_j\in[1/2,2]$. Clamp $y$ to this interval on
the entire branch. To approximate $1/t=1/(v_jy)$ on that support, truncate
the geometric series in $1-y/2$ at degree $m$, giving
\[
 (2v_j)^{-1}\sum_{i=0}^{m}(1-y/2)^i .
\]
The geometric ratio lies in $[0,3/4]$. Clamp the Horner iterates to
$[0,4]$, which contains all exact partial sums. Each step then takes
an error $e$ to at most $3e/4+\eta$, giving total arithmetic error
at most $4\eta$. The truncation error before rescaling
is at most $4(3/4)^{m+1}$. Weight the scaled outputs by their hats
and sum. There are $O(L)$ parallel branches, and $v_j^{-1}\le Cr^{-C}$.
For any fixed $a>0$, we can choose $m\asymp L$ and $\eta=r^b$, with $b$
sufficiently large, so that the total error is $O(r^a)$, including the
error in multiplying by the hat functions. Each branch requires $O(L)$
successive multiplications and has size and depth $O(L^2)$. The resulting
network for the reciprocal has size $O(L^3)$ and depth $O(L^2)$, since
the branches operate in parallel.

To compute $z_i^\pm=(x_i-c_i^\mp)/\sigma$ in~\eqref{eq:cube-cell-moments},
let $\varepsilon_{\rm inv}$ and $\varepsilon_{\rm mult}$ bound the absolute
errors in $1/\sigma$ and the subsequent multiplication, respectively.
Since $|x_i-c_i^\mp|\leq 1+T$ and $F_j'(t)=t^j\phi(t)$ is bounded on $\R$,
the computed endpoint $\widetilde z_i^\pm$ satisfies
\[
 |F_j(\widetilde z_i^\pm)-F_j(z_i^\pm)|
 \leq C_j|\widetilde z_i^\pm-z_i^\pm|
 \leq C_j\bigl((1+T)\varepsilon_{\rm inv}+\varepsilon_{\rm mult}\bigr).
\]
Taking both tolerances equal to $r^{J_1+1}$ makes this error $o(r^{J_1})$.
Together with the uniform approximation of $F_j$, this gives an error
of $O(r^{J_1})$ in each truncated moment.

The exact moments are uniformly bounded, the coordinate powers are at
most $C(1+T)^k$, and each monomial contains a fixed number of factors.
Computing the coordinate powers and remaining products to accuracy
$r^{J_1}$ and summing over the cells bounds the errors in $q$ and each $N_j$ by
\[
 E:=Cr^{-d}(1+T)^k r^{J_1}\le r^{J_0},
\]
since $r(1+T)^k\to0$ as $r\downarrow0$.

Clamp the computed values of $q$ and each coordinate of $N$ to $[\tau,2M+1]$ and
$[-2M\E|Z^{(1)}|-1,2M\E|Z^{(1)}|+1]$, respectively, to obtain
$\widetilde q$ and $\widetilde N$.
On $\Omega_\sigma^{\mathrm{cube}}$ these intervals contain the exact values, so
$|\widetilde q-q|\leq E$ and $\|\widetilde N-N\|_\infty\leq E$.
Since $q\geq2\tau$ by~\eqref{eq:cube-positive-denominator} and
$\widetilde q\geq\tau$ by construction,
\[
 \left\|\frac{\widetilde N}{\widetilde q}-\frac Nq\right\|_\infty
 \leq\frac E\tau+\frac{\|N\|_\infty E}{2\tau^2}
 \leq C r^{J_0-2b_0}=O(r^{J+1}),
\]
where $\|N\|_\infty=\max_j|N_j|$ is uniformly bounded.

Approximate $1/\widetilde q$ to absolute error $r^J$ on $[\tau,2M+1]$.
Multiplying by the bounded $\widetilde N_j$ keeps this error at $O(r^J)$.
Normalizing both factors to $[-1,1]$ requires rescaling the product by at
most $C/\tau$. Hence multiplier accuracy $\tau r^J/C$ gives uniform error
$O(r^J)$ in each coordinate of the ratio on $\Omega_\sigma^{\mathrm{cube}}$.

For fixed $d,k$, each of the $r^{-d}$ cells in the support of $g$
uses a fixed number of moment and reciprocal evaluations. Within each
multiplication chain, carrying the intermediate scalars through identity
channels adds $O_{d,k}(1)$ nonzero parameters per layer. Parallel
evaluation over these cells, followed by summation and a final division,
gives size and width $O(r^{-d}L^3)$ and depth $O(L^2)$.

By Lemma~\ref{lem:multiplication} each normalized Horner step has a
Lipschitz constant bounded independently of its precision. Over $O(L)$
steps this gives a factor $C^{O(L)}$, polynomial in $1/r$. The
$r$-dependent rescalings occur at the ends of the normalized recursions,
and only a fixed number of these evaluations are composed in series.
The rescalings, hat slopes and number of summands are all polynomial
in $1/r$, giving the claimed Lipschitz bound. The same rescalings and
the parameter bound in Lemma~\ref{lem:multiplication} give the bound
on weights and biases.

\textit{Step 4. Integrated error.}
Clamp the output to $[-B,B]^d$ with $B=C_2\sqrt L$. On $\Omega_\sigma^{\mathrm{cube}}$, its
distance from $\clip_B(m_g)$ is $O(r^J)$, and elsewhere the distance
is at most $2\sqrt d B$. To control clipping of $m_g$ itself, note
that $p\le Cg$ on $\mathcal D$, so $q_{\sigma}^p\le Cq_{\sigma}^g$. Conditional Jensen's
inequality under $g$ gives for each coordinate
\[
 \int (|m_{g,j}|-B)_+^2 q_{\sigma}^p\,dx
 \le C\,\E (|Z^{(j)}|-B)_+^2 .
\]
Choose $C_2$ large enough that the displayed Gaussian tail
moment is $O(r^{2s+1})$. The choice of $T$ in Step~2 gives the same
bound for $B^2\PP(\|Z\|_\infty>T)$. Thus the numerical error, the
clipping error and the contribution from $(\Omega_\sigma^{\mathrm{cube}})^c$ together give
$\|f^{\circ}-m_g\|_{L^2(q_\sigma^p)}^2=O(r^{2s+1})$ uniformly in $\sigma$.
Integrating the uniform bound gives
\[
 \int_{r^s}^{2r} Cr^{2s+1}\,\frac{d\sigma}{\sigma}
 =Cr^{2s+1}\bigl((s-1)L+\log 2\bigr)=O(r^{2s}),
\]
since $rL=r\log(1/r)$ is bounded. Combining this estimate with the
bound for $m_p-m_g$ from Step~1 proves~\eqref{eq:cube-small-energy}.
\end{proof}

\subsection{Approximation over the Full Noise Interval}
\label{app:cube-transition}

\begin{proof}[Proof of Theorem~\ref{thm:cube-approx}]
On $[\sigmamin,2r]$, Lemma~\ref{lem:cube-small} gives a network
$f^{\circ}$ with integrated squared error at most $Cr^{2s}$. On the cube,
$\|Y\|_2\leq\sqrt d$ gives~\eqref{eq:tail-class}
with $K$ depending only on $d$. Theorem~\ref{thm:sieve} applied on
$[r,\sigmamax]$ with accuracy $\delta$ gives $f^{\diamond}$ with integrated
squared error at most $\delta^2$. Both networks satisfy the stated
resource bounds since $\log(1/r)\leq\Lambda$ and
$1+\log(\sigmamax/(r\delta))\leq\Lambda$.

Extend both networks by projecting the scale onto their respective
intervals. Let $\lambda(\sigma)=\min\{1,\max\{0,(\sigma-r)/r\}\}$ and set
$f^{\dagger}=(1-\lambda)f^{\circ}+\lambda f^{\diamond}$. Whenever a
branch has positive weight, its projection leaves $\sigma$ unchanged.
On $[r,2r]$ the squared error of the convex combination is bounded by
the same convex combination of the two squared errors. Below $r$ only
$f^\circ$ contributes and above $2r$ only $f^\diamond$ contributes. Hence
\[
 \calE_{\sigmamin,\sigmamax}(f^{\dagger};P)
 \leq\calE_{\sigmamin,2r}(f^{\circ};P)+\calE_{r,\sigmamax}(f^{\diamond};P)
 \leq Cr^{2s}+\delta^2 .
\]

To approximate $f^{\dagger}$ uniformly with a deep ReLU network, set $\ell=\log(\sigmamax/\sigmamin)$
and $\eta=\delta/\sqrt{d(\ell\vee1)}$. Choose $B_0=C\sqrt\Lambda\geq1$
bounding the output coordinates of both branches. The scale projections and the weight $\lambda$ are
piecewise affine. Evaluate the two branches in parallel and write
$f^{\dagger}=f^{\circ}+\lambda(f^{\diamond}-f^{\circ})$. For each coordinate, divide the difference
by $2B_0$ and apply Lemma~\ref{lem:multiplication} on $[-1,1]^2$ with
accuracy $\eta/(2B_0)$. Restore the factor $2B_0$, add $f^{\circ}$, and
clip at $B_0$. Since each coordinate of $f^{\dagger}$ lies in $[-B_0,B_0]$,
the resulting network $f_0$ has coordinatewise error at most $\eta$
throughout $[\sigmamin,\sigmamax]\times\R^d$.

Since $\log(B_0/\eta)\leq C\Lambda$, the multiplications add
$O_d(\Lambda)$ layers and nonzero parameters. A fixed number of
identity channels carry the scale or branch outputs through at most
$O(\Lambda^2)$ layers. The combined network therefore has depth at
most $C\Lambda^2$ and size and width at most $Cr^{-d}\Lambda^{2d+5}$.
The scale projections and clipping are nonexpansive, the normalized
multiplier has bounded Lipschitz constant, and $\Lip(\lambda)=1/r$.
After restoring the factor $2B_0$, we obtain the bound
$\Lip(f_0)\leq C_d\bigl(\Lip(f^{\circ})+\Lip(f^{\diamond})+B_0/r\bigr)$
in the joint input $(\sigma,x)$. This bound, the branch coefficients,
and the coefficients for the projections, rescalings and clipping are
all at most $(C\sigmamax/(\sigmamin\delta))^c$.

Finally, the coordinatewise error bound gives an integrated squared error
of at most $d\ell\eta^2\leq\delta^2$ between $f_0$ and $f^{\dagger}$.
Combining this with the bound for $f^{\dagger}$ by the squared triangle inequality
proves~\eqref{eq:cube-approx-full}.
\end{proof}

\section{Density Smoothness and Gaussian Smoothing Bias}
\label{app:bias}

Write $T_\sigma p=p*\varphi_{\sigma^2}$ and
$H_\beta(p)=\sup_{\sigma\in(0,1]}\sigma^{-\beta}\|T_\sigma p-p\|_1$.
We first characterize the $L^1$ smoothing bias in terms of the smoothness of $p$ on
$\R^d$, then estimate the mass that Gaussian smoothing moves across the
boundary of a cube.

\begin{proposition}[Besov characterization of Gaussian smoothing bias]\label{prop:besov}
For $\beta\in(0,2)$ and $p\in L^1(\R^d)$,
\begin{align}
 \|p\|_{B^\beta_{1,\infty}}
 &\asymp\|p\|_1+H_\beta(p)\notag\\
 &\asymp\|p\|_1+
 \sup_{0<\|v\|_2\leq1}
 \frac{\|p(\cdot+v)-2p+p(\cdot-v)\|_1}{\|v\|_2^\beta}.
 \label{eq:besov-full}
\end{align}
The constants depend only on $d,\beta$ and the chosen norm convention.
\end{proposition}

\begin{proof}
For each $j\geq1$, the Gaussian smoothing difference at scale $2^{-j}$
controls the $j$th dyadic frequency block. Conversely, symmetry of the Gaussian
kernel expresses the smoothing difference as an average of second differences.

\textit{Step 1: From smoothing bias to the Besov norm.}
Use the Fourier transform convention
$\hat g(\xi)=\int e^{-i\xi\cdot x}g(x)\,dx$.
Fix an inhomogeneous smooth dyadic decomposition
$\mathsf L_0+\sum_{j\geq1}\mathsf L_j=I$, where $\mathsf L_0$
is the low-frequency block. For $j\geq1$, use smooth annular cutoffs
$\psi(2^{-j}\xi)$ for the multipliers of $\mathsf L_j$
\citep{triebel1983,moussai2020}.
The usual Besov norm is equivalent to
$\|\mathsf L_0p\|_1+\sup_{j\geq1}2^{j\beta}\|\mathsf L_jp\|_1$.
For $\beta>0$, it also controls $\|p\|_1$, since the
dyadic pieces are summable in $L^1$.
On the support of the $j$th cutoff, $\|\xi\|_2\asymp 2^j$.
Taking $\sigma=2^{-j}$ keeps the multiplier
$1-\exp(-\|2^{-j}\xi\|_2^2/2)$ of $I-T_{2^{-j}}$
bounded away from zero there, uniformly in $j$. To recover the block
$\mathsf L_jp$ from $p-T_{2^{-j}}p$, set
$m(\xi)=\psi(\xi)/(1-\exp(-\|\xi\|_2^2/2))$ on the annulus and zero
elsewhere. Since $m$ is smooth and compactly supported, the inverse Fourier
transform $k_j$ of $m(2^{-j}\cdot)$ has an $L^1$ norm independent of $j$
by scaling. By the definition of $m$ and Young's convolution inequality,
\[
 \mathsf L_jp=k_j*(p-T_{2^{-j}}p),\qquad
 \|\mathsf L_jp\|_1\leq CH_\beta(p)2^{-j\beta}.
\]
Since $\|\mathsf L_0p\|_1\leq C\|p\|_1$, this gives
$\|p\|_{B^\beta_{1,\infty}}\leq C(\|p\|_1+H_\beta(p))$.

\textit{Step 2: From second differences to smoothing bias.}
For the converse, write $\Delta_v^2p=p(\cdot+v)-2p+p(\cdot-v)$.
The difference characterization of \citet[Section~2.5.12, p.~110]{triebel1983} identifies the last
expression in~\eqref{eq:besov-full} as an equivalent Besov norm.
It gives $\|\Delta_v^2p\|_1\leq C\|p\|_{B^\beta_{1,\infty}}\|v\|_2^\beta$
for $\|v\|_2\leq1$. The same bound holds for $\|v\|_2>1$ since
$\|\Delta_v^2p\|_1\leq4\|p\|_1$. For $Z\sim N(0,I_d)$, symmetry gives
\[
 T_\sigma p-p=\tfrac12\E\Delta_{\sigma Z}^2p,\qquad
 \|T_\sigma p-p\|_1\leq C \sigma^\beta\|p\|_{B^\beta_{1,\infty}}\E\|Z\|_2^\beta.
\]
Taking the supremum over $\sigma\in(0,1]$ after dividing by $\sigma^\beta$
proves the required smoothing bound.
\end{proof}

The difference characterization requires the order of the difference to
exceed the smoothness index, which gives the restriction $\beta<2$
in~\eqref{eq:besov-full}. At $\beta=2$, write $t=\sigma^2$ for the
Gaussian variance. The heat semigroup in $t$ has generator
$\tfrac12\Delta$, so $2(T_\sigma p-p)/\sigma^2$ converges to $\Delta p$
in distributions as $\sigma\downarrow0$.

\begin{proposition}[Gaussian smoothing bias at and beyond $\beta=2$]\label{prop:endpoint}
For $p\in L^1(\R^d)$, $H_2(p)<\infty$ if and
only if $\Delta p$ is a finite signed Radon measure.
In that case,
\begin{equation}
 H_2(p)=\tfrac12\|\Delta p\|_{\mathcal M},
 \label{eq:endpoint}
\end{equation}
where $\|\cdot\|_{\mathcal M}$ denotes the total variation norm of a
finite signed measure.
If $H_\beta(p)<\infty$ for some $\beta>2$,
then $p=0$ almost everywhere.
\end{proposition}

\begin{proof}
\textit{Step 1: A measure-valued Laplacian bounds the bias.}
Suppose first that $\mu=\Delta p$ is a finite signed
Radon measure. For $t>0$, the heat equation gives
$\partial_t(p*\varphi_t)=\tfrac12\varphi_t*\mu$ in distributions.
Integrating this identity and using $p*\varphi_t\to p$ in $L^1$
as $t\downarrow0$ gives
\begin{equation}
 T_\sigma p-p=\tfrac12\int_0^{\sigma^2}\varphi_t*\mu\,dt.
 \label{eq:measure-laplacian}
\end{equation}
The integrand is $L^1$-continuous for $t>0$ with norm at most
$\|\mu\|_{\mathcal M}$. Thus the Bochner integral exists, the
distributional identity holds in $L^1$, and
$H_2(p)\leq\|\mu\|_{\mathcal M}/2$.

\textit{Step 2: A finite bias seminorm implies that the distributional Laplacian is a finite signed measure.}
Conversely, the functions $2(T_\sigma p-p)/\sigma^2$ have
$L^1$ norm at most $2H_2(p)$.
For any smooth compactly supported test function $\chi$,
symmetry of the Gaussian convolution gives
\[
 \lim_{\sigma\downarrow0}
 \int \frac{2(T_\sigma p-p)}{\sigma^2}\chi
 =\int p\,\Delta\chi.
\]
Indeed, $2(T_\sigma\chi-\chi)/\sigma^2\to\Delta\chi$ uniformly and
$p\in L^1$. Hence $|\langle\Delta p,\chi\rangle|
\leq2H_2(p)\|\chi\|_\infty$.
By density of the test functions in $C_0(\R^d)$, the Riesz representation
theorem gives $\Delta p\in\mathcal M$ with norm at most $2H_2(p)$.
Together with the inequality $H_2(p)\leq\|\Delta p\|_{\mathcal M}/2$
from Step~1, this proves~\eqref{eq:endpoint}.

\textit{Step 3: Bias of order greater than two.}
If $H_\beta(p)<\infty$ for some $\beta>2$, then
\[
 \left\|\frac{2(T_\sigma p-p)}{\sigma^2}\right\|_1
 \leq 2H_\beta(p)\sigma^{\beta-2}\longrightarrow 0
 \qquad\text{as }\sigma\downarrow0.
\]
The distributional limit from Step~2 therefore gives $\Delta p=0$. Thus
$\|\xi\|_2^2\hat p(\xi)=0$.
Hence $\hat p(\xi)=0$ for $\xi\ne0$.
Continuity gives $\hat p(0)=0$, and uniqueness of the Fourier
transform yields $p=0$ almost everywhere.
\end{proof}

For comparison, $p\in W^{1,1}$ gives
$\|T_\sigma p-p\|_1\leq \sigma\E\|Z\|_2\|\nabla p\|_1$,
and $p\in W^{2,1}$ gives
$\|T_\sigma p-p\|_1\leq \sigma^2\|\Delta p\|_1/2$.
The first inequality follows by integrating along translation
segments, and the second follows from~\eqref{eq:measure-laplacian}.

\begin{proposition}[Boundary effects on Gaussian smoothing bias]
\label{prop:boundary-bias}
For $P\in\mathcal P_s(\mathcal D,\kappa,M)$ on $\mathcal D=[0,1]^d$
and $\sigma\in(0,1]$,
\[
 c\sigma\leq q_\sigma(\mathcal D^c)\leq\TV(P,q_\sigma)
 =\tfrac12\|T_\sigma p-p\|_1\leq C\sigma,
\]
with $c>0$ depending only on $d,\kappa$ and $C$ only on $d,M$.

In dimension $d=1$, let $p=f\one_{[0,1]}$ be a probability density.
If $f$ has a finite positive one-sided limit at either endpoint,
then $\|p*\varphi_{\sigma^2}-p\|_1\geq c\sigma$ for all sufficiently
small $\sigma>0$, for some $c>0$.
If in addition the zero extension of $f$ has finite total
variation, the $L^1$ bias is $O(\sigma)$.
In particular these conclusions apply when
$f\in C^1([0,1])$ and $f(0)+f(1)>0$.
For $p=\one_{[0,1]}$,
\[
 \|p*\varphi_{\sigma^2}-p\|_1
 =4\sigma\int_0^{1/\sigma}\Phi(-t)\,dt
 =\sqrt{8/\pi}\,\sigma+o(\sigma),
\]
where $\Phi$ is the standard normal distribution function.
\end{proposition}

\begin{proof}
Let $Y\sim P$ and $Z\sim N(0,I_d)$ be independent. On the cube the slab
$1-\sigma\leq Y^{(1)}\leq1$ has probability
at least $\kappa\sigma$. If also $Z^{(1)}>1$, then
$Y+\sigma Z$ lies beyond the face $x_1=1$. Independence gives
$q_\sigma(\mathcal D^c)\geq\kappa\sigma\Phi(-1)$.
Testing $\mathcal D^c$ in the definition of total variation gives
$q_\sigma(\mathcal D^c)\leq\TV(P,q_\sigma)$.

For the upper bound, compare the zero extension of $p$ with its
translate by $z\in\R^d$. On $\mathcal D\cap(\mathcal D+z)$ the segment
from $x$ to $x-z$ lies in the cube, so the gradient bound gives
$|p(x-z)-p(x)|\leq C_{d,M}\|z\|_2$. On the symmetric difference the
integrand is at most $M$. Translating one coordinate at a time gives
$|\mathcal D\mathbin{\triangle}(\mathcal D+z)|\leq 2\sum_{i=1}^d|z_i|$.
Consequently $\|p(\cdot-z)-p\|_1\leq C_{d,M}\|z\|_2$, and averaging
at $z=\sigma Z$ gives
\[
 \TV(P,q_\sigma)=\tfrac12\|T_\sigma p-p\|_1
 \leq\tfrac12\E\|p(\cdot-\sigma Z)-p\|_1\leq C_{d,M}\sigma .
\]

On $[0,1]$, a positive limit $f(1-)$ gives $b\in(0,1]$ and $c_1>0$
such that $f(y)\geq c_1$ for $y\in(1-b,1)$. For $\sigma\in(0,b]$, the
same crossing event gives $q_\sigma((1,\infty))\geq c_1\sigma\Phi(-1)$.
Reflection handles a positive limit at the left endpoint. Since
$P([0,1]^c)=0$, the $L^1$ bias is at least $2q_\sigma([0,1]^c)$.
For the upper bound, write $|Dp|$ for the total
variation of the distributional derivative.
The bounded-variation translation inequality gives
\[
 \|p*\varphi_{\sigma^2}-p\|_1
 \leq\E\|p(\cdot-\sigma Z)-p\|_1
 \leq \sigma\E|Z|\,|Dp|(\R).
\]
For $f\in C^1([0,1])$,
$|Dp|(\R)=f(0)+f(1)+\int_0^1|f'(x)|\,dx<\infty$.
For the uniform density, the convolution is at most one on
$[0,1]$, so the $L^1$ bias equals twice the exterior mass.
The two endpoints contribute equally, and the mass to the left of zero
is $\int_0^1\Phi(-y/\sigma)\,dy=\sigma\int_0^{1/\sigma}\Phi(-t)\,dt$.
This gives the stated formula and, since
$\int_0^\infty\Phi(-t)\,dt=1/\sqrt{2\pi}$, the asymptotic constant.
\end{proof}

\section{ReLU Approximation of Multiplication with Lipschitz Bounds}
\label{app:networks}

\begin{lemma}[Multiplication module]\label{lem:multiplication}
For each $\eta\in(0,1/2)$, there is a scalar deep ReLU network $M_\eta$ on
$\R^2$ satisfying
\[
 \sup_{u,v\in[-1,1]}|M_\eta(u,v)-uv|\leq\eta,\qquad
 \Lip(M_\eta)\leq C.
\]
Its width is at most $C$, all weights and biases have absolute value
at most $C$, and its size and depth are at most $C\log(1/\eta)$,
where $C$ is an absolute constant.
\end{lemma}

\begin{proof}
The polarization identity $uv=((u+v)^2-(u-v)^2)/4$ reduces
multiplication on $[-1,1]^2$ to two evaluations of the square on
$[-2,2]$. Following \citet[Propositions~2 and~3]{yarotsky2017},
we approximate the square by dyadic interpolation. On an interval $[a,b]$,
the linear interpolant of $t^2$ exceeds $t^2$ by $(t-a)(b-t)$.
Thus, when an interval of length $2^{-(k-1)}$ is bisected, the old
interpolant exceeds the square at the new midpoint by $4^{-k}$.

On $[0,1]$, the tent map $g(t)=2t-4\relu(t-\tfrac12)$ vanishes at the
endpoints and equals one at the midpoint. Its $k$-fold composition $g_k$
has this same shape on each interval of the grid of mesh $2^{-(k-1)}$.
Starting from $g_0(t)=S_0(t)=t$, set
\[
 g_k=g\circ g_{k-1},\qquad S_k=S_{k-1}-4^{-k}g_k .
\]
Each update corrects the new midpoints, preserves the old nodal values
and is affine on each half interval. Hence $S_m$ interpolates $t^2$ on
the grid of mesh $2^{-m}$. The interpolation error and the secant slopes
$a+b$ give
\[
 0\leq S_m(t)-t^2\leq 4^{-m}/4,\qquad \Lip(S_m|_{[0,1]})\leq2.
\]
Each update of the two nonnegative values $(g_{k-1},S_{k-1})$ uses
a fixed number of ReLU units with bounded weights and biases.
The computation therefore has constant width and $O(m)$ size and depth.

On $[-2,2]$, the affine change of variables gives the square interpolant
$Q_m(t)=16S_m((t+2)/4)-4t-4$. One additional channel carries
$(t+2)/4$ through the interpolation layers for the final affine term.
The error $Q_m(t)-t^2$ lies in $[0,4\cdot4^{-m}]$, and the secant slopes
have absolute value at most four. Clamp each input
using $\clip_1(t)=-1+\relu(t+1)-\relu(t-1)$, and put
$u_c=\clip_1(u)$ and $v_c=\clip_1(v)$. Evaluate the two square
interpolants in parallel and take their difference,
\[
 M_\eta(u,v)=\frac{Q_m(u_c+v_c)-Q_m(u_c-v_c)}4.
\]
The two interpolation errors lie in the same interval, so the error on
$[-1,1]^2$ is at most $4^{-m}$. The slope bound and the nonexpansive
input clamps give a global Lipschitz constant independent of $m$.
The affine rescalings and clamps use a fixed number of bounded parameters.
Taking $m=\lceil\log_4(1/\eta)\rceil$ gives the stated bounds.
\end{proof}

\begin{corollary}[Approximation of products of bounded functions]\label{cor:bounded-products}
Let $r\geq1$ be an integer and let $a_1,\ldots,a_r$ take values in $[-1,1]$
on a common input domain, each with Lipschitz constant at most $L$.
For $\eta\in(0,1/2)$, take $M_\eta$ from Lemma~\ref{lem:multiplication}.
Set $\widetilde\Pi_1=a_1$ and, for $1\leq k<r$, define
$\widetilde\Pi_{k+1}=\clip_1(M_\eta(\widetilde\Pi_k,a_{k+1}))$.
Writing $\Pi_k=\prod_{i=1}^k a_i$, we have
\[
 \|\widetilde\Pi_r-\Pi_r\|_\infty\leq(r-1)\eta,\qquad
 \Lip(\widetilde\Pi_r)\leq C_0^{r-1}L
\]
for an absolute constant $C_0\geq1$.
\end{corollary}

\begin{proof}
At a fixed input, the next factor multiplies the existing error by at
most one, and clipping cannot increase the distance to $\Pi_{k+1}$.
Thus the uniform errors $E_k=\|\widetilde\Pi_k-\Pi_k\|_\infty$ satisfy
\[
 E_1=0,\qquad E_{k+1}\leq E_k+\eta .
\]
When the common input varies, both $\widetilde\Pi_k$ and $a_{k+1}$ vary. The
Euclidean Lipschitz bound for the pair $(\widetilde\Pi_k,a_{k+1})$ gives, with
$K_k=\Lip(\widetilde\Pi_k)$,
\[
 K_1\leq L,\qquad K_{k+1}\leq\Lip(M_\eta)\sqrt{K_k^2+L^2}.
\]
Iterating the two recursions gives the stated bounds with
$C_0=\max\{1,\sqrt{2}\,C\}$, where $C$ bounds $\Lip(M_\eta)$ in
Lemma~\ref{lem:multiplication}.
\end{proof}

\section{Minimax Lower Bounds in Total Variation}\label{app:lower}

We use the following form of Assouad's lemma for randomized estimators
\citep[Chapter~2]{tsybakov2009}.

\begin{lemma}[Assouad's lemma for metric losses]\label{lem:hypercube-testing}
Let $m,n\geq1$ be integers, $\{P_\theta:\theta\in\{-1,1\}^m\}$ a family of laws,
and $\rho$ a measurable metric on the estimator's output space. Suppose
\begin{align*}
 \rho(P_\theta,P_{\theta'})&\geq b\,d_{\rm H}(\theta,\theta')
 &&\text{for all }\theta,\theta',\\
 n\KL(P_\theta\|P_{\theta'})&\leq\tfrac12
 &&\text{if }d_{\rm H}(\theta,\theta')=1,
\end{align*}
where $b>0$ and $d_{\rm H}$ is Hamming distance.
Every estimator $\widetilde P_n$ based on $n$ independent observations,
with arbitrary independent auxiliary randomization, satisfies
$\sup_\theta\E_\theta\rho(P_\theta,\widetilde P_n)\geq bm/8$.
\end{lemma}

\begin{proof}
Choose a closest vertex $P_{\hat\theta}$ to $\widetilde P_n$,
breaking ties by a fixed order. This finite selection is measurable.
The choice of the closest vertex and the triangle inequality give the
first inequality below. The separation assumption gives the second.
\begin{equation}
 \rho(P_\theta,\widetilde P_n)
 \geq\tfrac12\rho(P_\theta,P_{\hat\theta})
 \geq\tfrac b2d_{\rm H}(\theta,\hat\theta).
 \label{eq:lower-decode}
\end{equation}
By additivity of KL divergence and
Pinsker's inequality, the $n$-sample laws associated with neighboring
vertices have total variation distance at most $1/2$. This bound remains
valid after adding the independent auxiliary randomization and applying
the decision rule. For each coordinate $j$, pair vertices $\theta,\theta'$ that differ
only at $j$. For each pair, the sum of the two testing error probabilities
is at least $1-\TV(P_\theta^{\otimes n},P_{\theta'}^{\otimes n})\geq1/2$, so
\[
 2^{-m}\sum_\theta\PP_\theta(\hat\theta_j\neq\theta_j)
 \geq\tfrac14,\qquad
 2^{-m}\sum_\theta\E_\theta d_{\rm H}(\theta,\hat\theta)
 \geq m/4.
\]
Equation~\eqref{eq:lower-decode} proves the claim.
\end{proof}

\begin{proof}[Proof of Theorem~\ref{thm:lower}]
We perturb a Gaussian density on disjoint cubes. Their side length
determines the TV distance between densities that differ on one cube
and how well a test can distinguish them.

\textit{Step 1: A family of densities with a common tail bound.}
Write $\varphi=\varphi_1$ for the standard Gaussian density on $\R^d$,
and choose a nonzero
$\psi\in C_c^\infty((-1/2,1/2)^d)$ with $\int\psi=0$.
For $r\in(0,r_0]$, where $r_0\in(0,1]$, place $M\asymp r^{-d}$ cubes of side $r$,
separated by at least $r$, in a fixed cube $D_0$, with centers $x_j$.
For $\omega\in\{-1,1\}^M$, let $P_\omega$ have density
\begin{equation}
 p_\omega(x)=\varphi(x)+c_1r^\beta
        \sum_{j=1}^M\omega_j\psi((x-x_j)/r).
 \label{eq:testing-densities}
\end{equation}
At most one perturbation is nonzero at each $x$. With
$b_0=\inf_{D_0}\varphi>0$, choosing $c_1>0$ so that
$c_1\|\psi\|_\infty\leq b_0/2$ gives $p_\omega\geq b_0/2$ on $D_0$.
Outside $D_0$, $p_\omega=\varphi$, and each perturbation integrates to
zero, so $\int p_\omega=1$.
Choose $K_*$ so that
$\int e^{\|x\|_2^2/K_*^2}\varphi(x)\,dx<3/2$.
Since the exponential weight is bounded on $D_0$ and
$\|p_\omega-\varphi\|_1\leq Cc_1r^\beta\leq Cc_1$, decreasing $c_1$
makes the weighted $L^1$ norm of the perturbation at most $1/2$,
uniformly in $r,\omega$. Thus $P_\omega\in\calP(K_*)$.

\textit{Step 2: A uniform bound on the $L^1$ smoothing bias.}
Let $g_\omega=p_\omega-\varphi$. Taking the Laplacian on each cube
introduces a factor $r^{-2}$. Since the supports are disjoint and
$Mr^d\asymp1$,
\[
 \|\Delta g_\omega\|_1
 =c_1 M r^{\beta+d-2}\|\Delta\psi\|_1
 \leq Cc_1 r^{\beta-2}.
\]
Since $g_\omega$ is smooth and compactly supported,
\eqref{eq:measure-laplacian} applies with $\mu=(\Delta g_\omega)\,dx$.
At $\beta=2$ the Laplacian bound is uniform in $r$ and $\omega$, giving
$\|T_\sigma g_\omega-g_\omega\|_1\leq Cc_1\sigma^2$.
For $\beta\in(0,2)$ and $\sigma\leq r$, the same identity bounds the
bias by $Cc_1\sigma^2r^{\beta-2}\leq Cc_1\sigma^\beta$.
For $\sigma\in[r,1]$, convolution is an $L^1$ contraction, so
$\|T_\sigma g_\omega-g_\omega\|_1\leq2\|g_\omega\|_1
\leq Cc_1r^\beta\leq Cc_1\sigma^\beta$. The Gaussian density satisfies
$\|T_\sigma \varphi-\varphi\|_1\leq\frac12\sigma^2\|\Delta \varphi\|_1\leq C_d\sigma^\beta$.
With $c_1$ fixed as above, these bounds give a constant $L_*>0$ such that,
for every $r\in(0,r_0]$, all vertices at scale $r$ belong to
$\calP_\beta(K_*,L_*)$.

\textit{Step 3: Testing separation and choice of resolution.}
Flipping one sign changes the density by twice the corresponding
perturbation. Since TV is half the $L^1$ distance, each differing
coordinate contributes $b=c_1r^{\beta+d}\|\psi\|_1$. These
contributions add over disjoint cubes, giving
\begin{equation}
 \TV(P_\omega,P_{\omega'})=b\,d_{\rm H}(\omega,\omega').
 \label{eq:testing-tv}
\end{equation}
For neighboring vertices, $p_\omega-p_{\omega'}$ is supported on a
single cube of volume $r^d$. There its magnitude is at most
$2c_1r^\beta\|\psi\|_\infty$ and $p_{\omega'}\geq b_0/2$. Thus
\begin{equation}
 \KL(P_\omega\|P_{\omega'})
 \leq\int_{\mathbb R^d}\frac{(p_\omega-p_{\omega'})^2}{p_{\omega'}}\,dx
 \leq Cc_1^2r^{2\beta+d}.
 \label{eq:testing-kl}
\end{equation}
Take $r=c_2n^{-1/(2\beta+d)}$. By~\eqref{eq:testing-kl}, a fixed
$c_2>0$ small enough ensures $r\leq r_0$ and
$n\KL(P_\omega\|P_{\omega'})\leq1/2$ for all neighbors and $n\geq3$.
Applying Lemma~\ref{lem:hypercube-testing} with the separation
in~\eqref{eq:testing-tv}, we obtain, for every randomized distribution
estimator $\widetilde P_n$,
\[
 \sup_\omega\E_\omega\TV(P_\omega,\widetilde P_n)
 \geq \frac{bM}{8}=\frac{c_1\|\psi\|_1}{8}Mr^{\beta+d}.
\]
Since $M\asymp r^{-d}$, the right side is of order
$r^\beta=c_2^\beta n^{-\beta/(2\beta+d)}$. The family lies in
$\calP_\beta(K,L_0)$ for $K\geq K_*$ and $L_0\geq L_*$, so taking
the infimum over estimators proves~\eqref{eq:lower}.
\end{proof}

\phantomsection\label{app:cube-lower-proof}
\begin{samepage}
\paragraph{Lower bound for the cube class.}
We give the adaptation of the classical H\"older lower bound to
Assumption~\ref{ass:cube-density}. Fix $0<\kappa<1$ and
$M>1$. Place $m\asymp h^{-d}$ cubes
of side $h$, separated by at least $h$, inside $\mathcal D$, and denote
their centers by $x_1,\ldots,x_m$. For $\omega\in\{-1,1\}^m$, use the
mean-zero bump $\psi$ above to define on $\mathcal D$
\[
 p_\omega(x)=1+\lambda h^s\sum_{j=1}^m
                \omega_j\psi((x-x_j)/h)
\]
and set $p_\omega=0$ elsewhere. These functions integrate to one.\par
\end{samepage}

For $h\leq1$, the derivatives of order $i\leq k$ of the perturbation
are bounded by $C\lambda h^{s-i}$. Its order-$k$ H\"older seminorm
within a single bump is at most $C\lambda$ by scaling. For points in
different bumps, their separation is at least $h$ and the derivative
difference is at most $2C\lambda h^{s-k}=2C\lambda h^\alpha$.
The bound for a point outside all bumps follows from the smooth extension
of each bump by zero. Thus one fixed $\lambda>0$ small enough gives
$p_\omega\geq\kappa$ and $\|p_\omega\|_{C^{k,\alpha}(\mathcal D)}\leq M$
for all sufficiently small $h$ and every $\omega$.

As in~\eqref{eq:testing-tv}--\eqref{eq:testing-kl},
each changed coordinate contributes $\lambda h^{s+d}\|\psi\|_1$ to TV,
and the KL divergence between neighbors is at most
$C\lambda^2 h^{2s+d}/\kappa$. Choose $h=c n^{-1/(2s+d)}$ with $c>0$
sufficiently small. For expected TV error, Lemma~\ref{lem:hypercube-testing}
gives a minimax lower bound of order $mh^{s+d}\asymp n^{-s/(2s+d)}$.

\bibliography{local_analyticity_references}

\end{document}